\documentclass{article} 

\usepackage{amsmath,amssymb,amsthm}
\usepackage{mathrsfs}
\usepackage{float}
\usepackage{xcolor}
\usepackage{bm}
\usepackage[
  a4paper,
  top=3cm,
  bottom=3cm,
  left=3cm,
  right=3cm
]{geometry}
\usepackage[
  colorlinks=true,
  linkcolor=cyan,
  citecolor=black,
  urlcolor=black,
  bookmarks=true
]{hyperref}
\usepackage{diagbox}
\theoremstyle{definition}
\newtheorem{definition}{Definition}[subsection]
\newtheorem{theorem}[definition]{Theorem}
\newtheorem{proposition}[definition]{Proposition}
\newtheorem{corollary}[definition]{Corollary}
\newtheorem{lemma}[definition]{Lemma}
\newtheorem{remark}[definition]{Remark}

\numberwithin{equation}{section}

\allowdisplaybreaks

\newcommand{\QQ}{\mathbb{Q}}
\newcommand{\RR}{\mathbb{R}}
\newcommand{\CC}{\mathbb{C}}
\newcommand{\ZZ}{\mathbb{Z}}
\newcommand{\NN}{\mathbb{N}}

\newcommand{\cA}{\mathcal{A}}
\newcommand{\cB}{\mathcal{B}}

\newcommand{\cD}{\mathcal{D}}
\newcommand{\cE}{\mathcal{E}}
\newcommand{\cF}{\mathcal{F}}
\newcommand{\cG}{\mathcal{G}}

\newcommand{\cI}{\mathcal{I}}

\newcommand{\cK}{\mathcal{K}}

\newcommand{\cM}{\mathcal{M}}

\newcommand{\cV}{\mathcal{V}}
\newcommand{\cW}{\mathcal{W}}

\newcommand{\scrC}{\mathscr{C}}
\newcommand{\scrD}{\mathscr{D}}

\DeclareMathOperator{\Ad}{Ad}

\DeclareMathOperator{\sgn}{sgn}
\DeclareMathOperator{\Tr}{Tr}

\DeclareMathOperator{\Ind}{Ind}
\DeclareMathOperator{\Hom}{Hom}
\DeclareMathOperator{\Sym}{Sym}
\DeclareMathOperator{\Id}{Id}
\DeclareMathOperator{\Std}{Std}
\DeclareMathOperator{\Asai}{Asai}

\DeclareMathOperator{\Lie}{Lie}

\newcommand{\ii}{\mathbf{i}}
\renewcommand{\Re}{\,\mathrm{Re}\,}
\renewcommand{\Im}{\,\mathrm{Im}\,}
\renewcommand{\det}{\operatorname{det}}

\newcommand{\mtx}[2]{\left(\begin{array}{#1}#2\end{array}\right)}
\newcommand{\set}[1]{\left\{#1\right\}}
\newcommand{\tbl}[2]{%
  \begin{center}
    \begin{tabular}{#1}#2\end{tabular}
  \end{center}%
}
\newcommand{\arrayst}[1]{\renewcommand{\arraystretch}{#1}}

\makeatletter
\newcommand{\bigggg}[1]{%
  {\hbox{$\left#1\vbox to 26.5pt{}\right.\n@space$}}%
}
\makeatother

\newcommand{\G}{\cG}
\newcommand{\K}{\cK}

\title{Shintani functions on $(SL_2(\CC),SL_2(\RR))$ and their application}
\date{\today}
\author{Kohta Gejima}

\begin{document}

\maketitle

\begin{abstract}
In this paper, we study Shintani functions for the symmetric pair $(SL_2(\CC),SL_2(\RR))$ associated with principal series representations of $SL_2(\CC)$ and (limits of) discrete series representations of $SL_2(\RR)$. By solving a coupled system of difference-differential equations arising from the Casimir operators, we obtain explicit formulas for the radial parts of Shintani functions on the minimal $SU(2)$-type in terms of Jacobi polynomials. We also construct holomorphic families of Shintani functionals and establish their nonvanishing for every value of the complex principal series parameter under a weight compatibility condition. As an application of our explicit formulas, we formulate and evaluate an archimedean local zeta integral of Murase--Sugano type in the case of matching weights, outside a discrete set of exceptional parameters. By choosing suitable sections of a generalized Siegel principal series representation of $GSp_4(\RR)$ and applying a differential operator when necessary, we show that the normalized local zeta integral represents the archimedean $\Asai^+$ $L$-factor.
\end{abstract}

\tableofcontents

\section{Introduction}

Shintani functions are generalized spherical functions associated with pairs of reductive groups and play a role in integral representations of automorphic $L$-functions. The theory has its origin in Shintani's study of symplectic groups (see \cite{MuraseSuganoWS})
and was subsequently developed by Murase and Sugano
\cite{MuraseSuganoSO1,MuraseSuganoSO2,MuraseSuganoGLn}. An explicit understanding of the local Shintani functions is particularly important at archimedean places.

The archimedean theory has been studied in several settings. Hirano obtained results on Shintani functions for $GL_2(\RR)$ and $GL_2(\CC)$ in \cite{HiranoGLR} and \cite{HiranoGLC}, while Tsuzuki investigated Shintani functions on rank-one unitary groups and evaluated the associated archimedean zeta integrals of Murase--Sugano type in \cite{Tsuzuki1}, \cite{Tsuzuki2} and \cite{Tsuzuki3}. Explicit formulas for Shintani functions on $GSp_4(\RR)$ for large discrete series and generalized principal series induced from Jacobi parabolic subgroups were obtained by Moriyama in \cite{MoriyamaSL2RSL2R} and \cite {MoriyamaSL2C}, and those for holomorphic discrete series were obtained by the author in \cite{Gejima2019}, who also evaluated a local zeta integral of Murase--Sugano type. Shintani functions associated with non-unitary principal series representations of $SL_2(\CC)$
were also studied by the author in \cite{Gejima2017}.

On the representation-theoretic side, Loke \cite{Loke} studied invariant bilinear forms for the restriction $GL_2(\CC)\supset GL_2(\RR)$, establishing multiplicity free results and criteria for existence under specified hypotheses, including cases related to discrete series. These results are closely related to the branching problem considered here. However, our emphasis is on explicit formulas for the Shintani functions and their application to an archimedean zeta integral of Murase--Sugano type.

In this paper, we study the symmetric pair
\[
(G,G_0)=(SL_2(\CC),SL_2(\RR)).
\]
Remark that the symmetric pair is different from the one considered in \cite{Gejima2017}.

Let $\Pi_{\nu,m}$ be the (not necessarily unitary) principal series representation of $G$, with $\nu\in\CC$ and $m\in\ZZ$, and let $D_\kappa^\pm$ denote the (limit of) discrete series representations of $G_0$ with Blattner parameters $\pm\kappa$. We consider the case
\[
|m|=\kappa+2N,\qquad \kappa \geq1,\quad N \in \NN_0.
\]

Our first main result is an explicit formula for the radial parts of Shintani functions on the minimal $K=SU(2)$-type $\tau_{|m|}$ of $\Pi_{\nu,m}$. Using the two Casimir operators of $\mathfrak{sl}_2(\CC)$ viewed as a real Lie algebra, we derive a coupled system of difference-differential equations. We show that its solution space is one-dimensional and express a generator in terms
of Jacobi polynomials.
More precisely, with $\nu^\sharp=\sgn(m)\nu$ and $0\leq r\leq N$, the normalized solution $\Phi(t)=(\varphi_0(t),\cdots,\varphi_N(t))$ has coefficients
\begin{align*}
\varphi_r(t)
={}&
\frac{2^r\binom Nr}{\binom{\kappa+N+r}{r}}
e^{-\nu^\sharp t}
\cosh(2t)^{-N+r-1}\,
P_r^{\left(
\frac{\nu^\sharp-\kappa}{2}-r,
-\frac{\nu^\sharp+\kappa}{2}-r
\right)}
(\tanh(2t)).
\end{align*}

The above analysis determines the radial parts of Shintani functions but does not by itself establish their existence. Following the approach of Tsuzuki and that of Kobayashi and Speh, we construct holomorphic families of $G_0$-intertwining operators from $\Pi_{\nu,m}$ to $D_\kappa^\pm$ by means of open-orbit integrals and their analytic continuation. By a suitable Gamma-factor normalization, we obtain nonzero intertwining operators for every $\nu\in\CC$. In particular, the above explicit formula is realized by a suitably normalized Shintani functional whenever $\nu\not\in\{-|m|-2-2j\,|\, j\in\NN_0\}$. We also determine the dimension of the space of
Shintani functionals for arbitrary $(\nu,m,\kappa)\in\CC\times\ZZ\times\NN$.

The Asai $L$-function admits an integral representation of Rankin--Selberg type in terms of Whittaker functions (see \cite{ChenChengIshikawa}). In this paper, we approach its archimedean local factor from a different point of view, using Shintani functions and the integral method of Murase and Sugano.

Our second main result is an explicit evaluation of an archimedean local zeta integral of Murase--Sugano type. For this purpose, we specialize to $m=\kappa>0$ and pass from the semisimple pair to the reductive pair $(\cG,\cG_0)$, where
\[
\cG=\{g\in GL_2(\CC)\,|\,\det g\in\RR^\times\},\quad
\cG_0=GL_2(\RR),
\]
which are embedded into the symplectic similitude group $\cG_1=GSp_4(\RR)$. We choose a $GL_2(\CC)$-lift $\widehat\Pi$ of $\Pi_{\nu,\kappa}$, with its additional central-character parameter, and use a generalized Siegel principal series of $\cG_1$ induced from a discrete series representation of $GL_2(\RR)$. We define the local zeta integral $Z_{\infty,\boldsymbol\varepsilon}^{*}(s;v,f)$ in Section \ref{section:zeta-integrals-of-murase-sugano-type} depending on the pair $\boldsymbol\varepsilon=(\varepsilon_1,\varepsilon_2)\in\{0,1\}^2$ which is determined as follows:
Let $\rho=\mu_1\oplus\mu_2$ be the Langlands
parameter of $\widehat{\Pi}^\vee$, where
\[
 \mu_i(z)
 =
 |z|_{\CC}^{a_i}
 \left(\frac{z}{|z|}\right)^{m_i},
 \qquad
 a_i\in\CC,\quad m_i\in\ZZ.
\]
For each $i=1,2$, let $\varepsilon_i\in\{0,1\}$
be such that $\varepsilon_i\equiv m_i\pmod{2}$.
Put
\[
 \bm{\varepsilon}=(\varepsilon_1,\varepsilon_2),
 \quad d=\varepsilon_1+\varepsilon_2.
\]

A key point in the local calculation is the construction of $\Asai^+$-adapted sections $f_{\boldsymbol\varepsilon,s}^{\circ}$ which take account of the parity of the two characters defining $\widehat\Pi$. For $\nu\notin\{-\kappa-2-2j\,|\, j\in \NN_0\}$, our evaluation of the local zeta integral, after the normalization used in Section 5, gives
\[
Z_{\infty,\boldsymbol\varepsilon}^{*}
(s;v^{(+)},f_{\boldsymbol\varepsilon,s}^{\circ})
=
\cE_d(s)
L_\infty(s-1,\widehat\Pi^\vee,\Asai^+),
\]
where $v^{(+)}$ is the highest weight vector of the minimal $U(2)$-type of $\widehat\Pi$ and
\[
\cE_0(s)=\cE_1(s)=1,\quad
\cE_2(s)=\frac{\pi}{s-1}.
\]
In particular, the residual factor in the case $d=2$ is not part of the Asai $L$-factor. We remove it by a differential operator $\mathfrak D$, obtained from highest-weight shift operators on $Sp_4(\RR)$ studied by Pitale--Saha--Schmidt \cite{PSS}, for which
\[
\mathfrak D f_{(0,0),s}^{\circ}
=\frac{s-1}{\pi}f_{(1,1),s}^{\circ}.
\]
Consequently, we have
\[
Z_{\infty,(1,1)}^{*}
\left(s;v^{(+)},\mathfrak D f_{(0,0),s}^{\circ}\right)
=
L_\infty(s-1,\widehat\Pi^\vee,\Asai^+)
\]
meromorphically in $s$. Thus all three parity cases admit test data giving the precise archimedean Asai factor.

The paper is organized as follows. In Section 2, we fix the notation and recalls the required representations of $SL_2(\CC)$ and $SL_2(\RR)$. In Section 3, we derive the Casimir equations and prove the explicit formula in terms of Jacobi polynomials and its uniqueness. In Section 4, we constructs and normalizes the Shintani functionals. In Section 5, we define and evaluate the local zeta integral of Murase--Sugano type and establish the differential correction in the case $d=2$.

\section{Preliminaries}

We use the following notation: $\ZZ$, $\NN$, $\NN_0$, $\QQ$, $\RR$ and $\CC$ denote the (rational) integers, the positive integers, the nonnegative integers, the rational numbers, the real numbers and the complex numbers, respectively. We denote by $I_n$ the identity matrix of size $n$ and by $\ii$ the imaginary unit. For any real vector space $V$, we denote its complexification $V \otimes_\RR \CC$ by $V_\CC$. For any complex Lie algebra $\mathfrak{l}$, we denote by $U(\mathfrak{l})$ and $Z(\mathfrak{l})$ the universal enveloping algebra of $\mathfrak{l}$ and the center of $U(\mathfrak{l})$. We denote by $\delta_{ij}$ the Kronecker delta.

\subsection{Lie groups and Lie algebras}

Let $G=SL_2(\CC)$ and $\mathfrak{g}=\mathfrak{sl}_2(\CC)$. Let $\theta$ be a Cartan involution of $G$ given by $\theta(g)={}^t\overline{g}^{-1}$. Then $K=SU(2)$ is the fixed point subgroup of $\theta$ and a maximal compact subgroup of $G$. By abuse of notation, we also denote its differential by $\theta$. Let $\mathfrak{k}$ be the Lie algebra of $K$ and $\mathfrak{g}=\mathfrak{p}\oplus \mathfrak{k}$ be the Cartan decomposition corresponding to $\theta$. We fix bases $\{X_0,X_1,X_2\}$ and $\{Y_0,Y_1,Y_2\}$ of $\mathfrak{k}$ and $\mathfrak{p}$, respectively, where
\tbl{lll}{
	$X_0 = \left(\begin{array}{cc} \ii & \\  & -\ii \end{array}\right)$,&
	$X_1 = \left(\begin{array}{cc}  & 1 \\ -1 & \end{array}\right)$,&
	$X_2 = \left(\begin{array}{cc}  &\ii \\ \ii & \end{array}\right)$,\\
	$Y_0 = \left(\begin{array}{cc}  1 & \\  & -1 \end{array}\right)$,&
	$Y_1 = \left(\begin{array}{cc}  & 1 \\  1& \end{array}\right)$,&
	$Y_2 = \left(\begin{array}{cc}  &\ii\\  -\ii& \end{array}\right)$.
}

\begin{figure}[H]
	\[
	\begin{array}{c|rrrrrr}
\hline
\text{\diagbox[height=1.5\line]{X}{Y}}&X_0&X_1&X_2&Y_0&Y_1&Y_2\\
\hline
X_0&0&2X_2&-2X_1&0&2Y_2&-2Y_1\\
X_1&-2X_2&0&2X_0&-2Y_1&2Y_0&0\\
X_2&2X_1&-2X_0&0&-2Y_2&0&2Y_0\\
Y_0&0&2Y_1&2Y_2&0&2X_1&2X_2\\
Y_1&-2Y_2&-2Y_0&0&-2X_1&0&-2X_0\\
Y_2&2Y_1&0&-2Y_0&-2X_2&2X_0&0\\
\hline
		\end{array}
	\]\caption{The Lie bracket $[X,Y]$}
	\end{figure}

We fix a basis $\{Y^-,L,Y^+\}$ of $\mathfrak{p}_\CC$, where
\[
Y^-=\dfrac{1}{2}(Y_0-\ii Y_1),\quad
L=Y_2,\quad
Y^+=-\dfrac{1}{2}(Y_0+\ii Y_1).
\]
The group $K$ acts on $\mathfrak{p}_\CC$ by $\Ad(k)Y=kYk^{-1}$ for $(k,Y) \in K \times \mathfrak{p}_\CC$.

Let $G_0=SL_2(\RR)$ and denote by $\mathfrak{g}_0$ the Lie algebra of $G_0$. Set
\[
K_0=SO(2)=\set{r_\theta=\mtx{rr}{\cos \theta&\sin \theta\\-\sin \theta&\cos \theta}\biggm| \theta \in \RR}.
\]
Then $\mathfrak{g}_0=\RR X_1\oplus \RR Y_0 \oplus \RR Y_1$. Define elements $W^-,H,W^+$ of $\mathfrak{g}_{0,\CC}$ by
\[
W^-=\dfrac{1}{2}(Y_0-\ii Y_1),\quad H=-\ii X_1,\quad W^+=\dfrac{1}{2}(Y_0+\ii Y_1).
\]
Then $\{W^-,H,W^+\}$ is a basis of $\mathfrak{g}_{0,\CC}$ with $[H,W^\pm]=\pm 2W^\pm$ and $[W^+,W^-]=H$, that is, $\{W^-,H,W^+\}$ is an $\mathfrak{sl}_2$-triple.

We have an isomorphism between $U(\mathfrak{g} \oplus \mathfrak{g})$ and $U(\mathfrak{g}) \otimes_\CC U(\mathfrak{g})$ induced from $\mathfrak{g} \oplus \mathfrak{g} \rightarrow U(\mathfrak{g}) \otimes_\CC U(\mathfrak{g})$, $(X,Y) \mapsto X \otimes 1+1\otimes Y$. This implies an isomorphism between $Z(\mathfrak{g} \oplus \mathfrak{g})$ and $Z(\mathfrak{g}) \otimes_\CC Z(\mathfrak{g})$. Moreover there exists an isomorphism of complex Lie algebra between $\mathfrak{g}_\CC$ and $\mathfrak{g} \oplus \mathfrak{g}$ induced from $\mathfrak{g}_\CC \rightarrow \mathfrak{g} \oplus \mathfrak{g}$, $X \rightarrow (X,\overline{X})$. Thus we have an isomorphism between $Z(\mathfrak{g}_\CC)$ and $Z(\mathfrak{g}) \otimes_\CC Z(\mathfrak{g})$. It is well-known that $Z(\mathfrak{g})= \CC[\Omega]$, where $\Omega$ is the Casimir element of $U(\mathfrak{g})$ given by
	\[
	\Omega = \dfrac{1}{8}(Y_0^2+Y_1^2-X_1^2).
	\]
We denote by $\Omega_1$ and $\Omega_2$ the elements of $Z(\mathfrak{g}_\CC)$ corresponding to $\Omega \otimes 1$ and $1 \otimes \Omega$, respectively. Then we have $Z(\mathfrak{g}_\CC) = \CC[\Omega_1,\Omega_2]$.

The Casimir elements $\Omega_1$ and $\Omega_2$ are explicitly given as follows.
	\begin{align*}
		&16(\Omega_1 + \Omega_2)
		= Y_0^2+Y_1^2+Y_2^2-X_0^2-X_1^2-X_2^2,\\
		&8\ii(\Omega_1 - \Omega_2)
		= Y_0X_0 -Y_2X_1 + Y_1X_2.
	\end{align*}

\subsection{Finite dimensional irreducible representations of $U(2)$ and $SU(2)$}\label{ss:representationsofK}

For $m\in\NN_0$, let
\[
W_m
=
\set{f\in\CC[z_1,z_2]\mid
f \text{ is homogeneous of degree }m}.
\]
For $p\in\ZZ$ with $p\equiv m\pmod 2$, define a representation $\tau_{m,p}$ of $GL_2(\CC)$ on $W_m$ by
\[
(\tau_{m,p}(g)f)(z_1,z_2)
=
\det(g)^{(p-m)/2}
f([z_1,z_2]g)\qquad (g \in GL_2(\CC)).
\]
Then the restriction of $\tau_{m,p}$ to $U(2)$ is irreducible with highest weight $\left(\frac{p+m}{2},\frac{p-m}{2}\right)$. In particular,
\[
\tau_{m,p}\simeq
\det^{(p-m)/2}\otimes\Sym^m.
\]
Moreover, its restrictions to $G=SL_2(\CC)$, $G_0=SL_2(\RR)$ and $K=SU(2)$ are independent of $p$. We denote these restrictions by $\tau_m$.

For $0\leq j\leq m$, put
\[
w_j^{(m)}
=
(-1)^j\binom{m}{j}
(z_1+\ii z_2)^j(z_1-\ii z_2)^{m-j}.
\]
Then $\{w_j^{(m)}\}_{j=0}^m$ is a basis of $W_m$ and
\begin{align*}
\tau_m(X_\mathfrak{k}^-)w_j^{(m)}
=(m+1-j)w_{j-1}^{(m)},\quad
\tau_m(H)w_j^{(m)}
=(2j-m)w_j^{(m)},\quad
\tau_m(X_\mathfrak{k}^+)w_j^{(m)}
=(j+1)w_{j+1}^{(m)},
\end{align*}
where $w_{-1}^{(m)}=w_{m+1}^{(m)}=0$.
Here $\{X_\mathfrak{k}^-,H,X_\mathfrak{k}^+\}$ is a basis of $\mathfrak{k}_\CC$ given by
\[
X_\mathfrak{k}^-=\dfrac{1}{2}(X_2+\ii X_0),\quad
H=-\ii X_1,\quad
X_\mathfrak{k}^+=-\dfrac{1}{2}(X_2-\ii X_0).
\]
Moreover,
\[
\tau_m(r_\theta)w_j^{(m)}
=
e^{\ii(2j-m)\theta}w_j^{(m)},\qquad
\tau_{m,p}(\mtx{cc}{1&0\\0&-1})w_j^{(m)}=(-1)^{(p+m)/2}w_{m-j}^{(m)}.
\]

\subsection{Non-unitary principal series representations of $SL_2(\CC)$}

Let $B$ be the Borel parabolic subgroup of $G$ consisting of upper triangular matrices of $G$ and $B=NAM$ be the Langlands decomposition of $B$, where $N$ is the unipotent radical of $B$ and $A$ and $M$ are defined by
\[
A=\set{a(y)=\mtx{cc}{y&\\ &y^{-1}}\biggm| y >0 },\qquad
M=\set{m(t)=\mtx{cc}{e^{\ii t}&\\&e^{-\ii t}}\biggm| 0 \leq t \leq 2\pi}.
\]

For each $(\nu,m) \in \CC \times \ZZ$, we define a character $\chi=\chi_{\nu,m}$ of $B=NAM$ by
\[
\chi(na(y)m(t))=y^\nu e^{\ii mt}
\qquad \left((n,y,t) \in N \times (0,\infty) \times [0,2\pi]\right).
\]
Then the non-unitary principal series representation $\Pi_{\nu,m} = \mathrm{Ind}^G_{B}(\chi_{\nu,m})$ of $G$ has the representation space
\[
\mathcal{V}_{\nu,m}=\set{ f \in C^\infty(G) \bigm| f(bx) = \chi_{\nu+2,m}(b)f(x),\, {}^\forall(b,x) \in B \times G}
\]
and $G$ acts on $\mathcal{V}_{\nu,m}$ by $[\Pi_{\nu,m}(g)f](x)=f(xg)$ for all $(x,g) \in G \times G$. Then $\Pi_{\nu,m}$ decomposes as a $K$-module as follows.
\[
\Pi_{\nu,m} = \bigoplus_{n \in \Lambda(m)} \tau_n,
\]
where, for each $m \in \ZZ$,
\[
\Lambda(m) = \set{n \in \ZZ \bigm| |m| \leq n,\, n \equiv m \pmod 2}.
\]
There exists the $K$-equivariant embedding $\iota_{\nu,m}^{(n)}: \tau_n \hookrightarrow \Pi_{\nu,m}$ such that
\arrayst{2}
\[
\begin{array}{lcl}
	\Pi_{\nu,m}\left(X^-_\mathfrak{k}\right)w_{j}^{(n)}=(n-j+1)w_{j-1}^{(n)},
	&\quad
	&\Pi_{\nu,m}(H)w_j^{(n)}=(2j-n)w_j^{(n)},\\
	\Pi_{\nu,m}\left(X^+_\mathfrak{k}\right)w_{j}^{(n)}=(j+1)w_{j+1}^{(n)},
	&\quad
	&[\Pi_{\nu,m}(\Ad(k)^{-1}Y_0)w_j^{(n)}](k)=(\nu+2)w_j^{(n)}(k),\\
	{}[\Pi_{\nu,m}(\Ad(k)^{-1}U)w_j^{(n)}](k)=0
\end{array}\arrayst{1}
\]
for all $k\in K$ and $U\in\mathrm{Lie}(N)_\CC$. Here we denote $\iota_{\nu,m}^{(n)}(w_j^{(n)})$ by $w_j^{(n)}$ without fear of confusion.

It is well-known that $Z(\mathfrak{g}_{\CC})$ acts on $(\mathcal{V}_{\nu,m},\Pi_{\nu,m})$ by scalar multiplication. The eigenvalues of the generators $\Omega_1$ and $\Omega_2$ are given as follows.
\begin{proposition}\label{proposition:eigenvalues}
	Let $f \in \mathcal{V}_{\nu,m}$. Then we have the following:
	\begin{enumerate}
		\item $16[\Pi_{\nu,m}(\Omega_1 + \Omega_2)f] = (\nu^2 + m^2 - 4) f$,
		\item $8[\Pi_{\nu,m}(\Omega_1 - \Omega_2)f] = \nu m f.$
	\end{enumerate}
\end{proposition}

We recall the standard facts about the reducibility of $\Pi_{\nu,m}$. See \cite[Chapter 5]{WallachI}, for example.

\begin{lemma}
\label{lemma:source-composition-apparent-poles}
For $a,b\in\NN_0$, let
\[
 F_{a,b}
 =
 \operatorname{Sym}^a(\CC^2)
 \otimes
 \overline{\operatorname{Sym}^b(\CC^2)}
\]
be the finite-dimensional representation of $G$.
Put
\[
 m=b-a,\qquad q=a+b+2.
\]
Then there exist short exact sequences of
$(\mathfrak g_\CC,K)$-modules
\begin{align*}
 0&\longrightarrow F_{a,b}
 \longrightarrow \Pi_{-q,m}
 \longrightarrow \Pi_{m,-q}
 \longrightarrow 0,
 \\
 0&\longrightarrow \Pi_{-m,-q}
 \longrightarrow \Pi_{q,m}
 \longrightarrow F_{b,a}
 \longrightarrow 0.
\end{align*}
The representations $\Pi_{m,-q}$ and $\Pi_{-m,-q}$
are irreducible. Moreover,
\[
 F_{a,b}\big|_K
 \simeq
 \bigoplus_{r=0}^{\min(a,b)}
 \tau_{a+b-2r}.
\]

In particular, for a fixed $m\in\ZZ$, the
representation $\Pi_{\nu,m}$ is reducible
if and only if
\[
 \nu=\pm(|m|+2+2j),
 \qquad j\in\NN_0.
\]
\end{lemma}

Note that the above exact sequences also hold for the corresponding Casselman--Wallach smooth globalizations (see \cite[Lemma~7.15 and Theorem~10.4]{Casselman}).

\subsection{Admissible representations of $SL(2,\RR)$}

Let $B_0$ be the Borel parabolic subgroup of $G_0$ consisting of upper triangular matrices of $G_0$ and write $B_0 =N_0A_0M_0$ for the Langlands decomposition of $B_0$, where $N_0$ is the unipotent radical of $B_0$ and $A_0$ and $M_0$ are defined by
\[
 A_0=A=\set{a(y) \,|\, y >0 },\quad
M_0=\set{\pm I_2} \simeq \{\pm 1\}.
\]
For $(s,\varepsilon) \in \CC \times \{0,1\}$, we define a character $\psi=\psi_{s,\varepsilon}$ of $B_0$ by
\[
\psi_{s,\varepsilon}(a(y)m)=y^s\mathrm{sgn}(m)^\varepsilon
\qquad\left(y>0,\quad m \in M_0\right).
\]
Then the non-unitary principal series representation $\pi_{s,\varepsilon}=\mathrm{Ind}^{G_0}_{B_0}(\psi_{s,\varepsilon})$ of $G_0$ has the representation space
\[
V_{s,\varepsilon}=\set{ f \in C^\infty(G_0) \bigm| f(bx) = \psi_{s+1,\varepsilon}(b)f(x), {}^\forall (b,x) \in B_0 \times G_0}
\]
and $G_0$ acts on $V_{s,\varepsilon}$ by $[\pi_{s,\varepsilon}(g)f](x)=f(xg)$ for all $(x,g) \in G_0 \times G_0$. The representation $\pi_{s,\varepsilon}$ decomposes as a $K_0$-module as follows.
	\[
	\pi_{s,\varepsilon}= \bigoplus_{n \equiv \varepsilon \pmod 2} \sigma_n.
	\]
Here $\sigma_n$ is the unitary character of $K_0$ given by $\sigma_n(r_\theta)=e^{\ii n\theta}$. Then there exists a basis $\{v_n=v_n^{(s,\varepsilon)}\,|\, n \equiv \varepsilon \pmod 2\}$ of $V_{s,\varepsilon}$ such that
	\[
	\pi_{s,\varepsilon}(W^-)v_n=\dfrac{s+1-n}{2}v_{n-2},\quad
	\pi_{s,\varepsilon}(H)v_n=nv_n,\quad
	\pi_{s,\varepsilon}(W^+)v_n=\dfrac{s+1+n}{2}v_{n+2}
	\]
	and $\pi_{s,\varepsilon}(r_\theta)v_n=\sigma_n(r_\theta)v_n=e^{\ii n\theta}v_n$.

	If
	\[
	s \not\in \ZZ\qquad \text{or} \qquad \begin{cases}s \in \ZZ \\ s \equiv \varepsilon \pmod 2\end{cases},
	\]
	then $\pi_{s,\varepsilon}$ is an irreducible $(\mathfrak{g}_{0,\CC},K_0)$-module. If there exists $\kappa \in \NN$ such that
	\[
	\begin{cases}
		s = \kappa-1\\
		\kappa \equiv \varepsilon \pmod 2
	\end{cases},
	\]
	then $\pi_{s,\varepsilon}=\pi_{\kappa-1,\varepsilon}$ is reducible. More precisely, we have $\pi_{0,1} \simeq D_1^- \oplus D_1^+$ if $\kappa=1$ and $\pi_{\kappa-1,\varepsilon} / (D_\kappa^- \oplus D_\kappa^+) \simeq \tau_{\kappa-2}$ if $\kappa \geq 2$. Here, for $\kappa\geq 2$, the representations $D_\kappa^+$ and $D_\kappa^-$ are discrete series representations with Blattner parameters $\kappa$ and $-\kappa$, respectively, and, for $\kappa=1$, they are limits of discrete series. We have bases $\{v_{\kappa+2j}^D\,|\, j=0,1,\cdots\}$ and $\{v_{-\kappa-2j}^D\,|\, j=0,1,\cdots\}$ of $D_\kappa^+$ and $D_\kappa^{-}$ such that
	\arrayst{1.5}
	\[
\begin{array}{lcl}
D_\kappa^+(W^-)v_{\kappa+2j}^D=-j\, v_{\kappa+2j-2}^D,
&\quad
&D_\kappa^-(W^-)v_{-\kappa-2j}^D=(\kappa+j)v_{-\kappa-2j-2}^D\\
D_\kappa^+(H)v_{\kappa+2j}^D=(\kappa+2j)v_{\kappa+2j}^D,
&\quad
&D_\kappa^-(H)v_{-\kappa-2j}^D=-(\kappa+2j)v_{-\kappa-2j}^D,\\
D_\kappa^+(W^+)v_{\kappa+2j}^D=(\kappa+j)v_{\kappa+2j+2}^D,
&\quad
&D_\kappa^-(W^+)v_{-\kappa-2j}^D=-jv_{-\kappa-2j+2}^D,\\
D_\kappa^+(r_\theta)v_{\kappa+2j}^D=\sigma_{\kappa+2j}(r_\theta)v_{\kappa+2j}^D,
&\quad
& D_\kappa^-(r_\theta)v_{-\kappa-2j}^D=\sigma_{-\kappa-2j}(r_\theta)v_{-\kappa-2j}^D
\end{array}
\]
\arrayst{1}

If $s=1-\kappa<0$, $\kappa \geq 2$ and $\kappa \equiv \varepsilon \pmod 2$, then $\tau_{\kappa-2}$ is a unique irreducible submodule of $\pi_{1-\kappa,\varepsilon}$ and we have $\pi_{1-\kappa,\varepsilon} /\tau_{\kappa-2} \simeq  D_\kappa^- \oplus D_\kappa^+$. The $(\mathfrak{g}_{0,\CC},K_0)$-module $\tau_{\kappa-2}$ has a basis $\{v_{\kappa-2j-2}^F\, |\, j=0,1,\cdots,\kappa-2\}$ such that
\arrayst{1.5}
\[
\begin{array}{ll}
\tau_{\kappa-2}(W^-)v_{\kappa-2j-2}^F=(j-\kappa+2) v_{\kappa-2j-4}^F,
&\tau_{\kappa-2}(H)v_{\kappa-2j-2}^F=(\kappa-2j-2)v_{\kappa-2j-2}^F,\\
\tau_{\kappa-2}(W^+)v_{\kappa-2j-2}^F=-j\, v_{\kappa-2j}^F,
&\tau_{\kappa-2}(r_\theta)v_{\kappa-2j-2}^F=\sigma_{\kappa-2j-2}(r_\theta)v_{\kappa-2j-2}^F.
\end{array}
\]
\arrayst{1}

\section{Shintani functions for $(SL(2,\CC),SL(2,\RR))$}
\label{ss:Shintani-functions}

In this section, we introduce Shintani functions
for the symmetric pair $(G,G_0)$ and derive a
system of difference-differential equations
satisfied by their radial parts.
By solving this system, we obtain an explicit
formula in terms of Jacobi polynomials.

\subsection{The space of Shintani functions}

In this subsection, we  define Shintani functionals and Shintani functions for the symmetric pair $(G,G_0)$.

Let $(\Pi,\cV_\Pi)$ and $(\pi,V_\pi)$ be smooth admissible representations of $G$ and $G_0$, respectively. By abuse of notation, we use the same symbols $\Pi$ and $\pi$ for their underlying Harish--Chandra modules of $K$-finite and $K_0$-finite vectors, respectively.

Denote by $C^\infty(G,V_\pi)$ the space of smooth $V_\pi$-valued functions on $G$. Then $G$ acts on $C^\infty(G, V_\pi)$ through right translation $R$ of $G$. Put
\[
C^\infty_\pi(G_0 \backslash G) = \set{\varphi \in C^\infty(G,V_\pi)\bigm| \varphi(hg) = \pi(h)\varphi(g),\ {}^\forall(h,g) \in G_0 \times G }
\]

We consider the space of Shintani functionals of type $(\Pi,\pi)$ defined by
\[
\mathcal{I}(\Pi,\pi) = \mathrm{Hom}_{(\mathfrak{g}_\CC,K)}(\Pi,C^\infty_\pi(G_0 \backslash G)).
\]
Let $(\tau,W_\tau)$ be a $K$-type of $\Pi$ and fix an embedding $\iota \in \mathrm{Hom}_K(\tau,\Pi)$. We define $\mathrm{Sh}(\Pi,\pi;\tau)$ by
\begin{align*}
\mathrm{Sh}(\Pi,\pi;\tau)
= \set{T \circ \iota \bigm| T \in \mathcal{I}(\Pi,\pi)} \subset \mathrm{Hom}_K(\tau,C^\infty_\pi(G_0 \backslash G)).
\end{align*}
An element of $\mathrm{Sh}(\Pi,\pi;\tau)$ is called a \emph{Shintani function} of type $(\Pi,\pi,\tau)$. Note that any Shintani function $S \in \mathrm{Sh}(\Pi,\pi;\tau)$ satisfies
\[
S[w](hgk)=\pi(h)S[\tau(k)w](g)\qquad \left(w \in W_\tau,\quad (h,g,k) \in G_0 \times G \times K\right),
\]
where we denote $S(w) \in C^\infty_\pi(G_0 \backslash G)$ by $S[w]$.

\begin{proposition}\label{proposition:Shintani-space}
Let $\Pi$ and $\pi$ be admissible representations of $G$ and $G_0$, respectively, and let $\tau$ be a $K$-type of $\Pi$. Fix an embedding
\[
 \iota\in\Hom_K(\tau,\Pi).
\]
Assume that $\Pi$ is irreducible. Then the restriction map
\[
 \cI(\Pi,\pi)
 \longrightarrow
 \mathrm{Sh}(\Pi,\pi;\tau),
 \qquad
 T\longmapsto T\circ\iota,
\]
is an isomorphism.
\end{proposition}

\begin{proof}
The map is surjective by the definition of
$\mathrm{Sh}(\Pi,\pi;\tau)$.
If $T\circ\iota=0$, then the nonzero subspace
$\iota(\tau)$ is contained in $\ker T$. Since $\Pi$ is irreducible, this implies $T=0$.
Hence the map is injective.
\end{proof}

\subsection{The generalized Cartan decomposition}

By means of the generalized Cartan decomposition,
we reduce the study of Shintani functions to that
of their radial coefficient functions on a
one-dimensional split torus.

Put
\[
\mathfrak{q} = \set{X \in \mathfrak{g}\, |\, \overline{X} = -X }
= \RR X_0 \oplus \RR X_2 \oplus \RR Y_2.
\]
We have $\mathfrak{g} = \mathfrak{g}_0 \oplus \mathfrak{q}$. Set $\mathfrak{a} = \mathfrak{p}\cap\mathfrak{q} = \RR Y_2$ and denote by $\mathfrak{A}$ the analytic subgroup of $G$ corresponding to $\mathfrak{a}$, that is,
\[
\mathfrak{A} = \set{
	\alpha_t = \mathrm{exp}(tY_2)=\mtx{rr}{\cosh t&\ii\sinh t\\ -\ii\sinh t & \cosh t} \biggm| t \in \RR}.
\]
Since $N_{G_0 \cap K}(\mathfrak{a})=Z_{G_0 \cap K}(\mathfrak{a})=G_0\cap K=K_0$, the Weyl group $W_{G_0 \cap K}(\mathfrak{a}) = N_{G_0 \cap K}(\mathfrak{a}) \slash Z_{G_0 \cap K}(\mathfrak{a})$ is trivial.

\begin{proposition}\label{proposition:HAK}
	Let $\Phi$ denote the map $G_0 \times \mathfrak{A} \times K \rightarrow G$ given by $(h,\alpha,k) \mapsto h \alpha k$. Then the following hold.
	\begin{enumerate}
		\item $\Phi$ is a surjective smooth map. In particular, $G=G_0\mathfrak{A}K$.
		\item $\Phi^{-1}(h \alpha k) =
		\set{(hx^{-1}, \alpha ,xk) \,|\, x \in K_0}$.
	\end{enumerate}
\end{proposition}
For the proof, we refer the reader to \cite[Theorem 2.4]{HS}.

\medskip

By the decomposition $G=G_0 \mathfrak{A}K$, any $S \in \mathrm{Hom}_K(\tau,C^\infty_\pi(G_0 \backslash G))$ is determined by the restriction $S[w]|_{\mathfrak{A}}$ for all $w \in W_\tau$.

\begin{lemma}\label{lemma:shift-decomposition}
For every $t\in\RR$, we have
\begin{align*}
Y^-
&=
\dfrac{1}{\cosh(2t)}
\Ad(\alpha_{-t})W^-
-\tanh(2t)X_\mathfrak{k}^-,\qquad
Y^+
=
-\dfrac{1}{\cosh(2t)}
\Ad(\alpha_{-t})W^+
-\tanh(2t)X_\mathfrak{k}^+.
\end{align*}
In particular,
\[
\mathfrak{g}_\CC
=
\Ad(\alpha_{-t})\mathfrak{g}_{0,\CC}
+\mathfrak{a}_\CC
+\mathfrak{k}_\CC
\qquad (t\in\RR).
\]
\end{lemma}

Lemma \ref{lemma:shift-decomposition} yields the following.

\begin{proposition}\label{proposition:Casimir elements}
	For any $t \in \RR$, the elements $\Omega_1 + \Omega_2$ and $\Omega_1-\Omega_2$ of $Z(\mathfrak{g}_\CC)$ can be expressed as follows.
	\begin{multline*}
		16(\Omega_1+\Omega_2) = Y_2^2 + 4 \tanh(2t)Y_2+H^2 + \dfrac{4}{\cosh^2(2t)}\left\{
		\mathrm{Ad}(\alpha_{-t})(W^+W^-) + X_\mathfrak{k}^- X_\mathfrak{k}^+ \right\} \\
		+ \dfrac{4 \tanh(2t)}{\cosh(2t)}\left\{
		\mathrm{Ad}(\alpha_{-t})W^-X_\mathfrak{k}^+
		- \mathrm{Ad}(\alpha_{-t})W^+ X_\mathfrak{k}^- \right\},
	\end{multline*}
	\begin{multline*}
		8(\Omega_1-\Omega_2) = -(Y_2 +2\tanh(2t))H
		- \dfrac{2}{\cosh(2t)}
		\left\{\mathrm{Ad}(\alpha_{-t})W^+X_\mathfrak{k}^-
		+ \mathrm{Ad}(\alpha_{-t})W^-X_\mathfrak{k}^+\right\}.\\
	\end{multline*}
\end{proposition}

\begin{proposition}\label{proposition:TrivProp1}
Let $\pi=\pi_{s,\varepsilon}$ and $\tau=\tau_n$.
\begin{enumerate}
\item If $n\not\equiv\varepsilon\pmod 2$, then
\[
\mathrm{Hom}_K(\tau_n,C^\infty_\pi(G_0\backslash G))=0.
\]
If $n\equiv\varepsilon\pmod 2$, then, for every $S\in\mathrm{Hom}_K(\tau_n,C^\infty_\pi(G_0\backslash G))$, there exist unique functions $\phi_j\in C^\infty(\RR)$, $0\leq j\leq n$, such that
\[
S[w_j^{(n)}](\alpha_t)=\phi_j(t)v_{2j-n}
\]
for every $t\in\RR$.
\item If $g=h\alpha_tk$ with $h\in G_0$, $t\in\RR$ and $k\in K$, and if $w \in W_\tau$ is expressed as
\[
\tau_n(k)w=\sum_{j=0}^n c_j(k,w)w_j^{(n)},
\]
then $S\in\mathrm{Hom}_K(\tau_n,C^\infty_\pi(G_0\backslash G))$ can be expressed as
\[
S[w](h\alpha_tk)
=\pi_{s,\varepsilon}(h)
\sum_{j=0}^n c_j(k,w)\phi_j(t)v_{2j-n}.
\]
In particular, $S$ is completely determined by the radial coefficient functions
$\phi_0,\cdots,\phi_n$.
\end{enumerate}
\end{proposition}

\begin{proof}
(1) For $S\in\mathrm{Hom}_K(\tau_n,C^\infty_\pi(G_0\backslash G))$ and $t\in\RR$, define
\[
S_t:W_n\longrightarrow V_{s,\varepsilon},\qquad S_t(w)=S[w](\alpha_t).
\]
Then it is easy to see that $S_t\in\mathrm{Hom}_{K_0}\left(\tau_n|_{K_0},\pi_{s,\varepsilon}|_{K_0}\right)$.

By definition, $S_t(w_j^{(n)}) \in V_{s,\varepsilon}$ and
\[
\pi(r_\theta)S_t(w_j^{(n)})
=S_t(\tau(r_\theta)w_j^{(n)})
=e^{\ii(2j-n)\theta}S_t(w_j^{(n)})
=\sigma_{2j-n}(r_\theta)S_t(w_j^{(n)}).
\]
If $n\not\equiv\varepsilon\pmod 2$, then $\sigma_{2j-n}$ does not appear in $\pi$. Thus $S_t(w_j^{(n)})=0$ for all $j$, that is, $S_t=0$ for all $t$. Since $G=G_0\mathfrak{A}K$, it follows that $S=0$. Otherwise, since $\sigma_{2j-n}$ appears in $\pi$ with multiplicity one, there exists $\phi_j \in C^\infty(\RR)$ such that $S_t(w_j^{(n)})=\phi_j(t)v_{2j-n}$.

(2) The identity
\[
S[w](h\alpha_tk)=\pi_{s,\varepsilon}(h)S[\tau_n(k)w](\alpha_t)
\]
yields the assertion.
\end{proof}

The (limit of) discrete series representations $D_\kappa^+$ and $D_\kappa^-$ appear as submodules of $\pi_{s,\varepsilon}$ if $s=\kappa-1 \in \ZZ$, $\kappa \geq 1$ and $\varepsilon \equiv \kappa \pmod 2$. Hence we have the following.

\begin{corollary}\label{corollary:TrivProp2}
Let $\tau=\tau_n$ and $\pi=D_\kappa^+$. If $n\not\equiv \kappa\pmod 2$ or
$\kappa>n$, then
\[
\mathrm{Hom}_K(\tau,C^\infty_\pi(G_0\backslash G))=0.
\]
If $n\equiv \kappa\pmod 2$ and $n\geq \kappa$, then any
$S\in\mathrm{Hom}_K(\tau,C^\infty_\pi(G_0\backslash G))$ has radial coefficient functions $\phi_j$ satisfying
\[
S[w_j^{(n)}](\alpha_t)=
\begin{cases}
	\phi_j(t)v_{2j-n}^D&(j=(\kappa+n)/2,\ldots,n)\\
	0&(j=0,\ldots,(\kappa+n)/2-1)
\end{cases}
\]
for every $t\in\RR$. In particular, if $n=\kappa$, then
\[
S[w_j^{(\kappa)}](\alpha_t)=
\begin{cases}
	\phi_\kappa(t)v_{\kappa}^D&(j=\kappa)\\
	0&(j=0,\ldots,\kappa-1)
\end{cases}
\]
\end{corollary}

\subsection{The difference-differential Casimir equations}

We derive a system of difference-differential
equations for the radial coefficient functions
by computing the radial parts of the two
Casimir operators of $G$.

By Proposition \ref{proposition:TrivProp1}, for each
$S\in\mathrm{Sh}(\Pi_{\nu,m},\pi_{s,\varepsilon};\tau_n)$ we define the radial coefficient
functions $\phi_j\in C^\infty(\RR)$ by
\[
S[w_j^{(n)}](\alpha_t)=\phi_j(t)v_{2j-n}\qquad \left(0\leq j\leq n\right).
\]

\begin{theorem}
	\label{theorem:CasimirEquations1}
	Let $n\geq|m|$ and $n\equiv m\equiv\varepsilon\pmod 2$. For
$S\in\mathrm{Sh}(\Pi_{\nu,m},\pi_{s,\varepsilon};\,\tau_n)$, define $\phi_j\in C^\infty(\RR)$ by
\[
S[w_j^{(n)}](\alpha_t)=\phi_j(t)v_{2j-n}.
\]
Then we have the following.
		\begin{enumerate}
			\item $-2(n-j+1)(s+2j-n-1)\dfrac{\tanh(2t)}{\cosh(2t)}\phi_{j-1}(t)\\
			+\left\{\dfrac{d^2}{dt^2}+4\tanh(2t)\dfrac{d}{dt}
			+\dfrac{s^2-n^2+8nj-8j^2+2n-1}{\cosh^2(2t)}
			+(n-2j)^2-\nu^2-m^2+4\right\}\phi_j(t)\\
			\hfill+2(j+1)(s-2j+n-1)\dfrac{\tanh(2t)}{\cosh(2t)}\phi_{j+1}(t)
			=0$,
			\item $-\dfrac{(n-j+1)(s+2j-n-1)}{\cosh(2t)}\phi_{j-1}(t)\\
			\hfill+\left\{(n-2j)\left(\dfrac{d}{dt}+2\tanh(2t)\right)-\nu m\right\}\phi_j(t)
			-\dfrac{(j+1)(s-2j+n-1)}{\cosh(2t)}\phi_{j+1}(t)=0$
			\end{enumerate}
			for all $j=0,\cdots,n$. Here we set $\phi_{-1}=\phi_{n+1}=0$.
\end{theorem}

We can easily verify the following lemma.

\begin{lemma}\label{Lemma:Actions}
Under the assumptions of Theorem \ref{theorem:CasimirEquations1}, we have:
\begin{enumerate}
\item For $t\in \RR$ and $w \in W_n$,
\[
R(Y_2)S[w](\alpha_t)=\dfrac{d}{dt}S[w](\alpha_t).
\]
\item For $g\in G$,
\[
R(H)S[w_j^{(n)}](g)=(2j-n)S[w_j^{(n)}](g)
\qquad (j=0,\ldots,n).
\]
In particular,
\[
R(H)S[w_j^{(n)}](\alpha_t)=(2j-n)\phi_j(t)v_{2j-n}
\qquad (j=0,\ldots,n).
\]
\item For $t\in\RR$,
\[
R(\mathrm{Ad}(\alpha_{-t})(W^+W^-))S[w_j^{(n)}](\alpha_t)
=\dfrac{s^2-(n-2j+1)^2}{4}\phi_j(t)v_{2j-n}
 \qquad (j=0,\ldots,n).
\]
\item For $g\in G$,
\[
R(X_\mathfrak{k}^- X_\mathfrak{k}^+)S[w_j^{(n)}](g)
=(n-j)(j+1)S[w_j^{(n)}](g)
\qquad (j=0,\ldots,n).
\]
In particular,
\[
R(X_\mathfrak{k}^- X_\mathfrak{k}^+)S[w_j^{(n)}](\alpha_t)
=(n-j)(j+1)\phi_j(t)v_{2j-n}
\qquad (j=0,\ldots,n).
\]
\item For $t \in \RR$,
\[
R(\mathrm{Ad}(\alpha_{-t})W^+X_\mathfrak{k}^-)S[w_j^{(n)}](\alpha_t)
=\dfrac{(n-j+1)(s+2j-n-1)}{2}\phi_{j-1}(t)v_{2j-n}
 \qquad (j=0,\ldots,n).
\]
\item For $t \in \RR$,
\[
R(\mathrm{Ad}(\alpha_{-t})W^-X_\mathfrak{k}^+)S[w_j^{(n)}](\alpha_t)
=\dfrac{(j+1)(s-2j+n-1)}{2}\phi_{j+1}(t)v_{2j-n}
 \qquad (j=0,\ldots,n).
\]
\end{enumerate}
Here $\phi_{-1}=\phi_{n+1}=0$.
\end{lemma}

\begin{proof}[Proof of Theorem \ref{theorem:CasimirEquations1}]
		Let $S\in\mathrm{Sh}(\Pi_{\nu,m},\pi_{s,\varepsilon};\,\tau_n)$. By Proposition \ref{proposition:Casimir elements} and Lemma \ref{Lemma:Actions}, we have
	\begin{align*}
		&16R(\Omega_1+\Omega_2)S[w_j^{(n)}](\alpha_t)\\
		&=\Big[
		-2(n-j+1)(s+2j-n-1)\dfrac{\tanh(2t)}{\cosh(2t)}\phi_{j-1}(t)
		+2(j+1)(s-2j+n-1)\dfrac{\tanh(2t)}{\cosh(2t)}\phi_{j+1}(t)\\
		&\hspace{2.1cm}+\left\{\dfrac{d^2}{dt^2}+4\tanh(2t)\dfrac{d}{dt}
		+\dfrac{s^2-n^2+8nj-8j^2+2n-1}{\cosh^2(2t)}
		+(n-2j)^2\right\}\phi_j(t)
		\Big] v_{2j-n},\\
		&8R(\Omega_1-\Omega_2)S[w_j^{(n)}](\alpha_t)\\
		&=\Big[
		-\dfrac{(n-j+1)(s+2j-n-1)}{\cosh(2t)}\phi_{j-1}(t)
		-\dfrac{(j+1)(s-2j+n-1)}{\cosh(2t)}\phi_{j+1}(t)\\
		&\hspace{8cm}+(n-2j)\left(\dfrac{d}{dt}+2\tanh(2t)\right)\phi_j(t)\Big]v_{2j-n}.
	\end{align*}
By the definition of $\mathrm{Sh}(\Pi_{\nu,m},\pi_{s,\varepsilon};\,\tau_n)$, we have the assertion.
\end{proof}

\subsection{An explicit formula for Shintani functions}

In this subsection, we specialize the Casimir
equations obtained above to the minimal $K$-type
of $\Pi_{\nu,m}$ with target representation
$D_\kappa^+$.
We show that the resulting system has a
one-dimensional solution space and give an
explicit formula for its generator in terms
of Jacobi polynomials.

Put
\[
 |m|=\kappa+2N,
 \qquad
 \nu^\sharp:=\frac{m}{|m|}\nu,
\]
where $\kappa \in \NN$ and $N\in\NN_0$. Thus the minimal $K$-type of $\Pi_{\nu,m}$ is
$\tau_{|m|}$.

For $0\leq r\leq N$, put
\[
 j_r=\frac{|m|+\kappa}{2}+r=\kappa+N+r,
 \qquad
 q_r=2j_r-|m|=\kappa+2r,
\]
and write
\[
 S[w_{j_r}^{(|m|)}](\alpha_t)
 =
 \varphi_r(t)v_{q_r}^D.
\]
We put
\[
 D=\frac{d}{dt},
 \qquad
 T=T(t)=\tanh(2t),
 \qquad
 U=U(t)=\frac{1}{\cosh(2t)}.
\]

For our purpose of proving an explicit formula for Shintani functions
of type
\[
 (\Pi_{\nu,m},D_\kappa^+,\tau_{|m|}),
\]
we specialize Theorem~\ref{theorem:CasimirEquations1} to
\[
 s=\kappa-1,
 \qquad
 n=|m|.
\]
Since
\[
 \nu m=\nu^\sharp |m|,
\]
we obtain
\begin{align}
&-4A_rTU\,\varphi_{r-1}(t)
-4B_rTU\,\varphi_{r+1}(t)
\notag\\
&\quad+
\Bigl[
 D^2+4TD
 +\bigl\{
   4N(\kappa+N+1)-8r(\kappa+r)
  \bigr\}U^2
\notag\\
&\hspace{3cm}
 -4(N-r)(\kappa+N+r)
 -(\nu^\sharp)^2+4
\Bigr]\varphi_r(t)
=0,
\label{eq:discrete-second-order-system}\\
&2A_rU\,\varphi_{r-1}(t)
+\Bigl\{
 q_r(D+2T)+\nu^\sharp |m|
\Bigr\}\varphi_r(t)
-2B_rU\,\varphi_{r+1}(t)
=0,
\label{eq:discrete-first-order-system}
\end{align}
where
\[
 A_r=(N-r+1)(\kappa+r-1),
 \qquad
 B_r=(r+1)(\kappa+N+r+1).
\]
Here
\[
 \varphi_{-1}=0,
 \qquad
 \varphi_{N+1}=0.
\]
In particular, for $0\leq r<N$,
\begin{align}
 \varphi_{r+1}
 =
 \frac{
 \{q_r(D+2T)+\nu^\sharp |m|\}\varphi_r
 +2A_rU\varphi_{r-1}
 }{
 2B_rU
 }.
 \label{eq:discrete-upward-recursion}
\end{align}

Writing $\Phi={}^t(\varphi_0,\ldots,\varphi_N)$, we denote the two systems above by
\[
 \scrC\Phi=0,
 \qquad
 \scrD\Phi=0,
\]
respectively. The matrix differential operators $\scrC$ and $\scrD$ are induced by
the two commuting central operators appearing in
Theorem~\ref{theorem:CasimirEquations1}. Consequently,
\[
 [\scrC,\scrD]=0.
\]
In particular,
\[
 \scrD\Phi=0
 \quad\Longrightarrow\quad
 \scrD(\scrC\Phi)=\scrC(\scrD\Phi)=0.
\]

For $0\leq r\leq N$, put
\[
 d_r=N-r,
 \qquad
 \alpha_r=\frac{\nu^\sharp-\kappa}{2}-r,
 \qquad
 \beta_r=-\frac{\nu^\sharp+\kappa}{2}-r,
\]
and
\[
 H_r
 =
 2^r\binom Nr
 \binom{\kappa+N+r}{r}^{-1}.
\]
Define
\begin{align*}
 \varphi_r^+(t)
 &=
 H_r e^{-\nu^\sharp t}U^{N-r+1}
 P_r^{(\alpha_r,\beta_r)}(T).
\end{align*}
In particular,
\begin{align}
 \varphi_0^+(t)
 &=
 e^{-\nu^\sharp t}U^{N+1}
 =
 \frac{e^{-\nu^\sharp t}}
 {\cosh(2t)^{N+1}}.
 \label{eq:discrete-highest-weight-minimal-radial}
\end{align}
Here $P_r^{(\alpha,\beta)}(x)$ is the Jacobi polynomial normalized so that
\[
 P_r^{(\alpha,\beta)}(1)
 =
 \frac{(\alpha+1)(\alpha+2)\cdots(\alpha+r)}{r!}.
\]
Equivalently,
\[
 P_r^{(\alpha,\beta)}(x)
 =
 2^{-r}\sum_{a=0}^r
 \binom{r+\alpha}{a}
 \binom{r+\beta}{r-a}
 (x-1)^{r-a}(x+1)^a.
\]
See \cite[18.5.8]{nist}. We shall use the following two standard
identities:
\begin{align}
 &\frac{d}{dx}P_r^{(\alpha,\beta)}(x)
 =
 \frac{r+\alpha+\beta+1}{2}
 P_{r-1}^{(\alpha+1,\beta+1)}(x),
 \label{eq:Jacobi-derivative-identity}\\
 &-(1-x^2)\frac{d}{dx}P_r^{(\alpha,\beta)}(x)
 +
 \{\alpha-\beta+(\alpha+\beta)x\}
 P_r^{(\alpha,\beta)}(x)
 =
 2(r+1)P_{r+1}^{(\alpha-1,\beta-1)}(x).
 \label{eq:Jacobi-raising-identity}
\end{align}
See \cite[18.9.15 and 18.9.16]{nist}.

We put
\[
 \Phi_{\nu,m}^+
 =
 {}^t(\varphi_0^+,\ldots,\varphi_N^+).
\]

Our purpose in this subsection is to prove the following.

\begin{theorem}
\label{theorem:discrete-highest-weight-Jacobi-solution}
We have
\[
 \ker\scrC\cap\ker\scrD
 =
 \CC\,\Phi_{\nu,m}^+.
\]
In particular, if $\Pi_{\nu,m}$ is irreducible, then
\[
 \dim_\CC\mathcal I(\Pi_{\nu,m},D_\kappa^+)\leq1.
\]
\end{theorem}

Put
\[
 L_+=D+\nu^\sharp+2(N+1)T,
 \qquad
 L_-=D-\nu^\sharp+2(1-\kappa-N)T.
\]
Then
\[
 L_+\varphi_0^+(t)=0.
\]

First we prove the following factorization lemma, which is the key
step in the proof of
Theorem~\ref{theorem:discrete-highest-weight-Jacobi-solution}.

\begin{lemma}
\label{lemma:discrete-lowest-component-factorization}
Suppose that $\Phi={}^t(\varphi_0,\ldots,\varphi_N)$
satisfies $\scrD\Phi=0$. Then $\scrC\Phi=0$ if and only if
\begin{align*}
 L_-L_+\varphi_0=0.
\end{align*}
\end{lemma}

\begin{proof}
Since $\scrD\Phi=0$, the equation for $r=0$ gives
\begin{align*}
 2B_0U\varphi_1
 =
 \{\kappa(D+2T)+\nu^\sharp |m|\}\varphi_0,
\end{align*}
where $\varphi_1=0$ if $N=0$.

Substituting this identity into the $r=0$ equation of
\eqref{eq:discrete-second-order-system} and using
$U^2=1-T^2$, we obtain
\begin{align*}
 (\scrC\Phi)_0
 =\Bigl[
 &D^2+(4-2\kappa)TD
 +4(N+1)-(\nu^\sharp)^2
 -2\nu^\sharp |m|T
 -4(N+1)(\kappa+N)T^2
 \Bigr]\varphi_0.
\end{align*}
Since $|m|=\kappa+2N$, the differential operator on
the right-hand side is exactly $L_-L_+$.
Consequently,
\[
 (\scrC\Phi)_0=L_-L_+\varphi_0.
\]
In particular, $\scrC\Phi=0$ implies
$L_-L_+\varphi_0=0$.

Conversely, suppose that $L_-L_+\varphi_0=0$.
Put
\[
 \Psi=\scrC\Phi={}^t(\psi_0,\ldots,\psi_N).
\]
By the identity above, $\psi_0=0$.
Since $\scrC$ and $\scrD$ commute and $\scrD\Phi=0$,
we also have
\[
 \scrD\Psi=0.
\]
For $0\leq r<N$, the $r$-th equation of
$\scrD\Psi=0$ determines $\psi_{r+1}$ uniquely
from $\psi_{r-1}$ and $\psi_r$, because
$B_r\neq0$ and $U(t)>0$ for all $t\in\RR$.
Starting from $\psi_{-1}=\psi_0=0$, induction gives
\[
 \psi_0=\psi_1=\cdots=\psi_N=0.
\]
Thus $\scrC\Phi=0$.
\end{proof}

\begin{proposition}
\label{proposition:discrete-top-Jacobi-verification}
The vector $\Phi_{\nu,m}^+$ satisfies
\[
 \scrC\Phi_{\nu,m}^+
 =
 \scrD\Phi_{\nu,m}^+
 =
 0.
\]
\end{proposition}

\begin{proof}
For $0\leq r\leq N$, put
\[
 F_r(t)=e^{-\nu^\sharp t}U^{d_r+1},
 \qquad
 P_r(x)=P_r^{(\alpha_r,\beta_r)}(x).
\]
Then
\[
 \varphi_r^+(t)=H_rF_r(t)P_r(T).
\]
Since
\[
 F_r'
 =
 \{-\nu^\sharp-2(d_r+1)T\}F_r,
\]
we have
\begin{align}
 (D+2T)\{F_r(t)P_r(T)\}
 =
 F_r(t)\left\{
 2U^2P_r'(T)
 -\nu^\sharp P_r(T)
 -2d_rTP_r(T)
 \right\}.
 \label{eq:FrPr-derivative}
\end{align}

Recall that
\[
 \frac{H_{r-1}}{H_r}
 =
 \frac{\kappa+N+r}{2(N-r+1)}
 \qquad (1\leq r\leq N)
\]
and
\[
 \frac{H_{r+1}}{H_r}
 =
 \frac{2d_r}{\kappa+N+r+1}
 \qquad (0\leq r<N).
\]
Together with the Jacobi derivative identity
\eqref{eq:Jacobi-derivative-identity}, these give
\[
 A_r\frac{H_{r-1}}{H_r}
 P_{r-1}^{(\alpha_r+1,\beta_r+1)}(T)
 =
 -(\kappa+N+r)P_r'(T)
\]
for $1\leq r\leq N$, and
\[
 B_r\frac{H_{r+1}}{H_r}
 =
 2d_r(r+1)
\]
for $0\leq r<N$.

Now substitute $\varphi_r^+=H_rF_rP_r(T)$ into
\eqref{eq:discrete-first-order-system}.
Using \eqref{eq:FrPr-derivative} and
\[
 q_r=\kappa+2r,
 \qquad
 |m|-q_r=2d_r,
\]
we find that the $r$-th component of
$\scrD\Phi_{\nu,m}^+$, divided by $2H_rF_r$,
is equal to
\begin{align*}
 -d_rU^2P_r'(T)
 +d_r(\nu^\sharp-q_rT)P_r(T)
 -2d_r(r+1)
 P_{r+1}^{(\alpha_r-1,\beta_r-1)}(T).
\end{align*}
This identity also holds at the boundary indices
$r=0$ and $r=N$, since $P_0'=0$ and $d_N=0$.

By the definitions of $\alpha_r$ and $\beta_r$,
\[
 \alpha_r-\beta_r=\nu^\sharp,
 \qquad
 \alpha_r+\beta_r=-q_r.
\]
Hence the Jacobi raising identity
\eqref{eq:Jacobi-raising-identity} shows that
the expression above vanishes.
Therefore
\[
 \scrD\Phi_{\nu,m}^+=0.
\]

Finally, by
\eqref{eq:discrete-highest-weight-minimal-radial},
we have
\[
 L_+\varphi_0^+=0,
\]
and hence $L_-L_+\varphi_0^+=0$.
Lemma~\ref{lemma:discrete-lowest-component-factorization}
now gives
\[
 \scrC\Phi_{\nu,m}^+=0.
\]
\end{proof}

\begin{lemma}
\label{lemma:discrete-upper-boundary-selects-Lplus}
Suppose that $\Phi={}^t(\varphi_0,\ldots,\varphi_N)$
satisfies $\scrC\Phi=\scrD\Phi=0$. Then
\[
 \varphi_0(t)
 =
 C\varphi_0^+(t)
 =
 Ce^{-\nu^\sharp t}U^{N+1}
\]
for some $C\in\CC$.
\end{lemma}

\begin{proof}
By Lemma~\ref{lemma:discrete-lowest-component-factorization},
we have
\[
 L_-L_+\varphi_0=0.
\]
Put
\[
 h(t)=e^{2\nu^\sharp t}U^{-|m|},
 \qquad
 g(t)=\int_0^t h(u)\,du.
\]
Since
\[
 L_+\varphi_0^+=0,
 \qquad
 L_-(\varphi_0^+h)=0,
\]
the general solution of $L_-L_+\varphi_0=0$ is
\[
 \varphi_0
 =
 C_0\varphi_0^+
 +
 C_1\varphi_0^+g,
 \qquad C_0,C_1\in\CC.
\]

By Proposition~\ref{proposition:discrete-top-Jacobi-verification},
$\Phi_{\nu,m}^+$ is a simultaneous solution.
Subtracting $C_0\Phi_{\nu,m}^+$ and dividing by $C_1$
if necessary, it suffices to show that no simultaneous
solution can have
\[
 \varphi_0=\varphi_0^+g.
\]

We therefore assume that $\varphi_0=\varphi_0^+g$.
The recurrence \eqref{eq:discrete-upward-recursion}
determines $\varphi_1,\ldots,\varphi_N$ uniquely.

For $0\leq r\leq N$, put
\[
 F_r(t)=e^{-\nu^\sharp t}U^{d_r+1}.
\]
We claim that there exist polynomials $X_r,Y_r$
such that
\[
 \varphi_r(t)
 =
 F_r(t)\{X_r(T)g(t)+Y_r(T)h(t)\}.
\]
Indeed, this holds for $r=0$ with
\[
 X_0=1,\qquad Y_0=0.
\]
Set $X_{-1}=Y_{-1}=0$.
Using
\[
 T'=2(1-T^2),
 \qquad
 h'=\{2\nu^\sharp+2|m|T\}h,
\]
substitution into
\eqref{eq:discrete-upward-recursion}
gives, for $0\leq r<N$,
\begin{align}
 B_rX_{r+1}
 &=
 q_r(1-T^2)X_r'
 +d_r(\nu^\sharp-q_rT)X_r
 +A_r(1-T^2)X_{r-1},
 \label{eq:discrete-second-branch-X-polynomial}\\
 2B_rY_{r+1}
 &=
 q_rX_r
 +2q_r(1-T^2)Y_r'
 +2j_r(\nu^\sharp+q_rT)Y_r
 +2A_r(1-T^2)Y_{r-1}.
 \label{eq:discrete-second-branch-Y-polynomial}
\end{align}
Here the primes denote differentiation with
respect to $T$. Since $B_r\neq0$, these relations
also prove the claim by induction.

The recurrence for $X_r$ coincides with the
recurrence satisfied by the Jacobi solution
in Proposition~\ref{proposition:discrete-top-Jacobi-verification}.
As $X_0=1$, we obtain
\begin{align}
 X_r(T)
 =
 H_rP_r^{(\alpha_r,\beta_r)}(T).
 \label{eq:discrete-second-branch-X-is-Jacobi}
\end{align}

We now examine the endpoint values of these polynomials.
Let $\sigma\in\{+1,-1\}$.
Evaluating
\eqref{eq:discrete-second-branch-X-polynomial}
and
\eqref{eq:discrete-second-branch-Y-polynomial}
at $T=\sigma$ gives
\begin{align*}
 B_rX_{r+1}(\sigma)
 &=
 d_r(\nu^\sharp-\sigma q_r)X_r(\sigma),\\
 2B_rY_{r+1}(\sigma)
 &=
 q_rX_r(\sigma)
 +2j_r(\nu^\sharp+\sigma q_r)Y_r(\sigma).
\end{align*}
Equivalently,
\begin{align}
 \binom{X_{r+1}(\sigma)}{Y_{r+1}(\sigma)}
 &=
 \cM_r(\sigma)
 \binom{X_r(\sigma)}{Y_r(\sigma)},
 \notag\\
 \cM_r(\sigma)
 &=
 \frac1{B_r}
 \begin{pmatrix}
  d_r(\nu^\sharp-\sigma q_r)&0\\[1mm]
  q_r/2&j_r(\nu^\sharp+\sigma q_r)
 \end{pmatrix}.
 \label{eq:discrete-second-branch-endpoint-matrix}
\end{align}

Next, consider the upper boundary equation of
$\scrD\Phi=0$.
Since $q_N=|m|$ and $\varphi_{N+1}=0$,
its left-hand side is
\[
 \cE_N(t)
 =
 2A_NU\varphi_{N-1}(t)
 +
 |m|(D+2T+\nu^\sharp)\varphi_N(t),
\]
where $\varphi_{-1}=0$ if $N=0$.

By \eqref{eq:discrete-second-branch-X-is-Jacobi},
the terms containing $g$ cancel, because
$\Phi_{\nu,m}^+$ satisfies $\scrD\Phi_{\nu,m}^+=0$.
The remaining terms give
\[
 \cE_N(t)
 =
 e^{\nu^\sharp t}U^{1-|m|}R_N(T),
\]
where
\begin{align*}
 R_N(T)
 &=
 |m|X_N(T)
 +2|m|(1-T^2)Y_N'(T)\\
 &\quad
 +2|m|(\nu^\sharp+|m|T)Y_N(T)
 +2A_N(1-T^2)Y_{N-1}(T).
\end{align*}
In particular,
\begin{align*}
 R_N(\sigma)
 =
 |m|
 \begin{pmatrix}
  1&2(\nu^\sharp+\sigma|m|)
 \end{pmatrix}
 \binom{X_N(\sigma)}{Y_N(\sigma)}.
\end{align*}

To compute this quantity, observe that
\[
 q_r+d_r=j_r,
 \qquad
 |m|-d_r=j_r.
\]
A direct calculation using these identities gives
\begin{align*}
 &\begin{pmatrix}
  1&2(\nu^\sharp+\sigma|m|)
 \end{pmatrix}
 \cM_r(\sigma)=
 \frac{j_r(\nu^\sharp+\sigma q_r)}{B_r}
 \begin{pmatrix}
  1&2(\nu^\sharp+\sigma|m|)
 \end{pmatrix}.
\end{align*}

Since
\[
 (X_0(\sigma),Y_0(\sigma))=(1,0),
\]
iteration of
\eqref{eq:discrete-second-branch-endpoint-matrix}
yields
\[
 R_N(\sigma)
 =
 |m|
 \prod_{r=0}^{N-1}
 \frac{j_r(\nu^\sharp+\sigma q_r)}{B_r}.
\]
Moreover,
\begin{align*}
 \prod_{r=0}^{N-1}\frac{j_r}{B_r}
 &=
 \prod_{r=0}^{N-1}
 \frac{\kappa+N+r}
 {(r+1)(\kappa+N+r+1)}
 =
 \frac{\kappa+N}{N!(\kappa+2N)}.
\end{align*}
Consequently,
\begin{align*}
 R_N(\sigma)
 =
 \frac{\kappa+N}{N!}
 \prod_{r=0}^{N-1}
 (\nu^\sharp+\sigma q_r).
\end{align*}

If $N=0$, the product is empty and
\[
 R_0(\sigma)=\kappa\neq0.
\]
Suppose that $N\geq1$.
Then
\begin{align*}
 R_N(1)=0
 &\quad\Longrightarrow\quad
 \nu^\sharp\in
 \{-q_0,\ldots,-q_{N-1}\},\\
 R_N(-1)=0
 &\quad\Longrightarrow\quad
 \nu^\sharp\in
 \{q_0,\ldots,q_{N-1}\}.
\end{align*}
Since $q_r=\kappa+2r>0$, these two sets are
disjoint. Therefore $R_N(1)$ and $R_N(-1)$
cannot both vanish.

Thus $R_N$ is not identically zero, and hence
$\cE_N$ is not identically zero.
This contradicts the upper boundary equation
$\cE_N=0$.

It follows that $C_1=0$, as required.
\end{proof}

\begin{proof}[Proof of Theorem~\ref{theorem:discrete-highest-weight-Jacobi-solution}]
By Proposition~\ref{proposition:discrete-top-Jacobi-verification},
we have
\[
 \Phi_{\nu,m}^+
 \in\ker\scrC\cap\ker\scrD.
\]
Conversely, let
$\Phi={}^t(\varphi_0,\ldots,\varphi_N)$
be a simultaneous solution.
By Lemma~\ref{lemma:discrete-upper-boundary-selects-Lplus},
\[
 \varphi_0=C\varphi_0^+
\]
for some $C\in\CC$.

Since $B_r\neq0$ and $U(t)>0$,
the recurrence
\eqref{eq:discrete-upward-recursion}
determines all remaining components uniquely
from $\varphi_0$.
Thus
\[
 \Phi=C\Phi_{\nu,m}^+.
\]
This proves the first assertion.

If $\Pi_{\nu,m}$ is irreducible, the restriction map
to its minimal $K$-type is injective by Proposition \ref{proposition:Shintani-space}. The multiplicity bound follows from the uniqueness
of the radial solution.
\end{proof}

\section{Existence of Shintani functionals}
\label{section:existence-Shintani-functionals}

In Section~\ref{ss:Shintani-functions}, we determine
the possible radial parts of Shintani functions.
The aim of this section is to show that these
solutions arise from actual Shintani functionals.
Following the approaches of Tsuzuki \cite{Tsuzuki3}
and Kobayashi--Speh \cite{KobayashiSpehII},
we construct intertwining operators by means of
open-orbit integrals and their analytic continuation.

Except in the last subsection, we assume
\begin{align}
 |m|=\kappa+2N,
 \quad
(\kappa\in\NN,\quad N\in\NN_0),
 \qquad
 \varepsilon\in\{0,1\}\quad \text{with}\quad \varepsilon\equiv\kappa\pmod2.
 \label{eq:existence-highest-weight-assumptions}
\end{align}
As in the preceding section, put
\[
 \nu^\sharp=\varsigma \nu,\qquad \varsigma=\varsigma_m=\frac{m}{|m|}.
\]

\subsection{Continuous Frobenius reciprocity}

We first reduce the construction of Shintani
functionals to that of continuous
$G_0$-intertwining operators by Frobenius reciprocity.

In this subsection, we regard $\Pi=\Pi_{\nu,m}$ and
$\pi=\pi_{s,\varepsilon}$ as Harish--Chandra modules, and write
$\Pi^\infty$ and $\pi^\infty$ for their Casselman--Wallach
globalizations.

Let
\begin{align*}
 \mathcal I^\infty(\Pi^\infty,\pi^\infty)
 =\operatorname{Hom}^{\mathrm{cont}}_G
 \left(
   \Pi^\infty,
   C^\infty_{\pi^\infty}(G_0\backslash G)
 \right).
\end{align*}

\begin{proposition}
\label{proposition:Shintani-functional-symmetry-breaking}
Evaluation at the identity gives a natural isomorphism
\begin{align*}
 \operatorname{ev}_{1}:
 \mathcal I^\infty(\Pi^\infty,\pi^\infty)
 \stackrel{\sim}{\longrightarrow}
 \operatorname{Hom}^{\mathrm{cont}}_{G_0}
 \left(\Pi^\infty|_{G_0},\pi^\infty\right),
 \qquad
 \operatorname{ev}_1(T)(v)=T(v)(I_2).
\end{align*}
Its inverse sends a continuous $G_0$-intertwining operator $\ell$ to
\begin{align}
 [T_\ell(v)](g)=\ell\bigl(\Pi^\infty(g)v\bigr)
 \qquad(v\in\Pi^\infty,\ g\in G).
 \label{eq:inverse-evaluation-Shintani}
\end{align}
Restricting a nonzero element of $\mathcal I^\infty(\Pi^\infty,\pi^\infty)$ to the $K$-finite
vectors yields a nonzero element of the algebraic space $\mathcal I(\Pi,\pi)$ defined above.
\end{proposition}

\begin{proof}
If $T\in\mathcal I^\infty(\Pi^\infty,\pi^\infty)$ and
$\ell_T(v)=T(v)(1)$, then for $h\in G_0$,
\begin{align*}
 \ell_T\bigl(\Pi^\infty(h)v\bigr)
 &=T\bigl(\Pi^\infty(h)v\bigr)(I_2)
 =[R(h)T(v)](I_2)\\
 &=T(v)(h)
 =\pi^\infty(h)T(v)(I_2)
 =\pi^\infty(h)\ell_T(v).
\end{align*}
Thus $\ell_T$ is a continuous $G_0$-intertwining operator.

Conversely, let $\ell$ be a continuous $G_0$-intertwining operator and define $T_\ell$ by \eqref{eq:inverse-evaluation-Shintani}. Smoothness of $\Pi^\infty$ and continuity of $\ell$ imply that $T_\ell(v)$ is a smooth $\pi^\infty$-valued function. Moreover,
\begin{align*}
 [T_\ell(v)](hg)
 &=\ell\bigl(\Pi^\infty(hg)v\bigr)
 =\pi^\infty(h)\ell\bigl(\Pi^\infty(g)v\bigr)
 =\pi^\infty(h) T_\ell(v)(g),
\end{align*}
that is, $T_\ell(v)\in C^\infty_{\pi^\infty}(G_0\backslash G)$. For $x\in G$,
\begin{align*}
 [T_\ell(\Pi^\infty(x)v)](g)
 =\ell\bigl(\Pi^\infty(gx)v\bigr)
 =T_\ell(v)(gx)
 =[R(x)T_\ell(v)](g),
\end{align*}
which proves $G$-equivariance.  The two constructions are inverse by direct
evaluation.

Finally, the $K$-finite vectors are dense in $\Pi^\infty$.
Hence a nonzero continuous intertwining $\ell$ cannot vanish on all $K$-finite vectors.
Since $T_\ell$ is $G$-equivariant, it maps
$K$-finite vectors to $K$-finite vectors.
Therefore the restriction of $T_\ell$ to $\Pi$ gives a nonzero element of $\mathcal I(\Pi,\pi)$.
\end{proof}

Thus it suffices to construct a nonzero $\ell \in \Hom_{G_0}^{\mathrm{cont}}(\Pi^\infty|_{G_0},\pi^\infty)$.

\subsection{Open-orbit operators with principal-series target}
\label{subsection:open-orbit-principal-SBO}

As a first step towards the construction of
Shintani functionals with discrete-series targets,
we construct meromorphic families of
$G_0$-intertwining operators between principal
series representations by using the two open
double cosets in $B\backslash G/B_0$.

For $z\in\CC$, put
\[
 \overline n(z)=
 \begin{pmatrix}1&0\\ z&1\end{pmatrix},
 \qquad
 g_+=\overline n(\ii),
 \qquad
 g_-=\overline n(-\ii).
\]
The right action of $G_0$ on $B\backslash G\simeq P^1(\CC)$ has two open orbits, which are represented by $Bg_+$ and $Bg_-$. They correspond to the upper and lower half-planes $\mathfrak{H}^+$ and $\mathfrak{H}^-$.

\begin{lemma}
\label{lemma:open-double-cosets-stabilizers}
The double cosets $Bg_+B_0$ and $Bg_-B_0$ are the two open double cosets of
$B\backslash G/B_0$, and
\begin{align*}
 B_0\cap g_\pm^{-1}Bg_\pm=M_0=\{\pm I_2\}.
\end{align*}
\end{lemma}

\begin{proof}
We identify $B\backslash G$ with $P^1(\CC)$ by
$Bg\mapsto g^{-1}\cdot\infty$. Since the $B_0$-orbits are $\mathfrak{H}^+$, $\mathfrak{H}^-$, $\RR$ and $\{\infty\}$ and $g_\pm^{-1}\cdot\infty=\pm\ii$, the first assertion follows.

The inclusion $M_0 \subset B_0 \cap g_\pm^{-1}B g_\pm$ is immediate. We prove the reverse inclusion. Write
\[
 b_0=\begin{pmatrix}a&b\\0&a^{-1}\end{pmatrix}\in B_0,
 \qquad (a\in\RR^\times,\ b\in\RR).
\]
For $z=\pm\ii$, the lower-left entry of
$\overline n(z)b_0\overline n(z)^{-1}$ is
\[
 z(a-a^{-1})-z^2b=\pm\ii(a-a^{-1})+b.
\]
It vanishes exactly when $a=\pm1$ and $b=0$, that is, $B_0\cap g_\pm^{-1}Bg_\pm \subset M_0$ and, hence $B_0\cap g_\pm^{-1}Bg_\pm=M_0$.
\end{proof}

On $M_0=\{\pm I_2\}$, we have
\[
 \chi_{\nu+2,m}(-I_2)=(-1)^m,
 \qquad
 \psi_{s+1,\varepsilon}(-I_2)=(-1)^{\varepsilon}.
\]
These characters agree by
\eqref{eq:existence-highest-weight-assumptions}. Hence, for every
$f\in\mathcal V_{\nu,m}$, the function
\[
 B_0 \rightarrow \CC,\qquad
 b\longmapsto
 \psi_{s+1,\varepsilon}(b)^{-1}f(g_\pm b)
\]
is left $M_0$-invariant and therefore becomes a function on
$M_0\backslash B_0$.

The orbit map induces a diffeomorphism
\[
 \iota_\pm:M_0\backslash B_0
 \stackrel{\sim}{\longrightarrow}\mathfrak H^\pm,
 \qquad
 M_0b\longmapsto b^{-1}(\pm\ii).
\]
If $b=n(x)a(y)$, then
\[
 \iota_\pm(M_0\,b)
 =
 -\frac{x}{y^2}\pm\frac{\ii}{y^2}.
\]

Let $d_rb$ be the right Haar measure on $B_0$ normalized by
\[
 d_rb=\frac{dx\,dy}{y},
 \qquad
 b=n(x)a(y),
 \qquad
 (x\in\RR,\ y>0).
\]
When $u=-x/y^2$, $v=1/y^2$, we have
\[
 \frac{dx\,dy}{y}
 =
 \frac{1}{2}\frac{du\,dv}{v^2}.
\]
Thus, under $\iota_\pm$, the measure $d_rb$ corresponds to
half the invariant hyperbolic measure on $\mathfrak H^\pm$.

For $f\in\mathcal V_{\nu,m}$, we define, initially in a convergence
chamber,
\begin{align}
\ell^\pm_{\Pi,\pi}(f)
 = \ell^\pm_{\nu,m;s,\varepsilon}(f)
 &=\int_{M_0\backslash B_0}
   \psi_{s+1,\varepsilon}(b)^{-1}f(g_\pm b)\,d_rb
 \notag\\
 &=\int_0^\infty\left(\int_\RR
   f\bigl(g_\pm n(x)a(y)\bigr)y^{-s-2}\,dx\right)dy.
 \label{eq:open-orbit-functional-integral}
\end{align}
Via the diffeomorphism $\iota_\pm$, this functional may be regarded as an integral over the corresponding half-plane
$\mathfrak H^\pm$.

\begin{lemma}
\label{lemma:radial-beta-integral}
For $\Re a>0$ and $\Re(b-a/2)>0$,
\[
 \int_0^\infty r^{a-1}(1+r^2)^{-b}\,dr
 =
 \frac{\Gamma\left(\frac{a}{2}\right)\Gamma\left(b-\frac{a}{2}\right)}
 {2\Gamma(b)}.
\]
In particular, for $A>0$ and $\Re b>1/2$,
\[
 \int_{\RR}(A+x^2)^{-b}\,dx
 =
 \sqrt{\pi}\,
 \frac{\Gamma\left(b-\frac{1}{2}\right)}{\Gamma(b)}
 A^{1/2-b}.
\]
\end{lemma}

\begin{proposition}
\label{proposition:open-orbit-absolute-convergence}
The integral \eqref{eq:open-orbit-functional-integral} converges absolutely
and defines a continuous functional on the smooth principal series whenever
\begin{align}
 \Re(\nu-s+1)>0,
 \qquad
 \Re(\nu+s+1)>0.
 \label{eq:open-orbit-convergence-chamber}
\end{align}
In particular, when $s=1-\kappa$, the convergence condition
\eqref{eq:open-orbit-convergence-chamber} reduces to
\[
  \Re\nu>\kappa-2.
\]
In the chamber \eqref{eq:open-orbit-convergence-chamber},
\begin{align}
 \ell^\pm_{\Pi,\pi}
 \bigl(\Pi(b_0)f\bigr)
 =\psi_{s+1,\varepsilon}(b_0)
  \ell^\pm_{\Pi,\pi}(f)
 \qquad(b_0\in B_0).
 \label{eq:open-orbit-functional-covariance}
\end{align}
\end{proposition}

\begin{proof}
If $g=\begin{pmatrix}*&*\\c&d\end{pmatrix}\in G$ , then
\[
 g \in N a(r) K,\qquad r^{-2}=|c|^2+|d|^2.
\]
The bottom row of $g_\pm n(x)a(y)$ is
\[
 \bigl(\pm\ii y,(1\pm\ii x)y^{-1}\bigr),
\]
whose squared norm is
\begin{align*}
 y^2+(1+x^2)y^{-2}.
\end{align*}
Thus
\[
 \left|f\bigl(g_\pm n(x)a(y)\bigr)\right|
 \leq C_f
 \left\{y^2+(1+x^2)y^{-2}\right\}^{-(\Re\nu+2)/2}.
\]
Therefore the absolute value of \eqref{eq:open-orbit-functional-integral} is bounded by a constant multiple of
\begin{align*}
 \int_0^\infty&\left(\int_\RR
 y^{\Re(\nu-s)}
 (1+x^2+y^4)^{-(\Re\nu+2)/2}\,dx\right)dy\\
 &=\sqrt{\pi}\frac{\Gamma\left(\frac{\Re \nu+1}{2} \right)}{\Gamma\left(\frac{\Re \nu+2}{2} \right)}\int_0^\infty y^{\Re(\nu-s)}(1+y^4)^{-(\Re \nu+1)/2}\, dy
\end{align*}
by Lemma \ref{lemma:radial-beta-integral}. The resulting $y$-integral converges at $0$ and $\infty$ precisely under the two conditions in \eqref{eq:open-orbit-convergence-chamber}.

For \eqref{eq:open-orbit-functional-covariance}, use the right invariance of $d_rb$ and the change of variables $b'=bb_0$.
\end{proof}

For $h\in G_0$, define
\begin{align*}
 [\cA^\pm_{\nu,m;s,\varepsilon}f](h)
 &=[\cA^\pm_{\Pi,\pi}f](h)
 =\ell^\pm_{\Pi,\pi}
 \bigl(\Pi(h)f\bigr).
\end{align*}
Then Proposition~\ref{proposition:open-orbit-absolute-convergence} yields that
\begin{align*}
 \cA^\pm_{\Pi,\pi}
 \in
 \operatorname{Hom}^{\mathrm{cont}}_{G_0}
 \left(
   \Pi^\infty|_{G_0},
   \pi^\infty
 \right)
\end{align*}
in the convergence chamber. Note that $B \backslash B g_\pm B_0 \simeq M_0 \backslash B_0$. Choose a nonnegative, nonzero smooth function $\phi \in C^\infty_c(M_0\backslash B_0)$. Define $f$ by
\[
f(b g_\pm b_0)
 =\chi_{\nu+2,m}(b)\psi_{s+1,\varepsilon}(b_0)\phi(M_0 b_0)
\]
on the corresponding open orbit $B g_\pm B_0$ and $f=0$ outside the open orbit. Then $f\in\mathcal V_{\nu,m}$ and
\begin{equation}
 [\cA^\pm_{\Pi,\pi}f](I_2)
 =\ell^\pm_{\Pi,\pi}(f)
 =\int_{M_0\backslash B_0}\phi(b)\,d_rb\,>\,0.
 \label{eq:symmetry-braking-operator-nonzero}
\end{equation}
Thus each operator $\mathcal A^\pm_{\Pi,\pi}$ is not identically zero in the convergence chamber.

Fix the compact pictures of the principal series representations. Put
\[
 \lambda_0=\frac{\nu+s-1}{2},
 \qquad
 \lambda_\infty=\frac{\nu-s-1}{2}.
\]

Let $\eta>0$, $R>1$ and define a finite open cover $\overline{\mathfrak H^\pm}=U^\pm_{\mathrm{fin}} \cup U^\pm_{\mathrm{int}} \cup U^\pm_\infty$ by
\begin{align*}
	U^\pm_{\mathrm{fin}}
	&=\{z \in \overline{\mathfrak H^\pm}\,|\,|z|<2R,\, 0\leq \pm\Im z<2\eta\},\\
	U^\pm_{\mathrm{int}}
	&=\{z \in \mathfrak H^\pm\,|\,|z|<2R,\, \pm\Im z>\eta \},\\
	U^\pm_\infty
	&=\{\infty\} \cup\{z \in \overline{\mathfrak H^\pm}\,|\,|z|>R\}.
\end{align*}
Choose a smooth partition of unity
\[
\chi^\pm_{\mathrm{fin}}
+
\chi^\pm_{\mathrm{int}}
+
\chi^\pm_\infty
=1
\]
subordinate to this cover.  This decomposes $\ell^\pm_{\nu,m;s,\varepsilon}$ into three localized terms. Since the support of $\chi^\pm_{\mathrm{int}}$ is compactly contained in $\mathfrak H^\pm$, the interior term is well defined for all $(\nu,s)$ and depends holomorphically on these parameters. Therefore it remains to analyze the finite-boundary term and the term near infinity.

\begin{lemma}
\label{lemma:local-form-open-orbit-kernels}
With the above localization, the two boundary terms have the following
local forms.
\begin{enumerate}
\item In the finite chart
\[
z=u\pm\ii v,
\qquad v\geq0,
\]
the finite-boundary term is of the form
\[
\iint
v^{\lambda_0}
a_\pm(u,v)\,du\,dv.
\]
\item In the chart at infinity
\[
w=-z^{-1}=p\pm\ii q,
\qquad q\geq0,
\]
and after the real polar blow-up
\[
p=r\cos\theta,
\quad
q=r\sin\theta,
\qquad
r\geq0,\quad 0\leq\theta\leq\pi,
\]
the localized term is of the form
\[
\iint
r^{\lambda_\infty}
(\sin\theta)^{\lambda_0}
a_{\infty,\pm}(r,\theta)\,
dr\,d\theta.
\]
\end{enumerate}
Here $a_\pm$ and $a_{\infty,\pm}$ are smooth and compactly supported
in the corresponding local charts.  Under the fixed compact-picture
realizations, they depend continuously and linearly on $f$ and
holomorphically on the parameters.
\end{lemma}

\begin{proof}
Let $\ell^\pm_{\mathrm{fin}}$ and $\ell^\pm_\infty$ denote the terms
obtained by localizing $\ell^\pm_{\nu,m;s,\varepsilon}$ with
$\chi^\pm_{\mathrm{fin}}$ and $\chi^\pm_\infty$, respectively.

We first consider $\ell^\pm_{\mathrm{fin}}$. Under the identification
\[
 B\backslash G\simeq\mathbb P^1(\CC),
 \qquad
 Bg\longmapsto g^{-1}\infty,
\]
write
\[
 z=u\pm\ii v,
 \qquad (u \in \RR,\quad v>0).
\]
Put
\[
 s_\pm(u,v)
 =
 \begin{pmatrix}
  0&-1\\
  1&-u\mp\ii v
 \end{pmatrix}.
\]
Then
\[
 s_\pm(u,v)^{-1}\infty=u\pm\ii v.
\]
A direct calculation gives
\[
 g_\pm n(x)a(y)
 =
 n(\mp\ii)\,a(v^{1/2})
 \begin{pmatrix}
  \mp\ii&0\\
  0&\pm\ii
 \end{pmatrix}
 s_\pm(u,v),\qquad
 u=-\frac{x}{y^2},\quad v=\frac{1}{y^2}.
\]
Hence
\[
 f\bigl(g_\pm n(x)a(y)\bigr)
 =
 c_{\pm,m}\,v^{(\nu+2)/2}
 f\bigl(s_\pm(u,v)\bigr),
 \qquad
 c_{\pm,m}=(\mp\ii)^m.
\]
Moreover,
\[
 dx\,dy
 =
 \frac{v^{-5/2}}{2}\,du\,dv,
 \qquad
 y^{-s-2}
 =
 v^{(s+2)/2}.
\]
Therefore
\[
 \ell^\pm_{\mathrm{fin}}(f)
 =
 \frac{c_{\pm,m}}2
 \iint
 v^{(\nu+s-1)/2}
 \chi^\pm_{\mathrm{fin}}(u\pm\ii v)
 f\bigl(s_\pm(u,v)\bigr)
 \,du\,dv.
\]
Since $\lambda_0=(\nu+s-1)/2$, this is of the form
\[
 \iint
 v^{\lambda_0}a_\pm(u,v)\,du\,dv,
\]
where
\[
 a_\pm(u,v)
 =a_\pm(u,v;f)
 :=
 \frac{c_{\pm,m}}2
 \chi^\pm_{\mathrm{fin}}(u\pm\ii v)
 f\bigl(s_\pm(u,v)\bigr).
\]
The function $a_\pm$ is smooth up to $v=0$, and the cutoff makes it
compactly supported in the finite chart.

We next consider $\ell^\pm_\infty$. Use the coordinate
\[
 w=-z^{-1}=p\pm\ii q,
 \qquad (p \in \RR,\quad q>0),
\]
so that $w=0$ corresponds to $z=\infty$. Let
$\widetilde\chi^\pm_\infty$ denote $\chi^\pm_\infty$ expressed in the
$w$-chart; thus $\widetilde\chi^\pm_\infty$ is smooth at $w=0$.

A direct calculation gives
\[
 g_\pm n(x)a(y)
 =
 n\left(\frac{p}{q\pm\ii p}\right)
 a(q^{1/2})
 \begin{pmatrix}
  \frac{q\mp\ii p}{(p^2+q^2)^{1/2}}&0\\[2mm]
  0&
  \frac{q\pm\ii p}{(p^2+q^2)^{1/2}}
 \end{pmatrix}
 \overline{n}(w),
 \qquad
 x=\frac{p}{q},
 \quad
 y=\left(\frac{p^2+q^2}{q}\right)^{1/2}.
\]
Consequently,
\[
 f\bigl(g_\pm n(x)a(y)\bigr)
 =
 c_{\pm,m}(p,q)\,
 q^{(\nu+2)/2}
 f\bigl(\overline{n}(w)\bigr),
 \qquad
 c_{\pm,m}(p,q)
 =
 \left(
 \frac{q\mp\ii p}{(p^2+q^2)^{1/2}}
 \right)^m.
\]
Also,
\[
 dx\,dy
 =
 \frac{q^{-5/2}(p^2+q^2)^{1/2}}{2}\,dp\,dq,
 \qquad
 y^{-s-2}
 =
 \left(\frac{q}{p^2+q^2}\right)^{(s+2)/2}.
\]
It follows that
\[
 \ell^\pm_\infty(f)
 =
 \frac12
 \iint
 q^{(\nu+s-1)/2}
 (p^2+q^2)^{-(s+1)/2}
 c_{\pm,m}(p,q)\,
 \widetilde\chi^\pm_\infty(w)\,
 f\bigl(\overline{n}(w)\bigr)
 \,dp\,dq.
\]

Write
\[
 p=r\cos\theta,
 \qquad
 q=r\sin\theta,
 \qquad
 r>0,
 \quad
 0<\theta<\pi.
\]
Since
\[
 dp\,dq=r\,dr\,d\theta,
 \qquad
 c_{\pm,m}(p,q)
 =
 (\mp\ii)^m e^{\pm\ii m\theta},
\]
we obtain
\[
 \ell^\pm_\infty(f)
 =
 \frac{(\mp\ii)^m}{2}
 \iint
 r^{(\nu-s-1)/2}
 (\sin\theta)^{(\nu+s-1)/2}
 e^{\pm\ii m\theta}
 \widetilde\chi^\pm_\infty(re^{\pm\ii\theta})
 f\bigl(\overline{n}(re^{\pm\ii\theta})\bigr)
 \,dr\,d\theta.
\]
Since $\lambda_\infty=(\nu-s-1)/2$, $\lambda_0=(\nu+s-1)/2$, this is of the form
\[
 \iint
 r^{\lambda_\infty}
 (\sin\theta)^{\lambda_0}
 a_{\infty,\pm}(r,\theta)
 \,dr\,d\theta,
\]
where
\[
 a_{\infty,\pm}(r,\theta)
 =a_{\infty,\pm}(r,\theta;f)
 :=
 \frac{(\mp\ii)^m}{2}
 e^{\pm\ii m\theta}
 \widetilde\chi^\pm_\infty(re^{\pm\ii\theta})
 f\bigl(\overline{n}(re^{\pm\ii\theta})\bigr).
\]
This function is smooth on the real blow-up up to $r=0$, and the cutoff
makes it compactly supported there.

For fixed $(\nu,s)$, the maps
\[
 f\longmapsto a_\pm(-,-;f),
 \qquad
 f\longmapsto a_{\infty,\pm}(-,-;f)
\]
are continuous linear maps from the fixed compact-picture Fr\'echet space to the corresponding spaces of compactly supported smooth functions. For fixed $f$, the coefficient functions depend
holomorphically on $\nu$ (and are independent of $s$).
\end{proof}

We have meromorphic continuation of the principal series family as follows.

\begin{theorem}
\label{theorem:open-orbit-SBO-meromorphic-continuation}
The operators
$\cA^\pm_{\nu,m;s,\varepsilon}$ admit meromorphic
continuation in $(\nu,s)\in\CC^2$ as continuous $G_0$-intertwining
operators
\[
 \Pi_{\nu,m}^\infty|_{G_0}
 \longrightarrow
 \pi_{s,\varepsilon}^\infty.
\]
Both meromorphic families are nonzero.
\end{theorem}

\begin{proof}
By Lemma~\ref{lemma:local-form-open-orbit-kernels} and the standard meromorphic continuation of one-sided power distributions, applied to the variables $v$, $r$, and to local defining functions at $\theta=0$, $\pi$, the localized integrals admit meromorphic continuation in $(\nu,s)$.
Since the smooth coefficients depend continuously and linearly on the section in the compact-picture Fr\'echet topology, $\ell^\pm_{\nu,m;s,\varepsilon}$ admits meromorphic continuation
as a family of continuous linear functionals.

The identity \eqref{eq:open-orbit-functional-covariance} holds in the convergence chamber. Therefore, by meromorphic continuation, \eqref{eq:open-orbit-functional-covariance} extends to the identity of meromorphic families. It follows that $\cA^\pm_{\nu,m;s,\varepsilon}$ forms a meromorphic family of continuous $G_0$-intertwining operators. Finally, both families are nonzero, since each is nonzero in the convergence chamber by the argument near \eqref{eq:symmetry-braking-operator-nonzero}.
\end{proof}

\subsection{The positive discrete-series quotient and extremal coefficients}
\label{subsection:passage-discrete-quotient}

We now specialize the target principal series
representation $\pi_{s,\varepsilon}$ to
$s=1-\kappa$ and pass to its discrete-series
quotient $D_\kappa^+$.
To establish the holomorphy and nonvanishing
of the resulting family in the next subsection,
we explicitly compute its coefficients on the
highest-weight lines of the $K$-types occurring
in $\Pi_{\nu,m}$.

Put
\[
 F_\kappa=
 \begin{cases}
  \tau_{\kappa-2},&\kappa\geq2,\\
  0,&\kappa=1.
 \end{cases}
\]
Then
\[
 \pi_{1-\kappa,\varepsilon}/F_\kappa
 \simeq D_\kappa^-\oplus D_\kappa^+.
\]
Here $D_1^\pm$ are the two limits of discrete series.

We first describe explicitly the composition of the quotient map and the projection onto $D_\kappa^+$.

\begin{lemma}
\label{lemma:quotient-map-K-types}
There exists a continuous $G_0$-intertwining map
\[
 q_\kappa^+:
 \pi_{1-\kappa,\varepsilon}^\infty
 \longrightarrow
 D_\kappa^{+,\infty},
\]
uniquely normalized by
\[
 q_\kappa^+(v_\kappa)=v_\kappa^D.
\]
It satisfies
\begin{align*}
 q_\kappa^+(v_{\kappa+2r})
 &=
 \binom{\kappa+r-1}{r}\,
 v_{\kappa+2r}^D
 && (r\geq0),\\
 q_\kappa^+(v_j)
 &=0
 &&
 (j<\kappa,\quad j\equiv\varepsilon\!\!\pmod 2).
\end{align*}
\end{lemma}

\begin{proof}
Write
\[
 q_\kappa^+(v_{\kappa+2r})
 =\begin{cases}
	c_rv_{\kappa+2r}^D&(r \geq 0),\\
	0&(r<0),
 \end{cases}
\]
where $c_0=1$ and $c_r \in \CC$ for $r>0$. We have
\[
 \pi_{1-\kappa,\varepsilon}(W^+)v_{\kappa+2r}
 =
 (r+1)v_{\kappa+2r+2},
\]
whereas
\[
 D_\kappa^+(W^+)v_{\kappa+2r}^D
 =
 (\kappa+r)v_{\kappa+2r+2}^D.
\]
Thus
\[
 (r+1)c_{r+1}
 =
 (\kappa+r)c_r,
 \qquad
 c_0=1,
\]
that is, we have
\[
 c_r=\binom{\kappa+r-1}{r}.
 \qedhere
\]
\end{proof}

Define
\begin{align*}
 \cB_\nu^+
 &=
 q_\kappa^+\circ
 \cA^{-\varsigma}_{\nu,m;1-\kappa,\varepsilon}
 :
 \Pi_{\nu,m}^\infty|_{G_0}
 \longrightarrow
 D_\kappa^{+,\infty}.
\end{align*}
By Theorem~\ref{theorem:open-orbit-SBO-meromorphic-continuation},
this is a meromorphic family of continuous $G_0$-intertwining operators.
We determine its coefficients on the highest-weight lines of the
$K$-types occurring in $\Pi_{\nu,m}$.

For $L\in\NN_0$, put
\[
 n_L=|m|+2L,\qquad
 a_L=\frac{n_L+m}{2},\qquad
 b_L=\frac{n_L-m}{2}.
\]
Thus $a_L,b_L\in\NN_0$, $a_L+b_L=n_L$, and
\[
 (a_L,b_L)=
 \begin{cases}
 (|m|+L,L),&m>0,\\
 (L,|m|+L),&m<0.
 \end{cases}
\]

Let $\{\lambda_i^{(n)}\}_{i=0}^n$ be the dual basis to
$\{z_1^{n-i}z_2^i\}_{i=0}^n$ of $W_n$.  Define
$\mathbf e_{\nu,m}^{[L]}\in\cV_{\nu,m}$ by prescribing its
restriction to $K$ as
\[
 \mathbf e_{\nu,m}^{[L]}(k)
 =(-1)^{n_L}\ii^{-b_L}\binom{n_L}{b_L}^{-1}
 \lambda_{b_L}^{(n_L)}
 \left(\tau_{n_L}(k)w_{n_L}^{(n_L)}\right)
 \qquad(k\in K).
\]
Since $a_L-b_L=m$, this coefficient has the required left
$M$-equivariance.  Our normalization gives
$\mathbf e_{\nu,m}^{[L]}(I_2)=1$.

\begin{lemma}
\label{lemma:bottom-row-extremal-vector}
For $g=\begin{pmatrix}a&b\\c&d\end{pmatrix}\in G$,
we have
\begin{align}
 \mathbf{e}_{\nu,m}^{[L]}(g)
 =
 \ii^{-n_L}
 \frac{
 (\overline{c}+\ii\overline{d})^{a_L}
 (c+\ii d)^{b_L}
 }{
 (|c|^2+|d|^2)^{(\nu+n_L+2)/2}
 }.
 \label{eq:higher-bottom-row-extremal-vector}
\end{align}
Consequently, if $\delta\in\{+1,-1\}$ and
$g_\delta=\overline n(\delta\ii)$, then
\begin{align}
 &\mathbf{e}_{\nu,m}^{[L]}
 \bigl(g_\delta n(x)a(y)\bigr)
 =
 \ii^{-n_L}y^{\nu+2}
 \frac{
 \{\delta x+\ii(1-\delta y^2)\}^{a_L}
 \{-\delta x+\ii(1+\delta y^2)\}^{b_L}
 }{
 (x^2+1+y^4)^{(\nu+n_L+2)/2}
 }.
 \label{eq:higher-extremal-vector-open-orbit}
\end{align}
\end{lemma}

\begin{proof}
Write the Iwasawa decomposition of $g$ as $g=n(z)a(y)k$, and put
\[
 \rho=(|c|^2+|d|^2)^{1/2},\qquad
 y=\rho^{-1},\qquad
 k=\rho^{-1}\begin{pmatrix}\bar d&-\bar c\\c&d\end{pmatrix}.
\]
Since $w_{n_L}^{(n_L)}=(-1)^{n_L}(z_1+\ii z_2)^{n_L}$,
\[
 \tau_{n_L}(k)w_{n_L}^{(n_L)}
 =(-1)^{n_L}\rho^{-n_L}
 \bigl\{(\bar d-\ii\bar c)z_1+(c+\ii d)z_2\bigr\}^{n_L}.
\]
Applying $\lambda_{b_L}^{(n_L)}$ and using
$\bar d-\ii\bar c=-\ii(\bar c+\ii\bar d)$, we obtain
\[
 \mathbf e_{\nu,m}^{[L]}(k)
 =\ii^{-n_L}\rho^{-n_L}
 (\bar c+\ii\bar d)^{a_L}(c+\ii d)^{b_L}.
\]
The inducing factor $y^{\nu+2}=\rho^{-(\nu+2)}$ proves
\eqref{eq:higher-bottom-row-extremal-vector}.  Substituting
$g=g_\delta n(x)a(y)$ gives
\eqref{eq:higher-extremal-vector-open-orbit}.
\end{proof}

Normalize the compact-picture vector $v_{n_L}$ in
$\pi_{1-\kappa,\varepsilon}$ by $v_{n_L}(I_2)=1$. Since
$\cA^\pm_{\nu,m;1-\kappa,\varepsilon}$ are $K_0$-intertwining,
we may write
\begin{align*}
 \cA^\pm_{\nu,m;1-\kappa,\varepsilon}
 (\mathbf{e}_{\nu,m}^{[L]})
 =
 c^\pm_{\nu,m,L}v_{n_L},
\end{align*}
where
\[
 c^\pm_{\nu,m,L}
 =
 \ell^\pm_{\nu,m;1-\kappa,\varepsilon}
 (\mathbf{e}_{\nu,m}^{[L]}).
\]

Put
\[
 \alpha=\frac{\nu+\kappa}{2},
 \qquad
 p_L=\frac{\nu+n_L+2}{2}
 =\alpha+N+L+1,\qquad
 C_{\nu,m,\kappa,L}
 =
 \frac{\pi\Gamma(\alpha)}
 {2^{\alpha+1}\Gamma(p_L)},
\]
and
\[
 C_{\nu,m,\kappa}=C_{\nu,m,\kappa,0}.
\]
Moreover we set
\[
z_j=\frac{\nu+\kappa+2-2j}{4},\qquad
P_{\kappa,|m|}(\nu)=\sum_{j=0}^{|m|}\binom{|m|}{j}(z_j)_N.
\]
Since $(z_j)_N=4^{-N}\nu^N+O(\nu^{N-1})$, we have
\[
  P_{\kappa,|m|}(\nu)
  =4^{-N}\nu^N\sum_{j=0}^{|m|}\binom {|m|}{j}+O(\nu^{N-1})
  =2^\kappa\nu^N+O(\nu^{N-1}).
\]
In particular, $P_{\kappa,|m|}$ is not identically zero.

\begin{proposition}
\label{proposition:open-orbit-extremal-coefficient}
For every $L\in\NN_0$, as identities of meromorphic families in $\nu$,
we have
\begin{align}
 \cA^\varsigma_{\nu,m;1-\kappa,\varepsilon}
 (\mathbf{e}_{\nu,m}^{[L]})
 &=
 0,
 \label{eq:positive-orbit-extremal-zero}\\
 \cA^{-\varsigma}_{\nu,m;1-\kappa,\varepsilon}
 (\mathbf{e}_{\nu,m}^{[L]})
 &=
 C_{\nu,m,\kappa,L}
 \frac{(N+L)!}{N!}
 P_{\kappa,|m|}(\nu)v_{n_L}.
 \label{eq:negative-orbit-extremal-coefficient}
\end{align}
Consequently,
\begin{align}
 \cB_\nu^+(\mathbf{e}_{\nu,m}^{[L]})
 &=
 C_{\nu,m,\kappa,L}
 P_{\kappa,|m|}(\nu)
 \frac{(N+L)!}{N!}
 \binom{\kappa+N+L-1}{N+L}
 v_{n_L}^D.
 \label{eq:quotient-nonzero-on-extremal-vector}
\end{align}
In particular, $\cB_\nu^+$ is not identically zero.
\end{proposition}

\begin{proof}
It suffices to prove the identities in the convergence region
\[
 \Re\nu>\kappa-2,
\]
since both sides extend meromorphically in $\nu$.

By $K_0$-equivariance, the coefficient of $v_{n_L}$ is the scalar
\[
 c^\delta_{\nu,m,L}
 =\ell^\delta_{\nu,m;1-\kappa,\varepsilon}
 (\mathbf e_{\nu,m}^{[L]})
 \qquad(\delta\in\{+1,-1\}).
\]
Inserting \eqref{eq:higher-extremal-vector-open-orbit} into
\eqref{eq:open-orbit-functional-integral}, setting $u=y^2$ and
$z=x+\ii u$, gives
\[
 c^\delta_{\nu,m,L}
 =\frac{\ii^{-n_L}}2\iint_{\mathfrak H}
 u^{\alpha-1}
 \frac{(\ii+\delta\bar z)^{a_L}
       (\ii-\delta\bar z)^{b_L}}
      {(1+|z|^2)^{p_L}}\,dx\,du.
\]

Define $a_{L,j}$ by
\[
 Q_L(X):=(1+X)^{|m|+L}(1-X)^L
 =\sum_{j=0}^{n_L}a_{L,j}X^j.
\]
Since
\[
 (1+X)^{a_L}(1-X)^{b_L}=Q_L(\varsigma X),
\]
we have
\[
 (\ii+\delta\bar z)^{a_L}(\ii-\delta\bar z)^{b_L}
 =\ii^{n_L}\sum_{j=0}^{n_L}
 a_{L,j}(-\ii\varsigma\delta)^j\bar z^{\,j}.
\]
Writing $z=re^{\ii\theta}$, we obtain
\[
 c^\delta_{\nu,m,L}
 =\frac12\sum_{j=0}^{n_L}
 a_{L,j}(-\ii\varsigma\delta)^jR_j^{[L]}A_j,
\]
where
\[
 R_j^{[L]}=\int_0^\infty
 r^{\alpha+j}(1+r^2)^{-p_L}\,dr,
 \qquad
 A_j=\int_0^\pi
 (\sin\theta)^{\alpha-1}e^{-\ii j\theta}\,d\theta.
\]
By Lemma~\ref{lemma:radial-beta-integral} and the
Fourier--Beta integral \cite[Eq.~5.12.6]{nist},
\begin{align*}
 R_j^{[L]}
 &=\frac{\Gamma((\alpha+j+1)/2)
          \Gamma(p_L-(\alpha+j+1)/2)}{2\Gamma(p_L)},\\
 A_j
 &=\frac{\pi\ii^{-j}\Gamma(\alpha)}
         {2^{\alpha-1}\Gamma((\alpha+j+1)/2)
           \Gamma((\alpha-j+1)/2)}.
\end{align*}
Using
\[
 \frac{\alpha-j+1}{2}=z_j,\qquad
 p_L-\frac{\alpha+j+1}{2}=z_j+N+L,
\]
we obtain the finite-sum identity
\begin{align*}
 c^\delta_{\nu,m,L}
 =C_{\nu,m,\kappa,L}
 \sum_{j=0}^{n_L}a_{L,j}(-\varsigma\delta)^j(z_j)_{N+L}.
\end{align*}

First, take $\delta=\varsigma$.  Since
\[
 Q_L(-X)=(1-X)^{|m|+L}(1+X)^L,
\]
we have
\[
 \sum_{j=0}^{n_L}(-1)^ja_{L,j}(z_j)_{N+L}
 =\sum_{s=0}^L\binom{L}{s}
   \sum_{r=0}^{|m|+L}(-1)^r\binom{|m|+L}{r}
   (z_{r+s})_{N+L}.
\]
For each fixed $s$, the last Pochhammer symbol is a polynomial
in $r$ of degree $N+L<|m|+L$.  Thus the inner sum is zero
by the vanishing of finite differences of order greater than the
degree.  This proves \eqref{eq:positive-orbit-extremal-zero}.

Next, take $\delta=-\varsigma$.  On a sufficiently small disk
around the origin, choose the branch of $\log(1-t)$ satisfying
$\log(1)=0$.  By Cauchy's formula, for a small positively oriented
circle $\gamma$ around the origin,
\[
 (z)_{N+L}
 =\frac{(N+L)!}{2\pi\ii}\int_\gamma
 (1-t)^{-z}t^{-N-L-1}\,dt.
\]
Put $A=(\nu+\kappa+2)/4$.  Since $z_j=A-j/2$,
\begin{align*}
 \sum_{j=0}^{n_L}a_{L,j}(z_j)_{N+L}
 &=\frac{(N+L)!}{2\pi\ii}\int_\gamma
 (1-t)^{-A}
 \biggl\{\sum_{j=0}^{n_L}a_{L,j}(1-t)^{j/2}\biggr\}
 t^{-N-L-1}\,dt.
\end{align*}
The expression in braces equals
\begin{align*}
 Q_L(\sqrt{1-t})
 &=(1+\sqrt{1-t})^{|m|+L}
   (1-\sqrt{1-t})^L\\
 &=t^L(1+\sqrt{1-t})^{|m|}.
\end{align*}
Consequently,
\[
 \sum_{j=0}^{n_L}a_{L,j}(z_j)_{N+L}
 =\frac{(N+L)!}{2\pi\ii}\int_\gamma
 (1-t)^{-A}(1+\sqrt{1-t})^{|m|}t^{-N-1}\,dt.
\]
On the other hand, applying the same formula to the definition
of $P_{\kappa,|m|}(\nu)$ gives
\begin{align}
 P_{\kappa,|m|}(\nu)
 =\frac{N!}{2\pi\ii}\int_\gamma
 (1-t)^{-A}(1+\sqrt{1-t})^{|m|}t^{-N-1}\,dt.
 \label{eq:P-kappa-m-t-Cauchy-formula}
\end{align}
Thus
\[
 \sum_{j=0}^{n_L}a_{L,j}(z_j)_{N+L}
 =\frac{(N+L)!}{N!}P_{\kappa,|m|}(\nu),
\]
which proves \eqref{eq:negative-orbit-extremal-coefficient}.

Finally, since $n_L=\kappa+2(N+L)$,
Lemma~\ref{lemma:quotient-map-K-types} gives
\[
 q_\kappa^+(v_{n_L})
 =\binom{\kappa+N+L-1}{N+L}v_{n_L}^D.
\]
This proves \eqref{eq:quotient-nonzero-on-extremal-vector}.
Taking $L=0$, the coefficient is nonzero for all sufficiently large
positive real $\nu$ because $P_{\kappa,|m|}$ is a nonzero
polynomial.  Hence $\cB_\nu^+$ is not identically zero.
\end{proof}

Finally, for later use, we relate the polynomial $P_{\kappa,|m|}$ to the Jacobi
polynomial appearing in
Theorem~\ref{theorem:discrete-highest-weight-Jacobi-solution}.

\begin{lemma}
\label{lemma:P-kappa-m-Jacobi}
We have
\[
 P_{\kappa,|m|}(\nu)
 =
 2^{\kappa+N}N!\,
 P_N^{\left(
   \frac{\nu-|m|}{2},
   -\frac{\nu+|m|}{2}
 \right)}(0).
\]
In particular, we have
\[
P_{\kappa,|m|}(-\nu)=(-1)^NP_{\kappa,|m|}(\nu).
\]
\end{lemma}

\begin{proof}
Put
\[
 A=\frac{\nu+\kappa+2}{4}.
\]

Recall the integral representation \eqref{eq:P-kappa-m-t-Cauchy-formula} of $ P_{\kappa,|m|}(\nu)$. Make the change of variables
\[
 t=-\frac{4x}{(1-x)^2}.
\]
Then
\[
 \sqrt{1-t}=\frac{1+x}{1-x},
 \qquad
 dt=-\frac{4(1+x)}{(1-x)^3}\,dx.
\]
Therefore,
\begin{align*}
 &(1-t)^{-A}
 \bigl(1+\sqrt{1-t}\bigr)^{|m|}
 t^{-N-1}\,dt\\
 &\qquad=
 (-1)^{N}2^{\kappa}
 (1-x)^{(\nu-\kappa)/2}
 (1+x)^{-(\nu+\kappa)/2}
 x^{-N-1}\,dx.
\end{align*}
We obtain
\begin{align}
 P_{\kappa,|m|}(\nu)
 =
 \frac{(-1)^N 2^\kappa N!}{2\pi\ii}
 \int_{\gamma'}
 (1-x)^{(\nu-\kappa)/2}
 (1+x)^{-(\nu+\kappa)/2}
 x^{-N-1}\,dx,
 \label{eq:P-kappa-m-Cauchy-formula}
\end{align}
where $\gamma'$ is a sufficiently small positively oriented circle
around the origin.

We now use the contour integral representation of the Jacobi polynomial.
Specializing the variable in the contour integral representation of the Jacobi polynomial in \cite[Eq.~18.10.8 and Table~18.10.1]{nist} to zero, we obtain
\begin{align}
 P_N^{(a,b)}(0)
 =
 \frac{(-1)^N}{2^N}
 \frac{1}{2\pi\ii}
 \int_{\gamma'}
 (1-x)^{a+N}
 (1+x)^{b+N}
 x^{-N-1}\,dx.
 \label{eq:Jacobi-Cauchy-integral-at-zero}
\end{align}
By taking
\[
 a=\frac{\nu-|m|}{2},
 \qquad
 b=-\frac{\nu+|m|}{2},
\]
\eqref{eq:Jacobi-Cauchy-integral-at-zero} and
\eqref{eq:P-kappa-m-Cauchy-formula} give
\[
 P_{\kappa,|m|}(\nu)
 =
 2^{\kappa+N}N!\,
 P_N^{\left(
   \frac{\nu-|m|}{2},
   -\frac{\nu+|m|}{2}
 \right)}(0),
\]
which proves the first assertion.  The second follows from
$P_N^{(a,b)}(0)=(-1)^NP_N^{(b,a)}(0)$.
\end{proof}

\subsection{Holomorphic normalization of the positive branch}
\label{subsection:holomorphic-normalization-positive-branch}

In this subsection, we prove that the normalized family of intertwining operators is holomorphic and nonzero for every $\nu\in\CC$.

Put
\[
 \alpha=\frac{\nu+\kappa}{2},
 \qquad
 \beta=\frac{\nu-\kappa}{2}.
\]
At $s=1-\kappa$, the two exponents in Lemma~\ref{lemma:local-form-open-orbit-kernels} are
\[
 \lambda_\infty=\alpha-1,
 \quad
 \lambda_0=\beta.
\]

Define
\begin{align*}
 \widehat{\cB}_\nu^+
 :=
 \Gamma(\alpha)^{-1}
 \cB_\nu^+.
\end{align*}
To analyze its possible poles, we introduce the doubly normalized family
$\cD_\nu^+:\Pi_{\nu,m}^\infty|_{G_0}\to D_\kappa^{+,\infty}$ by
\begin{align*}
 \cD_\nu^+
 :&=
 \Gamma(\beta+1)^{-1}\widehat{\cB}_\nu^+ \notag\\
 &=\Gamma(\alpha)^{-1}\Gamma(\beta+1)^{-1}\cB_\nu^+.
\end{align*}
\begin{lemma}
\label{lemma:double-Gamma-normalization}
The family $\cD_\nu^+$ extends holomorphically to $\nu\in\CC$ as a family of continuous
$G_0$-intertwining operators.
\end{lemma}

\begin{proof}
Recall that the one-sided power distribution $\Gamma(\lambda+1)^{-1} \, x_+^\lambda$
is an entire distribution-valued function of $\lambda$, where
\[
 x_+^\lambda=\begin{cases}
 x^\lambda&(x>0),\\
 0&(x<0).
 \end{cases}
\]
By Lemma~\ref{lemma:local-form-open-orbit-kernels}, after specializing
$s=1-\kappa$, a localized finite-boundary contribution to
$\cA^{-\varsigma}_{\nu,m;1-\kappa,\varepsilon}$ is of the form
\[
 \iint v^\beta a(u,v)\,du\,dv,
\]
whereas a localized contribution near infinity is of the form
\[
 \iint
 r^{\alpha-1}(\sin\theta)^\beta
 a_\infty(r,\theta)\,dr\,d\theta.
\]
Here the smooth coefficients depend continuously and linearly on the
compact-picture section and holomorphically on $\nu$.

Thus division by $\Gamma(\beta+1)$ removes the poles associated with the
finite-boundary defining function.
Near infinity, division by $\Gamma(\alpha)$ and $\Gamma(\beta+1)$ gives
the standard entire normalizations similarly.
The interior terms are already holomorphic in $\nu$, and multiplication by
$\Gamma(\alpha)^{-1}\Gamma(\beta+1)^{-1}$ preserves holomorphy.
Hence
\[
 \Gamma(\alpha)^{-1}\Gamma(\beta+1)^{-1}
 \cA^{-\varsigma}_{\nu,m;1-\kappa,\varepsilon}
\]
is a holomorphic family of continuous operators
$\Pi_{\nu,m}^\infty \to \pi_{1-\kappa,\varepsilon}^\infty$.
Composing with the map $q_\kappa^+$ of
Lemma~\ref{lemma:quotient-map-K-types} proves the assertion.
\end{proof}

By \eqref{eq:quotient-nonzero-on-extremal-vector}, for every
$L\in\NN_0$ we have
\begin{align}
  \cD_\nu^+\left(\mathbf{e}_{\nu,m}^{[L]}\right)
  =
  \frac{\pi(\kappa)_{N+L}}
  {2^{\alpha+1}N!\,
   \Gamma(\alpha+N+L+1)\Gamma(\beta+1)}
  P_{\kappa,|m|}(\nu)
  v_{n_L}^D.
  \label{eq:double-normalized-higher-extremal-coefficient}
\end{align}

We first determine the restriction of $\cD^+_\nu$ to the minimal $K$-type. This will also be used in the analysis of the apparent poles.
We normalize the embedding $\iota_{\nu,m}^{(|m|)}$ by
\[
 \iota_{\nu,m}^{(|m|)}(w_{|m|}^{(|m|)})
 =\mathbf e_{\nu,m}^{[0]}.
\]

For
\[
 j_r=\kappa+N+r,
 \qquad
 q_r=\kappa+2r,
 \qquad
 0\leq r\leq N,
\]
let $T_{\cD,\nu}^+$ be the Shintani operator corresponding to $\cD_\nu^+$ via
Proposition~\ref{proposition:Shintani-functional-symmetry-breaking}, and
define $\psi_{\nu,r}$ by
\[
 \left(T_{\cD,\nu}^+\circ\iota_{\nu,m}^{(|m|)}\right)
 [w_{j_r}^{(|m|)}](\alpha_t)
 =
 \psi_{\nu,r}(t)v_{q_r}^D.
\]
Put $\Psi_{\nu,m} = {}^t(\psi_{\nu,0},\ldots,\psi_{\nu,N})$.

\begin{lemma}
\label{lemma:double-normalized-minimal-K-type}
We have
\begin{align}
 \Psi_{\nu,m}
 =
 d_{\nu,m}\Phi_{\nu,m}^+,
 \label{eq:double-normalized-radial-scalar}
\end{align}
where $\Phi_{\nu,m}^+$ is the vector defined in
Theorem~\ref{theorem:discrete-highest-weight-Jacobi-solution} and
\begin{align}
 d_{\nu,m}
 =
 \varsigma^N
 \frac{
 \pi\,2^{(\kappa-\nu-2)/2}
 |m|!
 }{
 (\kappa+N)\,N!\,
 (\kappa-1)!\,\Gamma\left(\frac{\nu+|m|+2}{2}\right)
 \Gamma\left(\frac{\nu-\kappa+2}{2}\right)
 }.
 \label{eq:double-normalized-radial-scalar-explicit}
\end{align}
In particular, $\Psi_{\nu,m}=0$ whenever
\[
 \nu=\kappa-2-2\ell,
 \qquad
 \ell\in\NN_0.
\]
\end{lemma}

\begin{proof}
Since $\cD_\nu^+$ is an actual intertwining operator for every
$\nu$, its radial vector satisfies both radial Casimir difference-differential systems.
Hence Theorem~\ref{theorem:discrete-highest-weight-Jacobi-solution} gives
\[
 \Psi_{\nu,m}=d_{\nu,m}\Phi_{\nu,m}^+
\]
for some $d_{\nu,m}\in\CC$.

On the open set where $\varphi_N^+(0)\neq0$, comparison of the
highest-weight components at $t=0$ gives
\[
 d_{\nu,m}
 =
 \frac{\psi_{\nu,N}(0)}{\varphi_N^+(0)}.
\]
By \eqref{eq:double-normalized-higher-extremal-coefficient}, we have
\[
 \psi_{\nu,N}(0)
 =
 \frac{C_{\nu,m,\kappa}P_{\kappa,|m|}(\nu)}
 {\Gamma(\alpha)\Gamma(\beta+1)}
 \frac{(\kappa)_N}{N!}.
\]
On the other hand,
\[
 \varphi_N^+(0)
 =
 H_N P_N^{\left(
   \frac{\nu^\sharp-|m|}{2},
   -\frac{\nu^\sharp+|m|}{2}
 \right)}(0),
 \qquad
 H_N=2^N\binom{|m|}{N}^{-1}.
\]
Using Lemma~\ref{lemma:P-kappa-m-Jacobi},
\[
 P_{\kappa,|m|}(\nu^\sharp)
 =\varsigma^N P_{\kappa,|m|}(\nu),
\]
and
\[
 C_{\nu,m,\kappa}
 =\frac{\pi\Gamma(\alpha)}
 {2^{\alpha+1}\Gamma(\alpha+N+1)},
\]
we obtain \eqref{eq:double-normalized-radial-scalar-explicit}.
Both sides of \eqref{eq:double-normalized-radial-scalar} are
holomorphic in $\nu$, so the identity holds for all $\nu\in\CC$.

As is well known, $\Gamma(s)$ has a pole at every non-positive integer $s$.
Thus $\Gamma\left(\frac{\nu-\kappa+2}{2}\right)^{-1}=0$ whenever $\nu=\kappa-2-2\ell$ with $\ell\in\NN_0$. We have the last assertion.
\end{proof}

\begin{proposition}
\label{proposition:double-normalized-vanishing}
For every $\ell\in\NN_0$, we have
\[
 \cD_{\nu_\ell}^+=0,
 \qquad
 \nu_\ell=\kappa-2-2\ell.
\]
\end{proposition}

\begin{proof}
By Lemma~\ref{lemma:double-normalized-minimal-K-type}, the radial
restriction of the Shintani operator associated with
$\cD_{\nu_\ell}^+$ to the minimal $K$-type $\tau_{|m|}$ is zero.
The other $K_0$-weights of $\tau_{|m|}$ do not occur in $D_\kappa^+$.
Thus the restriction to $\tau_{|m|}$ is zero by $G=G_0\mathfrak{A}K$.

Suppose first that $0\leq\ell<\kappa+N$. By
Lemma~\ref{lemma:source-composition-apparent-poles} and
Casselman--Wallach globalization,
$\Pi_{\nu_\ell,m}^\infty$ is irreducible. Hence the restriction map
from Shintani operators to the minimal $K$-type is injective.
Therefore the Shintani operator associated with
$\cD_{\nu_\ell}^+$ is zero, and so
$\cD_{\nu_\ell}^+=0$.

Now let
\[
 \ell=\kappa+N+j,\qquad j\in\NN_0.
\]
Put
\[
 M=|m|+2j+2=\kappa+2N',
 \qquad N'=N+j+1.
\]
Then $\nu_\ell=-M$. By Lemma~\ref{lemma:source-composition-apparent-poles}, we have
\[
 0\longrightarrow F_{a,b}
 \longrightarrow \Pi_{-M,m}^\infty
 \longrightarrow \Pi_{m,-M}^\infty
 \longrightarrow0,
 \qquad
 a=\frac{M-2-m}{2},\quad b=\frac{M-2+m}{2}.
\]
Since $D_\kappa^+$ has no nonzero finite-dimensional $G_0$-submodule,
$\cD_{\nu_\ell}^+$ vanishes on $F_{a,b}$ and hence factors through the irreducible quotient:
\[
 \overline{\cD}_j:
 \Pi_{m,-M}^\infty\longrightarrow D_\kappa^{+,\infty}.
\]

Let $\overline T_j$ be the corresponding Shintani operator.
By Theorem~\ref{theorem:discrete-highest-weight-Jacobi-solution},
its radial vector on the minimal $K$-type $\tau_M$ is of the form
\[
 c_j\,\Phi_{m,-M}^+
\]
for some $c_j\in\CC$.

The image of $\mathbf e_{\nu_\ell,m}^{[j+1]}$ in the quotient is a nonzero
highest-weight vector $\overline{\mathbf e}$ in $\tau_M$, since
$\tau_M$ does not occur in $F_{a,b}$.
By \eqref{eq:double-normalized-higher-extremal-coefficient},
\[
 \overline{\cD}_j(\overline{\mathbf e})=0,
\]
because $\beta+1=-\ell$.
It remains to check that the highest component of $\Phi_{m,-M}^+$
at $t=0$ is nonzero. For the quotient $\Pi_{m,-M}$, the
sign-adjusted parameter is $-m$. By
Lemma~\ref{lemma:P-kappa-m-Jacobi}, this is equivalent to
\[
 P_{\kappa,M}(-m)\neq0.
\]
Using \eqref{eq:P-kappa-m-Cauchy-formula} with $|m|$ replaced by $M$
and $N$ replaced by $N'$, we have
\[
 P_{\kappa,M}(-|m|)
 =(-1)^{N'}2^\kappa N'!
 \sum_{a=0}^N
 \binom Na
 \binom{\kappa+N+N'-a-1}{N'-a}
 \neq0.
\]
By the parity identity of Lemma~\ref{lemma:P-kappa-m-Jacobi},
$P_{\kappa,M}(-m)\neq0$ also holds for $m<0$.
Thus $c_j=0$, so
\[
 \overline T_j\circ\iota_{m,-M}^{(M)}=0.
\]
Since $\Pi_{m,-M}^\infty$ is irreducible, the restriction map to its
minimal $K$-type is injective. Hence $\overline T_j=0$, and therefore
$\overline{\cD}_j=0$. Thus $\cD_{\nu_\ell}^+=0$.
\end{proof}

\begin{theorem}
\label{theorem:holomorphic-normalized-discrete-SBO}
The family $\widehat{\cB}_\nu^+$ extends holomorphically to
$\nu\in\CC$ as a family of continuous $G_0$-intertwining operators
\[
 \widehat{\cB}_\nu^+:
 \Pi_{\nu,m}^\infty|_{G_0}
 \longrightarrow
 D_\kappa^{+,\infty}.
\]
Moreover,
\[
 \widehat{\cB}_\nu^+\neq0
 \qquad
 (\nu\in\CC).
\]
Consequently,
\[
 \cI(\Pi_{\nu,m},D_\kappa^+)\neq0
 \qquad
 (\nu\in\CC).
\]
\end{theorem}

\begin{proof}
Away from the poles of $\Gamma(\beta+1)$, we have
\[
 \widehat{\cB}_\nu^+
 =
 \Gamma(\beta+1)\cD_\nu^+.
\]
The possible poles of the right-hand side occur at
\[
 \beta+1=-\ell,
 \qquad
 \ell\in\NN_0,
\]
or equivalently at $\nu=\nu_\ell=\kappa-2-2\ell$. They are at most simple poles.
By Proposition~\ref{proposition:double-normalized-vanishing},
$\cD_{\nu_\ell}^+=0$ at every such point. Hence all these poles
are removable, and $\widehat{\cB}_\nu^+$ extends holomorphically to
$\CC$.

Moreover, Proposition~\ref{proposition:open-orbit-extremal-coefficient}
gives, after division by $\Gamma(\alpha)$,
\begin{align}
 \widehat{\cB}_\nu^+
 \left(\mathbf e_{\nu,m}^{[L]}\right)
 =
 \frac{\pi\,(\kappa)_{N+L}}
 {2^{\alpha+1}N!\,\Gamma(\alpha+N+L+1)}
 P_{\kappa,|m|}(\nu)v_{n_L}^D.
 \label{eq:single-normalized-higher-extremal-coefficient}
\end{align}
Since both sides are holomorphic in $\nu$, this identity holds for all
$\nu\in\CC$.

It remains to prove that the extended family never vanishes.
Write $\Phi_{\nu,m}$ for the radial vector of the restriction
of $\widehat{\cB}_\nu^+$ to the minimal $K$-type. Then
\begin{align}
  \Phi_{\nu,m}
  =
  \widehat d_{\nu,m}\Phi_{\nu,m}^+,
  \label{eq:single-normalized-radial-scalar}
\end{align}
where
\begin{align}
 \widehat{d}_{\nu,m}
 =
 \varsigma^N
 \frac{
 \pi\,2^{(\kappa-\nu-2)/2}|m|!
 }{
 (\kappa+N)\,N!\,(\kappa-1)!\,\Gamma\left(\frac{\nu+|m|+2}{2}\right)
 }.
 \label{eq:single-normalized-minimal-scalar}
\end{align}
Thus $\widehat{\cB}_\nu^+$ is nonzero unless
\[
 -\alpha-N-1\in\NN_{0},
\]
that is, unless
\[
 \nu=-|m|-2-2j
 \qquad
 (j\in\NN_0).
\]

Fix such a parameter and take $L=j+1$. Then
\[
 \alpha=-N-j-1,
 \qquad
 \alpha+N+L+1=1.
\]
Taking $\nu=-|m|-2-2j$ and $L=j+1$ in
\eqref{eq:single-normalized-higher-extremal-coefficient}, we obtain
\begin{align*}
 \widehat{\cB}_{-|m|-2-2j}^+
 \left(\mathbf{e}_{-|m|-2-2j,m}^{[j+1]}\right)
 &=
 \pi\,2^{-\alpha-1}
 \frac{(\kappa)_{N+j+1}}{N!}
 P_{\kappa,|m|}(-|m|-2-2j)
 v_{|m|+2j+2}^D.
\end{align*}
Finally, \eqref{eq:P-kappa-m-Cauchy-formula} and the binomial
expansion give
\begin{align*}
 P_{\kappa,|m|}(-|m|-2-2j)
 & =
 (-1)^N2^\kappa N!
 \sum_{a=0}^N
 \binom{N+j+1}{a}
 \binom{\kappa+2N+j-a}{N-a},
\end{align*}
and the sum on the right is strictly positive. Hence the displayed
vector is nonzero. Therefore
$\widehat{\cB}_\nu^+\neq0$ for every $\nu\in\CC$.
\end{proof}

\subsection{The reflected discrete-series branch}

Using the holomorphic family
with target $D_\kappa^+$, we obtain its
counterpart with target $D_\kappa^-$
by means of a reflection.

Put
\[
 \delta_\RR=\mtx{cc}{1&0\\0&-1}\in GL_2(\RR),
 \qquad
 \delta_\CC=\ii\delta_\RR
 =\mtx{cc}{\ii&0\\0&-\ii}\in G,
\]
and let
\[
 \vartheta(h)=\delta_\RR h \delta_\RR^{-1}
 \qquad(h\in G_0).
\]
Then
\[
 \delta_\CC h \delta_\CC^{-1}=\vartheta(h),
 \qquad
 \delta_\CC \alpha_t\delta_\CC^{-1}=\alpha_{-t}.
\]
Note that
\[
 \Ad(\delta_\RR)H=-H,\qquad
 \Ad(\delta_\RR)W^+=W^-,\qquad
 \Ad(\delta_\RR)W^-=W^+.
\]
Hence we have an isomorphism
\begin{align*}
 J_\kappa:
 D_\kappa^{+,\infty}\circ\vartheta
 \xrightarrow{\ \sim\ }
 D_\kappa^{-,\infty},
\end{align*}
normalized so that
\begin{align*}
 J_\kappa(v_{\kappa+2r}^D)=v_{-\kappa-2r}^D
 \qquad(r \in \NN_0).
\end{align*}

Put
\begin{align}
  \widehat{\cB}_\nu^-
  =
  J_\kappa\circ\widehat{\cB}_\nu^+
  \circ\Pi_{\nu,m}(\delta_\CC).
  \label{eq:holomorphic-normalized-negative-family}
\end{align}

\begin{corollary}
\label{corollary:existence-negative-discrete-series-SBO}
The family $\widehat{\cB}_\nu^-$ is a holomorphic family of continuous
$G_0$-intertwining operators
\[
  \Pi_{\nu,m}^\infty|_{G_0}
  \longrightarrow D_\kappa^{-,\infty},
\]
and $\widehat{\cB}_\nu^-\neq0$ for every $\nu\in\CC$.
\end{corollary}

\begin{proof}
Since $\delta_\CC\in K$, the operator
$\Pi_{\nu,m}(\delta_\CC)$ is independent of $\nu$ in the fixed
compact-picture realization. Hence the holomorphy of
$\widehat{\cB}_\nu^-$ follows from
Theorem~\ref{theorem:holomorphic-normalized-discrete-SBO}.

For $h\in G_0$, we have
\begin{align*}
 \widehat{\cB}^-_{\nu}\Pi_{\nu,m}(h)
 &=J_\kappa \widehat{\cB}^+_{\nu}
   \Pi_{\nu,m}(\vartheta(h))
   \Pi_{\nu,m}(\delta_\CC)\\
 &=J_\kappa D_\kappa^+(\vartheta(h))
    \widehat{\cB}^+_{\nu}
   \Pi_{\nu,m}(\delta_\CC)
 =D_\kappa^-(h) \widehat{\cB}^-_{\nu}.
\end{align*}
Nonvanishing is clear.
\end{proof}

\subsection{Radial identification and explicit normalization}
\label{subsection:radial-identification-and-explicit-normalization}

We now identify the radial parts of the
Shintani functions arising from the
intertwining operators constructed above
with the explicit solutions of the Casimir
equations obtained in
Section~\ref{ss:Shintani-functions}.
This completes the proof of our first main result.

By using Proposition~\ref{proposition:Shintani-functional-symmetry-breaking},
the holomorphic family
\[
 \widehat{\cB}_\nu^+:
 \Pi_{\nu,m}^\infty|_{G_0}
 \longrightarrow D_\kappa^{+,\infty}
\]
gives a holomorphic family of Shintani functionals $T_\nu^+$, explicitly
\[
 [T_\nu^+(v)](g)
 =
 \widehat{\cB}_\nu^+\bigl(\Pi_{\nu,m}(g)v\bigr).
\]
We put
\begin{align*}
 S_\nu^+
 =
 T_\nu^+\circ\iota_{\nu,m}^{(|m|)},
\end{align*}
which is the restriction to the minimal $K$-type.

For
\[
 q_r=\kappa+2r,
 \qquad
 j_r=\kappa+N+r,
 \qquad
 0\leq r\leq N,
\]
write
\begin{align*}
 S_\nu^+[w_{j_r}^{(|m|)}](\alpha_t)
 =
 \phi_{\nu,m,r}(t)v_{q_r}^D.
\end{align*}
Set
\[
 \Phi_{\nu,m}
 =
 {}^t(\phi_{\nu,m,0},\cdots,\phi_{\nu,m,N}).
\]
This is a holomorphic radial family.

Let $\Phi_{\nu,m}^+ = {}^t(\phi^+_{\nu,m,0},\cdots,\phi^+_{\nu,m,N})$ denote the family constructed in
Theorem~\ref{theorem:discrete-highest-weight-Jacobi-solution}, normalized by
\[
 \phi_{\nu,m,0}^+(0)=1.
\]
By \eqref{eq:single-normalized-radial-scalar}, we have
\[
  \Phi_{\nu,m}
  =
  \widehat d_{\nu,m}\, \Phi_{\nu,m}^+.
\]

We record the effect of reflection on the radial components. Choose nonzero vectors
\[
 w_+\in\tau_{|m|}[\kappa],
 \qquad
 w_-\in\tau_{|m|}[-\kappa],
\]
normalized so that
\[
 \Pi_{\nu,m}(\delta_\CC)\iota_{\nu,m}^{(|m|)}(w_-)=\iota_{\nu,m}^{(|m|)}(w_+).
\]
Let $T_\nu^-:\Pi_{\nu,m}^\infty \to C^\infty_{D_\kappa^{-,\infty}}(G_0 \backslash G)$ be the Shintani functional corresponding to
\[
 \widehat{\cB}_\nu^-
 =J_\kappa\circ\widehat{\cB}_\nu^+\circ
 \Pi_{\nu,m}(\delta_\CC),
\]
and put
\[
 S_\nu^-
 =T_\nu^-\circ\iota_{\nu,m}^{(|m|)}.
\]
Write
\[
 S_\nu^+[w_+](\alpha_t)
 =\phi_+(t)v_\kappa^D,
 \qquad
 S_\nu^-[w_-](\alpha_t)
 =\phi_-(t)v_{-\kappa}^D.
\]
Since
\[
 \delta_\CC\alpha_t\delta_\CC^{-1}
 =
 \alpha_{-t},
 \qquad
 J_\kappa(v_\kappa^D)=v_{-\kappa}^D,
\]
we obtain
\begin{align}
 \phi_-(t)=\phi_+(-t).
 \label{eq:discrete-reflection-relation}
\end{align}

For $\nu\notin\{-|m|-2-2j\mid j\in\NN_0\}$, put
\[
 \widetilde S_\nu^\pm
 =
 \widehat d_{\nu,m}^{-1}S_\nu^\pm.
\]

\begin{theorem}
\label{theorem:existence-and-identification-highest-weight-Shintani}
Under the condition \eqref{eq:existence-highest-weight-assumptions}, the following hold.
\begin{enumerate}
\item
For every $\nu\in\CC$, there exist nonzero Shintani functionals
with targets $D_\kappa^+$ and $D_\kappa^-$.

\item
If
\[
  \nu\notin\{-|m|-2-2j\mid j\in\NN_0\},
\]
then the Shintani functional $S^+=\widehat{d}_{\nu,m}^{-1} S_\nu^+$ satisfies
\begin{align}
\widetilde S_\nu^+[w_{j_r}^{(|m|)}](\alpha_t)
 ={}&
 H_r e^{-\nu^\sharp t}\cosh(2t)^{r-N-1}
 \notag\\
 &\times
 P_r^{\left(
   \frac{\nu^\sharp-\kappa}{2}-r,
   -\frac{\nu^\sharp+\kappa}{2}-r
 \right)}
 (\tanh(2t))\,v_{q_r}^D\qquad (0\leq r\leq N),
 \label{eq:step4-full-highest-weight-Shintani}
\end{align}
where we recall that
\[
 H_r
 =2^r\binom{N}{r} \binom{\kappa+N+r}{r}^{-1}.
\]
In particular,
\begin{align}
\widetilde S_\nu^+[w_{j_0}^{(|m|)}](\alpha_t)
 =
 e^{-\nu^\sharp t}\cosh(2t)^{-N-1}v_\kappa^D.
 \label{eq:step4-minimal-highest-weight-Shintani}
\end{align}
\end{enumerate}
\end{theorem}

\begin{proof}
The first assertion follows from
Theorem~\ref{theorem:holomorphic-normalized-discrete-SBO}
and Corollary~\ref{corollary:existence-negative-discrete-series-SBO}.

For the second assertion, assume
\[
  \nu\notin\{-|m|-2-2j\mid j\in\NN_0\}.
\]
Then \eqref{eq:single-normalized-minimal-scalar} gives
$\widehat{d}_{\nu,m}\neq0$. Hence we may normalize the
restriction of $T_\nu^+$ to the minimal $K$-type by
$\widehat{d}_{\nu,m}^{-1}$.
By \eqref{eq:single-normalized-radial-scalar},
the radial vector of $\widetilde S_\nu^+$
is $\Phi_{\nu,m}^+$.
The formula \eqref{eq:step4-full-highest-weight-Shintani}
follows from
Theorem~\ref{theorem:discrete-highest-weight-Jacobi-solution}.
\end{proof}

\subsection{Multiplicity of Shintani functionals}

In this subsection, we determine the dimension of
$\cI(\Pi_{\nu,m},D_\kappa^\pm)$ for arbitrary
$(\nu,m,\kappa)\in\CC\times\ZZ\times\NN$.

\begin{theorem}
\label{theorem:dimension-Shintani-functionals}
Let $\nu\in\CC$, $m\in\ZZ$ and $\kappa\in\NN$.
If $m\not\equiv\kappa\pmod{2}$, then
\[
 \cI(\Pi_{\nu,m},D_\kappa^\pm)=\{0\}.
\]
If $m\equiv\kappa\pmod{2}$, then
\[
 \dim_\CC\cI(\Pi_{\nu,m},D_\kappa^\pm)
 =
 \begin{cases}
  1 & (|m|\geq\kappa),\\
  1 & (|m|<\kappa,\quad
       \nu\in-\kappa-2\NN_0),\\
  0 & (\text{otherwise}).
 \end{cases}
\]
\end{theorem}

\begin{proof}
The first assertion follows from the action of
the central element $-I_2\in G_0$ (see corollary \ref{corollary:TrivProp2}).
Hence we assume that
$m\equiv\kappa\pmod{2}$.
By the reflection considered above, it is enough
to treat the case of $D_\kappa^+$.

First, suppose that $\Pi_{\nu,m}$ is irreducible.
Since $\Pi_{\nu,m}$ is generated by its minimal
$K$-type $\tau_{|m|}$, the restriction map
\[
 \cI(\Pi_{\nu,m},D_\kappa^+)
 \longrightarrow
 \mathrm{Sh}(\Pi_{\nu,m},D_\kappa^+;\tau_{|m|})
\]
is injective.
If $|m|<\kappa$, Corollary~\ref{corollary:TrivProp2}
implies that the latter space is zero.
If $|m|\geq\kappa$, its dimension is at most one
by Theorem~\ref{theorem:discrete-highest-weight-Jacobi-solution}.
Together with
Theorem~\ref{theorem:existence-and-identification-highest-weight-Shintani},
this yields
\[
 \dim_\CC\cI(\Pi_{\nu,m},D_\kappa^+)
 =
 \begin{cases}
  1 & (|m|\geq\kappa),\\
  0 & (|m|<\kappa).
 \end{cases}
\]

It remains to consider the reducible cases.
By Lemma~\ref{lemma:source-composition-apparent-poles},
we have
\[
 \nu=\pm q,\qquad
 q=|m|+2+2j,\quad j\in\NN_0.
\]
We take $a,b\in\NN_0$ such that $m=b-a$ and
$q=a+b+2$.

Assume that $\nu=q$.
Since $\Pi_{-m,-q}$ is the unique nonzero proper
submodule of $\Pi_{q,m}$ and does not contain
$\tau_{|m|}$, the representation $\Pi_{q,m}$
is generated by its minimal $K$-type.
Hence the preceding argument applies.

Assume that $\nu=-q$.
Recall the short exact sequence
\[
 0\longrightarrow F_{a,b}
 \longrightarrow\Pi_{-q,m}
 \longrightarrow\Pi_{m,-q}
 \longrightarrow0.
\]
Since $F_{a,b}$ is finite-dimensional and $G$
is connected, any $(\mathfrak{g}_\CC,K)$-homomorphism
from $F_{a,b}$ to
$C^\infty_{D_\kappa^+}(G_0\backslash G)$
is $G$-equivariant.
Its evaluation at the identity gives a
$G_0$-intertwining operator from $F_{a,b}$
to the infinite-dimensional irreducible
representation $D_\kappa^{+,\infty}$, which
must be zero.
By $G$-equivariance, the homomorphism itself
is therefore zero.

Consequently, every Shintani functional on
$\Pi_{-q,m}$ factors through its irreducible
quotient $\Pi_{m,-q}$, and we have a natural
isomorphism
\[
 \cI(\Pi_{-q,m},D_\kappa^+)
 \simeq
 \cI(\Pi_{m,-q},D_\kappa^+).
\]
Since the minimal $K$-type of $\Pi_{m,-q}$
is $\tau_q$, the irreducible case considered
above yields
\[
 \dim_\CC\cI(\Pi_{-q,m},D_\kappa^+)
 =
 \begin{cases}
  1 & (q\geq\kappa),\\
  0 & (q<\kappa).
 \end{cases}
\]
This completes the proof.
\end{proof}

\section{Zeta integrals of Murase--Sugano type}
\label{section:zeta-integrals-of-murase-sugano-type}

Throughout this section we assume
\begin{align*}
 m=\kappa>0,\qquad
 \nu\notin\{-|m|-2-2j\mid j\in\NN_0\}.
\end{align*}
Under this assumption, the normalizing scalar
$\widehat d_{\nu,\kappa,0}$ is nonzero,
so the normalized Shintani functional
used below is well defined.

Our aim is to construct a nonzero archimedean zeta integral for every
$\kappa\geq1$ and to identify its normalized value with the archimedean
$\Asai^+$ $L$-factor. The more general case $|m|=\kappa+2N$ is not needed here.

\subsection{Local groups, embeddings, and radial data}

Following the integral method of Murase and Sugano,
we first prepare the embeddings of the groups
involved in the construction of the local zeta
integral.
We also compute the radial Iwasawa components
needed for its evaluation.

Let
\[
 G=SL_2(\CC),\qquad
 G_0=SL_2(\RR),\qquad
 K=SU(2),\qquad
 K_0=SO(2).
\]
Normalize the quotient measure by
\begin{align}
 \int_{G_0\backslash G}f(g)\,d\dot{g}
 =
 \int_{\RR}\left(\int_{K_0\backslash K}
 f(\alpha_tk)\cosh^2(2t)\,d\dot{k}\right)dt.
 \label{eq:ms-quotient-measure-radial}
\end{align}
Refer the reader to \cite{HS}. The Haar measures on $K_0$ and $K$ have full volume one.

Put
\[
 \G=\{g\in GL_2(\CC) \,|\, \det g\in\RR^\times\}
 =\{(g,t)\in GL_2(\CC)\times \RR^\times \,|\, \det g=t\},
 \qquad
 \G_0=GL_2(\RR).
\]
The natural map induces
\begin{align*}
 G_0\backslash G
 \simeq
 \G_0\backslash\G.
\end{align*}
We use the same symbol $d\dot g$ for the transported quotient measure on
$\G_0\backslash\G$.

Let
\[
 \G_1
 =
 \left\{
 g\in GL_4(\RR)
 \,|\,
 {}^tgJg=\mu(g)J,\
 \mu(g)\in\RR^\times
 \right\},
 \qquad
 J=\mtx{cc}{&I_2\\-I_2&},
\]
and use the compact subgroup
\begin{align}
 \K_1
 =
 O(4)\cap Sp_4(\RR)
 \simeq U(2),
 \label{eq:ms-K1-U2}
\end{align}
where the isomorphism is given by
\[
 \mtx{cc}{U&V\\-V&U}
 \longmapsto
 U+\ii V.
\]

Let $\mathrm{P}_1=\mathrm{L}_1\mathrm{N}_1$ be the Siegel parabolic subgroup of $\G_1$, where
\begin{align*}
 \mathrm{L}_1
 &=
 \left\{
 \mtx{cc}{A&\\&\lambda{}^tA^{-1}}
 \,\middle|\,
 A\in GL_2(\RR),\
 \lambda\in\RR^\times
 \right\},\qquad
 \mathrm{N}_1
 =
 \left\{
 \mtx{cc}{I_2&X\\&I_2}
 \,\middle|\,
 X={}^tX
 \right\}.
\end{align*}
For $\beta\in GL_2(\RR)$ and $\alpha\in\RR^\times$, put
\[
 m(\beta,\alpha)
 =
 \mtx{cc}{
 \beta&\\&
 \alpha(\det\beta)\,{}^t\beta^{-1}
 }
 \in\mathrm{L}_1.
\]

We define the embedding
$\iota_{\G}:\G\hookrightarrow\G_1$ by
\[
\mtx{cc}{
a_1+\ii b_1&a_2+\ii b_2\\
a_3+\ii b_3&a_4+\ii b_4
}
\longmapsto
\mtx{cc|cc}{
 a_1&a_2&b_2&-b_1\\
 a_3&a_4&b_4&-b_3\\
 \hline
 -b_3&-b_4&a_4&-a_3\\
 b_1&b_2&-a_2&a_1
}.
\]
A direct calculation gives
\[
 \mu(\iota_{\G}(g))=\det g \qquad (g \in \G).
\]

The restriction of this embedding to $K$ will be important below.
Recall that
\[
 r_\theta
 =
 \begin{pmatrix}
 \cos\theta&\sin\theta\\
 -\sin\theta&\cos\theta
 \end{pmatrix}
 \in K_0.
\]

The following correspondence \eqref{eq:ms-compact-K-embedding} will be used below
to normalize the identification between the $SU(2)$ minimal $K$-type
and the relevant $U(2)$-types.

\begin{lemma}
\label{lemma:ms-compact-K-embedding}
Under the identification $\K_1\simeq U(2)$ in
\eqref{eq:ms-K1-U2}, we have
\begin{align}
 \iota_\G(K) \longrightarrow U(2),\qquad
 \iota_{\G}(k)
 \longmapsto
 r_{\pi/4}kr_{-\pi/4}
 \qquad(k\in K).
 \label{eq:ms-compact-K-embedding}
\end{align}
\end{lemma}

For $g_1\in\G_1$, choose an Iwasawa decomposition
\begin{align}
 g_1
 =
 m\bigl(\beta(g_1),\alpha(g_1)\bigr)
 u_1(g_1)k_1(g_1),
 \label{eq:ms-GSp4-Iwasawa-local}
\end{align}
where
\[
 \beta(g_1)\in GL_2(\RR),\qquad
 \alpha(g_1)\in\RR^\times,\qquad
 u_1(g_1)\in\mathrm{N}_1,\qquad
 k_1(g_1)\in\K_1.
\]
Note that such a factorization is not unique as follows.

\begin{lemma}
\label{lemma:ms-PcapK1}
We have
\[
 \mathrm{P}_1\cap\K_1
 =
 \left\{
 \underline{r}
 =\mtx{cc}{r&\\&r}
 \,\middle|\,
 r\in O(2)
 \right\}.
\]
\end{lemma}

We shall choose the Iwasawa decomposition
\eqref{eq:ms-GSp4-Iwasawa-local}
so that $\alpha(g_1)>0$.
Such a choice is always possible.
Indeed, assume that
\eqref{eq:ms-GSp4-Iwasawa-local}
is given with $\alpha(g_1)<0$.
Choose $r\in O(2)$ with $\det r=-1$.
Then
\[
 m(\beta r,-\alpha)
 =
 m(\beta,\alpha)\underline{r}.
\]
Since $\underline{r}$ normalizes $\mathrm{N}_1$, replacing
$(\beta,\alpha,u_1,k_1)$ by
\[
 \left(
 \beta r,\,
 -\alpha,\,
 \underline{r}^{-1}u_1\underline{r},\,
 \underline{r}^{-1}k_1
 \right)
\]
gives another Iwasawa decomposition of the same element.
Thus the sign of $\alpha(g_1)$ may always be chosen to be positive.
We refer to such a choice as a \emph{positive Iwasawa decomposition}.

For any Iwasawa decomposition
\eqref{eq:ms-GSp4-Iwasawa-local}, the similitude multiplier satisfies
\[
 \mu(g_1)
 =
 \alpha(g_1)\det\beta(g_1).
\]
For $g\in\G$, we abbreviate
\[
 \beta(g)=\beta(\iota_{\G}(g)),
 \qquad
 \alpha(g)=\alpha(\iota_{\G}(g)),
 \qquad
 k_1(g)=k_1(\iota_{\G}(g)).
\]
In particular,
\begin{align*}
 \det g
 =
 \alpha(g)\det\beta(g).
\end{align*}

We put
\[
 \zeta_t
 =
 \frac{\cosh t-\ii\sinh t}
 {\sqrt{\cosh(2t)}}.
\]
Direct multiplication in
\eqref{eq:ms-GSp4-Iwasawa-local}
gives the following.

\begin{lemma}
\label{lemma:ms-iwasawa-alpha-t}
For every $t\in\RR$, there exists a positive Iwasawa decomposition
\eqref{eq:ms-GSp4-Iwasawa-local} of
$\iota_{\G}(\alpha_t)$ such that
\begin{align*}
 \beta(\alpha_t)
 &=
 \cosh(2t)^{-1/2}I_2,\qquad
 \alpha(\alpha_t)
 =
 \cosh(2t),\qquad
 k_1(\alpha_t)
 \longleftrightarrow
 \zeta_t I_2
 \quad\text{under}\quad \K_1\simeq U(2).
\end{align*}
\end{lemma}

\subsection{Reductive lifts and the local zeta integral}

In this subsection, we extend the preceding
construction of Shintani functionals to the
reductive setting, taking account of the
central characters and the disconnected
components of $\G_0$.
Then we formulate an archimedean local zeta
integral of Murase--Sugano type.

Let $P\subset GL_2(\CC)$ denote the standard Borel subgroup of upper triangular matrices.
We use normalized smooth induction.
Let $q\in\ZZ$ with $q\equiv\kappa\pmod2$, and
\begin{align*}
 \widehat{\Pi}
 :=
 \widehat{\Pi}_{\nu,\kappa;q}
 =
 \Ind_{P}^{GL_2(\CC)}
 \left(
 \mu_1\boxtimes\mu_2
 \right)
\end{align*}
with central character $\omega_{\widehat{\Pi}}$, where
\begin{align*}
 \mu_1(z)
 &=
 |z|^{\nu/2}
 \left(\frac z{|z|}\right)^{(q+\kappa)/2},
 \qquad
 \mu_2(z)
 =
 |z|^{-\nu/2}
 \left(\frac z{|z|}\right)^{(q-\kappa)/2}.
\end{align*}
The restriction to $G$ is
\begin{align}
 \widehat{\Pi}|_{G}
 \simeq
 \Pi_{\nu,\kappa}.
 \label{eq:ms-GL2C-restriction}
\end{align}

Recall from Section~\ref{section:existence-Shintani-functionals} that
\[
 \delta_\RR
 =
 \mtx{cc}{1&0\\0&-1} \in \G_0,
 \qquad
 \delta_\CC
 =
 \ii\delta_\RR \in \G,
\]
and
\begin{align*}
 J_\kappa:
 D_\kappa^{+,\infty}\circ\vartheta
 \xrightarrow{\ \sim\ }
 D_\kappa^{-,\infty},
 \qquad
 J_\kappa(v_{\kappa+2r}^D)
 =
 v_{-\kappa-2r}^D.
\end{align*}

Let $\widehat{D}_\kappa$ be the (limit of) discrete series representation of $\G_0$ characterized by
\begin{align*}
 \widehat{D}_\kappa|_{G_0}
 &\simeq
 D_\kappa^-\oplus D_\kappa^+,
 \qquad
 \omega_{\widehat{D}_\kappa}(xI_2)
 =
 \sgn(x)^\kappa
 \qquad(x\in\RR^\times),
\end{align*}
where $\omega_{\widehat{D}_\kappa}$ is the central character. We choose the realization of $\widehat{D}_\kappa$ so that
\begin{align}
 \widehat{D}_\kappa(\delta_\RR)v_{\kappa+2r}^D
 &=J_\kappa(v_{\kappa+2r}^D)
 =v_{-\kappa-2r}^D.
 \label{eq:ms-GL2R-reflection-normalization}
\end{align}
For $x\in\RR^\times$, we have
\begin{align}
 \omega_{\widehat{\Pi}}(xI_2)
 =
 \sgn(x)^q,
 \qquad
 \omega_{\widehat{D}_\kappa}(xI_2)
 =
 \sgn(x)^\kappa.
 \label{eq:ms-central-characters}
\end{align}
Since $q\equiv\kappa\pmod2$, the product of the two central characters is
trivial on $\RR^\times$.

There is a unique $G_0$-invariant bilinear pairing
\[
 [\,\cdot\,,\,\cdot\,]_\kappa:
 D_\kappa^+\times D_\kappa^-
 \longrightarrow
 \CC
\]
normalized so that
\[
 [v_\kappa^D,v_{-\kappa}^D]_\kappa=1.
\]
More explicitly, for $r,s\in\NN_0$, we have
\begin{align*}
 \left[
 v_{\kappa+2r}^D,
 v_{-\kappa-2s}^D
 \right]_\kappa
 =
 \delta_{r,s}\binom{\kappa+r-1}{r}^{-1},
\end{align*}
where $\delta_{r,s}$ is $1$ if $r=s$, otherwise $0$.

With the normalization, we have
\begin{align}
 \left[
 J_\kappa^{-1}v,
 J_\kappa u
 \right]_\kappa
 =
 \left[
 u,
 v
 \right]_\kappa
 \qquad
 (u\in D_\kappa^+,\ v\in D_\kappa^-).
 \label{eq:ms-pairing-reflection-compatibility}
\end{align}

For $u\in \widehat{D}_\kappa$, write
\[
 u=u^++u^-,
 \qquad
 u^\pm\in D_\kappa^\pm.
\]
By using
\eqref{eq:ms-GL2C-restriction},
we regard the operators
$\widehat{\cB}_\nu^\pm$ as acting on
$\widehat{\Pi}|_{G}$.
For generic $\nu$, we define
\begin{align*}
 \Lambda_{\nu,q}(v,u)
 &:=
 \widehat d_{\nu,\kappa,0}^{-1}
 \left\{
 \left[
 \widehat{\cB}_\nu^+(v),
 u^-
 \right]_\kappa
 +
 (-\ii)^q
 \left[
 u^+,
 \widehat{\cB}_\nu^-(v)
 \right]_\kappa
 \right\}.
\end{align*}

The $G_0$-invariance follows immediately from the
$G_0$-equivariance of
$\widehat{\cB}_\nu^\pm$ and the invariance of
$[\,\cdot\,,\,\cdot\,]_\kappa$.

\begin{proposition}
\label{proposition:ms-scalar-Shintani-functional}
The $G_0$-invariant bilinear form
$\Lambda_{\nu,q}$ is $\G_0$-invariant. Hence
\begin{align*}
 \Lambda_{\nu,q}
 \in
 \Hom_{\G_0}
 \left(
 \widehat{\Pi}\otimes\widehat{D}_\kappa,
 \CC
 \right).
\end{align*}
\end{proposition}

\begin{proof}
The scalar factor
$\widehat d_{\nu,\kappa,0}^{-1}$
plays no role in the invariance.
The center is handled by
\eqref{eq:ms-central-characters}.

It remains to check the action of $\delta_\RR$.
Since
\[
 \delta_\RR=(-\ii I_2)\delta_\CC,\qquad
 \omega_{\widehat{\Pi}}(-\ii I_2)
 =
 (-\ii)^q,
\]
the definition
\eqref{eq:holomorphic-normalized-negative-family}
gives
\begin{align*}
 \widehat{\cB}_\nu^+
 \left(
 \widehat{\Pi}(\delta_\RR)v
 \right)
 =
 (-\ii)^q
 J_\kappa^{-1}
 \widehat{\cB}_\nu^-(v).
\end{align*}
By applying this identity once more and using $\delta_\RR^2=1$, we obtain
\begin{align*}
 \widehat{\cB}_\nu^-
 \left(
 \widehat{\Pi}(\delta_\RR)v
 \right)
 =
 (-\ii)^{-q}
 J_\kappa
 \widehat{\cB}_\nu^+(v).
\end{align*}
On the other hand,
\[
 \left(
 \widehat{D}_\kappa(\delta_\RR)u
 \right)^+
 =
 \widehat{D}_\kappa(\delta_\RR)u^-
 =
 J_\kappa^{-1}u^-,
 \qquad
 \left(
 \widehat{D}_\kappa(\delta_\RR)u
 \right)^-
 =
 \widehat{D}_\kappa(\delta_\RR)u^+
 =
 J_\kappa u^+.
\]
Therefore, by
\eqref{eq:ms-pairing-reflection-compatibility},
\begin{align*}
 &\Lambda_{\nu,q}
 \left(
 \widehat{\Pi}(\delta_\RR)v,
 \widehat{D}_\kappa(\delta_\RR)u
 \right)\\
 &\qquad=
 \widehat d_{\nu,\kappa,0}^{-1}
 \left\{
 (-\ii)^q
 \left[
 J_\kappa^{-1}\widehat{\cB}_\nu^-(v),
 J_\kappa u^+
 \right]_\kappa
 +
 \left[
 J_\kappa^{-1}u^-,
 J_\kappa\widehat{\cB}_\nu^+(v)
 \right]_\kappa
 \right\}\\
 &\qquad=
 \Lambda_{\nu,q}(v,u).
\end{align*}
Since $\G_0$ is generated by
$G_0$, the center $\RR^\times I_2$, and $\delta_\RR$, we have the assertion.
\end{proof}

For $v\in \widehat{\Pi}$, we define the $\widehat{D}_\kappa^{\vee}$-valued function
$\mathscr S_{\nu,v}$ on $\G$ by
\begin{align*}
 \mathscr S_{\nu,v}(g)(u)
 :=
 \Lambda_{\nu,q}
 \left(
 \widehat{\Pi}(g)v,
 u
 \right)
 \qquad
 \left(
 g\in\G,\
 u\in \widehat{D}_\kappa
 \right).
\end{align*}
Then
\begin{align}
 \mathscr S_{\nu,v}(hg)
 =
 \widehat{D}_\kappa^\vee(h)
 \mathscr S_{\nu,v}(g)
 \qquad
 (h\in\G_0,\ g\in\G).
 \label{eq:ms-dual-valued-Shintani-equivariance}
\end{align}

We introduce the generalized Siegel principal series
\begin{align*}
 \mathfrak{I}(s)
 =
 \Ind_{\mathrm{P}_1}^{\G_1}
 \left(
 \widehat{D}_\kappa\boxtimes|\alpha|^{-s}
 \right).
\end{align*}
Thus every $f_s\in\mathfrak{I}(s)$ satisfies
\begin{align}
 f_s\bigl(m(\beta,\alpha)ug_1\bigr)
 =
 |\alpha|^{-s}
 \widehat{D}_\kappa(\beta)
 f_s(g_1)
 \label{eq:ms-Siegel-section-transformation}
\end{align}
for $\beta\in\G_0$, $\alpha\in\RR^\times$,
$u\in\mathrm{N}_1$, and $g_1\in\G_1$.

Here and below, for $u\in \widehat{D}_\kappa$, $\lambda\in \widehat{D}_\kappa^{\vee}$, $\langle u,\lambda \rangle$ denotes the natural pairing:
\[
 \langle u,\lambda\rangle
 =
 \lambda(u).
\]
Whenever the integral is absolutely convergent, we define
\begin{align}
 Z_\infty(s;v,f_s)
 &:=
 \int_{\G_0\backslash\G}
 \left\langle
 f_s(\iota_\G(g)),
 \mathscr S_{\nu,v}(g)
 \right\rangle
 \,d\dot g.
 \label{eq:ms-local-zeta-pairing}
\end{align}

\begin{lemma}
\label{lemma:ms-local-zeta-integrand-well-defined}
The integrand in
\eqref{eq:ms-local-zeta-pairing}
is left $\G_0$-invariant.
Hence the local zeta integral is well defined on
$\G_0\backslash\G$.
\end{lemma}

\begin{proof}
Let $h\in\G_0$.
Since
\[
 \iota_\G(h)=m(h,1),
\]
we have
\[
 f_s(\iota_\G(hg))
 =
 \widehat{D}_\kappa(h)
 f_s(\iota_\G(g)).
\]
On the other hand,
\eqref{eq:ms-dual-valued-Shintani-equivariance}
gives
\[
 \mathscr S_{\nu,v}(hg)
 =
 \widehat{D}_\kappa^\vee(h)
 \mathscr S_{\nu,v}(g).
\]
The assertion follows from the invariance of the natural pairing.
\end{proof}

For a positive Iwasawa decomposition
\[
 \iota_\G(g)
 =
 m\bigl(\beta(g),\alpha(g)\bigr)
 u_1(g)k_1(g),
\]
we have
\[
 f_s(\iota_\G(g))
 =
 \alpha(g)^{-s}
 \widehat{D}_\kappa(\beta(g))
 f_s(k_1(g)).
\]
Hence
\begin{align*}
 Z_\infty(s;v,f_s)
 =
 \int_{\G_0\backslash\G}
 \alpha(g)^{-s}
 \left\langle
 f_s(k_1(g)),
 \mathscr S_{\nu,v}
 \left(
 \beta(g)^{-1}g
 \right)
 \right\rangle
 \,d\dot g.
\end{align*}

\subsection{Central-weight $U(2)$-types and flat sections}

In this subsection, we construct a family of flat sections of
$\mathfrak{I}(s)$ belonging to $U(2)$-types
which have the same restriction to $SU(2)$
but different central weights.
These sections will be used to construct
the test sections adapted to the archimedean
Asai $L$-factor.

Write
\[
 w^{(+)}
 =
 w_\kappa^{(\kappa)},
 \qquad
 w^{(-)}
 =
 w_0^{(\kappa)}
\]
Then $w^{(+)}$ and $w^{(-)}$ have $SO(2)$-weights $\kappa$ and $-\kappa$,
respectively. Moreover we put
\[
w^{(+),\vee}
 =
 w_\kappa^{(\kappa),\vee},
 \qquad
 w^{(-),\vee}
 =
 w_0^{(\kappa),\vee}.
\]

Let $p\in\ZZ$ with $p\equiv\kappa\pmod2$. Recall the irreducible representation
\begin{align*}
 \tau_{\kappa,p}
 =
 \det^{(p-\kappa)/2}\otimes\operatorname{Sym}^{\kappa}
\end{align*}
of $U(2)$, and denote its representation space by $W_{\kappa,p}$.
Then
\begin{align*}
 \tau_{\kappa,p}|_{SU(2)}
 &\simeq
 \tau_\kappa,
 \qquad
 \tau_{\kappa,p}(zI_2)
 =
 z^p.
\end{align*}

For the actual embedding of $K$ into $\K_1\simeq U(2)$ fixed in
Lemma~\ref{lemma:ms-compact-K-embedding}, we normalize it as follows.
\begin{align*}
 \jmath_p
 &:=
 \tau_{\kappa}(r_{\pi/4})
 :
 W_\kappa
 \rightarrow
 W_\kappa
 =
 W_{\kappa,p}.
\end{align*}
Then, by
\eqref{eq:ms-compact-K-embedding},
\[
 \tau_{\kappa,p}\bigl(\iota_\G(k)\bigr)\jmath_p
 =
 \tau_{\kappa,p}(r_{\pi/4}kr_{-\pi/4})
 \tau_{\kappa,p}(r_{\pi/4})
 =
 \jmath_p\tau_\kappa(k)
 \qquad(k\in K).
\]
We denote the induced identification on dual spaces by
\begin{align*}
 \jmath_p^{-\vee}
 :=
 (\jmath_p^{-1})^\vee:
 W_\kappa^\vee
 \xrightarrow{\ \sim\ }
 W_{\kappa,p}^\vee|_K.
\end{align*}

Put
\begin{align*}
 e_{\kappa,p}^{(+)}
 &:=
 \jmath_p(w^{(+)}),
 \qquad
 e_{\kappa,p}^{(-)}
 :=
 \jmath_p(w^{(-)}).
\end{align*}
The vectors $e_{\kappa,p}^{(+)}$ and $e_{\kappa,p}^{(-)}$ have $SO(2)$-weights
$\kappa$ and $-\kappa$, respectively.

\begin{lemma}
\label{lemma:ms-reflection-phase-p}
We have
\begin{align*}
 \tau_{\kappa,p}(\delta_\RR)e_{\kappa,p}^{(+)}
 =
 \eta_p e_{\kappa,p}^{(-)},
 \qquad
 \eta_p
 :=
 \ii^\kappa
 (-1)^{(p+\kappa)/2}.
\end{align*}
\end{lemma}

\begin{proof}
In the polynomial realization of $W_{\kappa,p}$,
\[
 \tau_{\kappa,p}(\delta_\RR)w_j^{(\kappa)}
 =
 (-1)^{(p+\kappa)/2}
 w_{\kappa-j}^{(\kappa)}.
\]
In particular,
\[
\tau_{\kappa,p}(\delta_\RR)w^{(+)}
 =
 (-1)^{(p+\kappa)/2}
 w^{(-)}
\]
Moreover,
\[
 \delta_\RR r_{\pi/4}
 =
 r_{-\pi/4}\delta_\RR.
\]
Since $w^{(-)}$ has $SO(2)$-weight $-\kappa$,
\[
 \tau_{\kappa,p}(r_{-\pi/4})w^{(-)}
 =
 \ii^\kappa
 \tau_{\kappa,p}(r_{\pi/4})w^{(-)}.
\]
Therefore
\begin{align*}
 \tau_{\kappa,p}(\delta_\RR)e_{\kappa,p}^{(+)}
 &=
 \tau_{\kappa,p}(\delta_\RR r_{\pi/4})w^{(+)}\\
 &=
 (-1)^{(p+\kappa)/2}
 \tau_{\kappa,p}(r_{-\pi/4})w^{(-)}
 =
 \ii^\kappa
 (-1)^{(p+\kappa)/2}
 e_{\kappa,p}^{(-)}.
 \qedhere
\end{align*}
\end{proof}

Let
\[
 \widehat{\cW}_\kappa
 =
 \CC v_\kappa^D
 \oplus
 \CC v_{-\kappa}^D
\]
be the minimal $O(2)$-type of $\widehat{D}_\kappa$.
Define $B_{\kappa,p}:W_{\kappa,p}^\vee
 \longrightarrow
 \widehat{\cW}_\kappa$ by
\begin{align}
 B_{\kappa,p}(\mu)
 =
 \mu(e^{(+)}_{\kappa,p})v_{-\kappa}^D
 +
 \eta_p\mu(e^{(-)}_{\kappa,p})v_\kappa^D.
 \label{eq:ms-Bp-explicit}
\end{align}
It is easy to see that $B_{\kappa,p}$ is $O(2)$-equivariant.

\begin{remark}
By Lemma~\ref{lemma:ms-reflection-phase-p}, the $O(2)$-submodule of
$W_{\kappa,p}$ generated by $e_{\kappa,p}^{(+)}$ is isomorphic to
$\widehat{\cW}_\kappa$.
Hence there exists a unique $O(2)$-intertwining map
\begin{align*}
 A_{\kappa,p}:
 \widehat{\cW}_\kappa
 \longrightarrow
 W_{\kappa,p},\qquad
 A_{\kappa,p}(v_\kappa^D)=e_{\kappa,p}^{(+)}.
\end{align*}
By the reflection normalization
\eqref{eq:ms-GL2R-reflection-normalization}, we have
\begin{align*}
 A_{\kappa,p}(v_{-\kappa}^D)
 =
 \eta_p e_{\kappa,p}^{(-)}.
\end{align*}

Define a nondegenerate $O(2)$-invariant bilinear form on
$\widehat{\cW}_\kappa$ by
\[
 (u,v)_{\widehat{\cW}_\kappa}
 =
 [u^+,v^{-}]_\kappa
 +
 [v^{+},u^-]_\kappa,
\]
and $\mathbf b_\kappa:
 \widehat{\cW}_\kappa
 \xrightarrow{\ \sim\ }
 \widehat{\cW}_\kappa^\vee$ by
\[
 \mathbf b_\kappa(v)(u)
 =
 (u,v)_{\widehat{\cW}_\kappa}.
\]
Then
\begin{align*}
 B_{\kappa,p}
 &=
 \mathbf b_\kappa^{-1}
 \circ
 A_{\kappa,p}^\vee
 :
 W_{\kappa,p}^\vee
 \longrightarrow
 \widehat{\cW}_\kappa.
\end{align*}
\end{remark}

For later use, for $\lambda\in W_\kappa^\vee$, we have
\begin{align*}
 B_{\kappa,p}\left(\jmath_p^{-\vee}(\lambda)\right)
 =
 \lambda(w^{(+)})v_{-\kappa}^D
 +
 \eta_p\lambda(w^{(-)})v_\kappa^D.
\end{align*}
In particular, if
\begin{align*}
e_{\kappa,p}^{(+),\vee}
 :=
 \jmath_p^{-\vee}
 (
 w^{(+),\vee}
 ),
\end{align*}
then
\begin{align}
 B_{\kappa,p}(e_{\kappa,p}^{(+),\vee})
 =
 v_{-\kappa}^D.
 \label{eq:ms-Bp-positive-dual}
\end{align}

In the compact picture,
\begin{align*}
 \mathfrak{I}(s)|_{\K_1}
 \simeq
 \Ind_{O(2)}^{\K_1}
 \left(
 \widehat{D}_\kappa|_{O(2)}
 \right),
\end{align*}
where $O(2)$ is identified with $\mathrm{P}_1\cap\K_1$ by
Lemma~\ref{lemma:ms-PcapK1}. Since the only $O(2)$-module common to $W_{\kappa,p}^\vee$ and $\widehat{D}_\kappa$ is $\widehat{\cW}_\kappa$ and $\dim_\CC\Hom_{O(2)}(\widehat{\cW}_\kappa,\widehat{D}_\kappa)=1$, we have
\[
\dim_\CC \Hom_{O(2)}(W_{\kappa,p}^\vee,\widehat{D}_\kappa)=1,
\]
that is,
\[
\Hom_{O(2)}(W_{\kappa,p}^\vee,\widehat{D}_\kappa)=\CC B_{\kappa,p}
\]
By Frobenius reciprocity, we have
\[
\dim_\CC \Hom_{\K_1}(W_{\kappa,p}^\vee,\mathfrak{I}(s))=1
\]
for all $p$ with $p \equiv \kappa \pmod 2$.
We consider a $\K_1$-equivariant family
\begin{align*}
 \cF_{\kappa,p,s}^{\vee}:
 W_{\kappa,p}^\vee
 \longrightarrow
 \mathfrak{I}(s)
\end{align*}
characterized on $\K_1$ by
\begin{align*}
 \left[
 \cF_{\kappa,p,s}^{\vee}(\lambda)
 \right](k)
 =
 B_{\kappa,p}
 \left(
 \tau_{\kappa,p}^\vee(k)\lambda
 \right)
 \qquad
 (k\in\K_1).
\end{align*}
Then
\[
\Hom_{\K_1}(W_{\kappa,p}^\vee, \mathfrak{I}(s))=\CC \cF_{\kappa,p,s}^{\vee}.
\]
The restriction of
$\cF_{\kappa,p,s}^{\vee}(\lambda)$ to $\K_1$
is independent of $s$.

We shall use the distinguished component section
\begin{align*}
 f_{\kappa,p,s}^{\circ}
 :=
 \cF_{\kappa,p,s}^{\vee}
 \left(
e_{\kappa,p}^{(+),\vee}
 \right)
 \in
 \mathfrak{I}(s).
\end{align*}
By
\eqref{eq:ms-Bp-positive-dual},
\begin{align}
 f_{\kappa,p,s}^{\circ}(I_4)
 =
 v_{-\kappa}^D.
 \label{eq:ms-component-standard-section-at-one}
\end{align}

Since
$\tau_{\kappa,p}^\vee(zI_2)e_{\kappa,p}^{+,\vee}=z^{-p}e_{\kappa,p}^{+,\vee}$,
Lemma~\ref{lemma:ms-iwasawa-alpha-t} gives
\begin{align*}
 f_{\kappa,p,s}^{\circ}
 \left(
 k_1(\alpha_t)
 \right)
 =
 \zeta_t^{-p}v_{-\kappa}^D.
\end{align*}

\subsection{The $\Asai^+$-adapted section}

The choice of test section in the local zeta
integral depends on the parities of the
integers occurring in the Langlands parameter
of $\widehat{\Pi}^\vee$.
In this subsection, we construct suitable
linear combinations of the flat sections
obtained above according to these parities.

\begin{lemma}
\label{lemma:ms-contragredient-lift}
We have
\begin{align*}
 \widehat{\Pi}^\vee
 \simeq
 \widehat{\Pi}_{\nu,\kappa;-q}.
\end{align*}
\end{lemma}

Let $\varepsilon_1,\varepsilon_2\in\{0,1\}$ with
\begin{align*}
 \varepsilon_1
 &\equiv
 \frac{-q+\kappa}{2},
 \quad
 \varepsilon_2
 \equiv
 \frac{-q-\kappa}{2}
 \pmod2.
\end{align*}

Put
\[
 \bm{\varepsilon}
 =
 (\varepsilon_1,\varepsilon_2),
\]
and
\begin{align}
 d
 &:=
 \varepsilon_2+\varepsilon_1,
 \qquad
 \delta
 :=
 \varepsilon_2-\varepsilon_1.
 \label{eq:ms-dual-parity-degree-and-sign}
\end{align}
Then
\[
 d\in\{0,1,2\} \quad \delta \in \{-1,\,0,\,1\} \quad
 \text{with}\quad
 d\equiv \delta \equiv \kappa\pmod2.
\]
In particular, $d=1$ if and only if $\kappa$ is odd.
In that case, we have $\delta\in\{\pm1\}$, more precisely,
\begin{align*}
 \delta
 =
 \ii^{q-\kappa}.
\end{align*}

For each $\bm{\varepsilon}=(\varepsilon_1,\varepsilon_2) \in \{0,1\}^2$ with $d\equiv\kappa\pmod2$, we define the $\Asai^+$-adapted flat section by
\begin{align}
 f_{\bm{\varepsilon},s}^{\circ}
 :=
 \frac{\kappa+1}{2}
 \begin{cases}
 f_{\kappa,0,s}^{\circ},
 &(\bm{\varepsilon}=(0,0)),
 \\[1mm]
 a_\delta f_{\kappa,1,s}^{\circ}
 +
 b_\delta f_{\kappa,-1,s}^{\circ},
 &(\bm{\varepsilon}=(1,0),\,(0,1)),
 \\[1mm]
 \dfrac{1}{2}
 \left(
 f_{\kappa,2,s}^{\circ}
 +
 f_{\kappa,-2,s}^{\circ}
 \right),
 &(\bm{\varepsilon}=(1,1)),
 \end{cases}
 \label{eq:ms-Asai-adapted-section}
\end{align}
where
\begin{align*}
 a_\delta
 =
 \frac{1-\ii\delta}{2},
 \qquad
 b_\delta
 =
 \frac{1+\ii\delta}{2}.
\end{align*}

For the radial calculation, put
\[
 C_t=\cosh(2t).
\]
We have
\begin{align*}
 f_{\bm{\varepsilon},s}^{\circ}
 \left(
 k_1(\alpha_t)
 \right)
 =
 \frac{\kappa+1}{2}
 e^{\delta t}
 C_t^{-d/2}
 v_{-\kappa}^D,
\end{align*}
where $k_1(\alpha_t)$ is as in Lemma \ref{lemma:ms-iwasawa-alpha-t}.

\subsection{Evaluation and nonvanishing}

In this subsection, by using the explicit formula for Shintani functions and Schur orthogonality, we reduce the local zeta
integral to a one-dimensional integral.
We also establish its absolute convergence and nonvanishing.

\begin{theorem}
\label{theorem:ms-matched-local-zeta-integral}
Assume that $s$ satisfies the condition
\begin{align}
 2\Re(s-1)+d
 >
 \left|
 \Re(\nu-\delta)
 \right|.
 \label{eq:ms-matched-convergence-condition}
\end{align}
Then
\begin{align}
 Z_\infty
 (
 s;
 v^{(+)},
 f_{\bm{\varepsilon},s}^{\circ}
 )
 &=
 \int_{-\infty}^\infty
 e^{-(\nu-\delta)t}
 C_t^{-(s-1)-d/2}
 \,dt.
 \label{eq:ms-matched-beta-integral}
\end{align}
In particular, for every $\kappa\geq1$, there are parameters in the
region of absolute convergence such that
\[
 Z_\infty
(
 s;
 v^{(+)},
 f_{\bm{\varepsilon},s}^{\circ}
 )
 \neq0.
\]
Consequently, its meromorphic continuation obtained in the next subsection
is not identically zero.
\end{theorem}

Put
\begin{align*}
 v^{(+)}
 :=
 \iota_{\nu,\kappa}^{(\kappa)}(w^{(+)}),\qquad
 v^{(-)}
 :=
 \iota_{\nu,\kappa}^{(\kappa)}(w^{(-)})
 \in
 \widehat{\Pi}.
\end{align*}
We first compute the $K_0\backslash K$-average of the integrand.

By \eqref{eq:step4-minimal-highest-weight-Shintani}, we have
\begin{align}
 \widehat d_{\nu,\kappa,0}^{-1}
 \widehat{\cB}_\nu^+
 \left(
 \Pi_{\nu,\kappa}(\alpha_t)v^{(+)}
 \right)
 =
 e^{-\nu t}C_t^{-1}v_\kappa^D.
 \label{eq:ms-adapted-positive-radial}
\end{align}
On the other hand, the polynomial realization gives
\[
 \tau_\kappa(\delta_\CC)w^{(-)}
 =
 (-\ii)^\kappa w^{(+)}.
\]
Hence
\[
 \Pi_{\nu,\kappa}(\delta_\CC)
 \left(
 \ii^\kappa v^{(-)}
 \right)
 =
 v^{(+)}.
\]
By using \eqref{eq:holomorphic-normalized-negative-family}
and \eqref{eq:discrete-reflection-relation}, we obtain
\begin{align}
 \widehat d_{\nu,\kappa,0}^{-1}
 \widehat{\cB}_\nu^-
 \left(
 \Pi_{\nu,\kappa}(\alpha_t)v^{(-)}
 \right)
 =
 \ii^{-\kappa}
 e^{\nu t}C_t^{-1}v_{-\kappa}^D.
 \label{eq:ms-adapted-negative-radial}
\end{align}

\begin{proposition}
\label{proposition:ms-Asai-radial-K-average}
For every $t\in\RR$, we have
\begin{align*}
 &\int_{K_0\backslash K}
 \left\langle
 f_{\bm{\varepsilon},s}^{\circ}
 \bigl(\iota_\G(\alpha_tk)\bigr),
 \mathscr S_{\nu,v^{(+)}}(\alpha_tk)
 \right\rangle
 \,d\dot k
 =
 C_t^{-s-d/2-1}
 \cosh\left((\nu-\delta)t\right)
\end{align*}
\end{proposition}

For $t\in\RR$, put
\begin{align}
 I_p(t)
 &:=
 \int_{K_0\backslash K}
 \left\langle
 f_{\kappa,p,s}^{\circ}
 \bigl(\iota_\G(\alpha_tk)\bigr),
 \mathscr S_{\nu,v^{(+)}}(\alpha_tk)
 \right\rangle
 \,d\dot k.
 \label{eq:ms-definition-Ip}
\end{align}
We also put
\begin{align}
 \theta_p
 &:=
 (-\ii)^q\eta_p\ii^{-\kappa}
 =
 \ii^{\kappa+p-q}.
 \label{eq:ms-theta-p}
\end{align}

In order to prove Proposition~\ref{proposition:ms-Asai-radial-K-average}, it is enough to show the following.

\begin{lemma}
\label{lemma:ms-radial-K-average}
For every $t\in\RR$, we have
\begin{align*}
 I_p(t)
 =
 \frac{1}{\kappa+1}
 C_t^{-s-1}\zeta_t^{-p}
 \left(
 e^{-\nu t}
 +
 \theta_p e^{\nu t}
 \right).
\end{align*}
\end{lemma}

\begin{proof}
For $k\in K$, we put
\begin{align*}
 a_+(k)
 &:=
 w^{(+),\vee}
 \bigl(\tau_\kappa(k)w^{(+)}\bigr),
 &
 a_-(k)
 &:=
 w^{(+),\vee}
 \bigl(\tau_\kappa(k)w^{(-)}\bigr),
 &
 b_-(k)
 &:=
 w^{(-),\vee}
 \bigl(\tau_\kappa(k)w^{(+)}\bigr).
\end{align*}
By Lemma~\ref{lemma:ms-iwasawa-alpha-t} and \eqref{eq:ms-Bp-explicit},
we have
\begin{align*}
 f_{\kappa,p,s}^{\circ}
 \bigl(\iota_\G(\alpha_tk)\bigr)
 =
 C_t^{-s}\zeta_t^{-p}
 \left(
 a_+(k^{-1})v_{-\kappa}^D
 +
 \eta_p a_-(k^{-1})v_\kappa^D
 \right).
\end{align*}
By using
\eqref{eq:ms-adapted-positive-radial} and \eqref{eq:ms-adapted-negative-radial}, we obtain
\begin{align*}
 &\left\langle
 f_{\kappa,p,s}^{\circ}
 \bigl(\iota_\G(\alpha_tk)\bigr),
 \mathscr S_{\nu,v^{(+)}}(\alpha_tk)
 \right\rangle
 \\
 &\qquad=
 C_t^{-s-1}\zeta_t^{-p}
 \left(
 e^{-\nu t}a_+(k^{-1})a_+(k)
 +
 \theta_p e^{\nu t}a_-(k^{-1})b_-(k)
 \right).
\end{align*}

The products
$a_+(k^{-1})a_+(k)$ and $a_-(k^{-1})b_-(k)$
are left $K_0$-invariant.
Since the Haar measures on $K_0$ and $K$ are normalized to have
total volume one, their integrals over $K_0\backslash K$ may be
computed over $K$.
By Schur orthogonality for the irreducible $K$-module $W_\kappa$, we have
\begin{align*}
 \int_{K_0\backslash K}
 a_+(k^{-1})a_+(k)\,d\dot k
 &=
 \int_{K_0\backslash K}
 a_-(k^{-1})b_-(k)\,d\dot k
 =
 \frac{1}{\kappa+1}.
\end{align*}
Substituting these identities into
\eqref{eq:ms-definition-Ip}
gives
\[
 I_p(t)
 =
 \frac{1}{\kappa+1}
 C_t^{-s-1}\zeta_t^{-p}
 \left(
 e^{-\nu t}
 +
 \theta_p e^{\nu t}
 \right),
\]
as required.
\end{proof}

\begin{proof}[Proof of Theorem \ref{theorem:ms-matched-local-zeta-integral}]

We first verify absolute convergence before taking the
$K_0\backslash K$-average.
Write
\[
 f_{\bm{\varepsilon},s}^{\circ}
 =
 \frac{\kappa+1}{2}
 \sum_p c_p f_{\kappa,p,s}^{\circ},
\]
where the nonzero coefficients $c_p$ are as in
\eqref{eq:ms-Asai-adapted-section}.
From the definition of $\zeta_t$ and
\eqref{eq:ms-theta-p}, we obtain
\begin{align*}
 \sum_p c_p\zeta_t^{-p}
 &=
 e^{\delta t}C_t^{-d/2},
 &
 \sum_p c_p\theta_p\zeta_t^{-p}
 &=
 e^{-\delta t}C_t^{-d/2}.
\end{align*}
Thus the pointwise identity in the proof of
Lemma~\ref{lemma:ms-radial-K-average} yields
\begin{align*}
 &\left\langle
 f_{\bm{\varepsilon},s}^{\circ}
 \bigl(\iota_\G(\alpha_tk)\bigr),
 \mathscr S_{\nu,v^{(+)}}(\alpha_tk)
 \right\rangle
 \\
 &\quad=
 \frac{\kappa+1}{2}C_t^{-s-1-d/2}
 \left(
 e^{-(\nu-\delta)t}a_+(k^{-1})a_+(k)
 +
 e^{(\nu-\delta)t}a_-(k^{-1})b_-(k)
 \right).
\end{align*}
Since the matrix coefficients on $K$ are bounded,
there exists a constant $M>0$ such that
\begin{align*}
 &\left|
 \left\langle
 f_{\bm{\varepsilon},s}^{\circ}
 \bigl(\iota_\G(\alpha_tk)\bigr),
 \mathscr S_{\nu,v^{(+)}}(\alpha_tk)
 \right\rangle
 \right|
 \leq
 M C_t^{-\Re(s)-1-d/2}
 \left(
 e^{-\Re(\nu-\delta)t}
 +
 e^{\Re(\nu-\delta)t}
 \right).
\end{align*}
Multiplying this bound by $C_t^2$ and using $C_t\asymp e^{2|t|}$, we obtain an integrable majorant under
\eqref{eq:ms-matched-convergence-condition}.
Hence the original integral converges absolutely.

By Proposition~\ref{proposition:ms-Asai-radial-K-average},
the quotient measure
\eqref{eq:ms-quotient-measure-radial}
gives
\begin{align*}
 Z_\infty
 (
 s;
 v^{(+)},
 f_{\bm{\varepsilon},s}^{\circ}
 )
 &=
 \frac{1}{2}
 \int_{-\infty}^\infty
 C_t^{-(s-1)-d/2}
 \left(
 e^{-(\nu-\delta)t}
 +
 e^{(\nu-\delta)t}
 \right)
 dt.
\end{align*}
The convergence condition
\eqref{eq:ms-matched-convergence-condition}
follows from
$C_t\asymp e^{2|t|}$.
Changing $t$ to $-t$ in the second term yields
\eqref{eq:ms-matched-beta-integral}.

Finally, if $s$ and $\nu$ are real and satisfy
\eqref{eq:ms-matched-convergence-condition}, the integrand on the
right-hand side of
\eqref{eq:ms-matched-beta-integral}
is strictly positive.
Hence the integral is nonzero in a nonempty region of absolute convergence,
and its meromorphic continuation cannot be identically zero.
\end{proof}

\subsection{The archimedean $\Asai^+$ factor}

In this subsection, we evaluate the integral
\eqref{eq:ms-matched-beta-integral}
in terms of Gamma functions and express it
as a quotient of archimedean $L$-factors.
We compare the normalized local zeta
integral with the archimedean $\Asai^+$
$L$-factor of $\widehat{\Pi}^\vee$.

Put
\[
 \Gamma_\RR(u)
 =
 \pi^{-u/2}\Gamma(u/2),
 \qquad
 \Gamma_\CC(u)
 =
 2(2\pi)^{-u}\Gamma(u).
\]
We define the archimedean $L$-factors by
\begin{align*}
 L_\infty(s,\sgn^\kappa)
 &:=\Gamma_\RR(s+\overline{\kappa})
 ,\\
 L_\infty(s,\widehat{D}_\kappa,\Std)
 &:=\Gamma_\CC
 \left(
 s+\frac{\kappa-1}{2}
 \right)
 ,\\
 L_\infty(s,\widehat{\Pi}^\vee,\Asai^+)
 &:=
 \Gamma_\RR
 \left(
 s+\frac{\nu}{2}+\varepsilon_1
 \right)
 \Gamma_\RR
 \left(
 s-\frac{\nu}{2}+\varepsilon_2
 \right)
 \Gamma_\CC
 \left(
 s+\frac{\kappa}{2}
 \right),
\end{align*}
where $\overline{\kappa} \in \{0,1\}$ with $\overline{\kappa} \equiv \kappa \pmod 2$. For the archimedean Asai $L$-factor, see
\cite{ChenChengIshikawa}.

For $v\in \widehat{\Pi}$, $f_s\in\mathfrak{I}(s)$, we define the normalized local zeta integral by
\begin{align}
  Z_{\infty,\bm{\varepsilon}}^{*}(s;v,f_s)
 &:=
 2^{3-s-d/2}
 L_\infty
 \left(
 2s-2,\sgn^\kappa
 \right)
 L_\infty
 \left(
 s-\frac12,\widehat{D}_\kappa,\Std
 \right)
 Z_\infty(s;v,f_s).
 \label{eq:ms-Tate-normalized-local-zeta}
\end{align}
This normalization depends on
$\bm{\varepsilon}$ through $d$ and will be used below for both the
standard and the differentially modified Siegel sections.

For $d\in\{0,1,2\}$, let
$\overline d\in\{0,1\}$ be the reduction of $d$ modulo $2$, and put
\begin{align*}
 \cE_d(s)
 &:=
 \frac{
 \Gamma_\RR(2s-2+\overline d)
 }{
 \Gamma_\RR(2s-2+d)
 }.
\end{align*}
Then
\begin{align*}
 \cE_0(s)=
 \cE_1(s)=1,
 \qquad
 \cE_2(s)=\frac{\pi}{s-1}.
\end{align*}

\begin{theorem}
\label{theorem:ms-Tate-normalized-Asai-factor}
Let
\[
\nu\notin\{-|m|-2-2j\mid j\in\NN_0\}.
\]
Assume that $s$ satisfies the convergence conditions
\begin{align*}
 \Re\left(
 \frac{s-1}{2}+\frac\nu4+\frac{\varepsilon_1}{2}
 \right)>0,
 \qquad
 \Re\left(
 \frac{s-1}{2}-\frac\nu4+\frac{\varepsilon_2}{2}
 \right)>0.
\end{align*}
Then, for $v=v^{(+)}$, we have
\begin{align}
 Z_\infty
 \left(
 s;
 v^{(+)},
 f_{\bm{\varepsilon},s}^{\circ}
 \right)
 &=
 2^{s-3+d/2}
 \frac{
 \Gamma\left(
 \frac{s-1}{2}+\frac{\nu}{4}+\frac{\varepsilon_1}{2}
 \right)
 \Gamma\left(
 \frac{s-1}{2}-\frac{\nu}{4}+\frac{\varepsilon_2}{2}
 \right)
 }{
 \Gamma\left(
 s-1+\frac{d}{2}
 \right)
 }.
 \label{eq:ms-beta-gamma-evaluation}
\end{align}
Equivalently,
\begin{align}
 Z_\infty
 \left(
 s;
 v^{(+)},
 f_{\bm{\varepsilon},s}^{\circ}
 \right)
 ={}&
 2^{s-3+d/2}
 \Gamma_\RR(2s-2+d)^{-1}
 \frac{
 L_\infty
 \left(
 s-1,\widehat{\Pi}^\vee,\Asai^+
 \right)
 }{
 L_\infty
 \left(
 s-\frac12,\widehat{D}_\kappa,\Std
 \right)
 }.
 \label{eq:ms-raw-Asai-quotient}
\end{align}
Consequently, the normalization
\eqref{eq:ms-Tate-normalized-local-zeta}
satisfies
\begin{align}
  Z_{\infty,\bm{\varepsilon}}^{*}
 \left(
 s;
 v^{(+)},
 f_{\bm{\varepsilon},s}^{\circ}
 \right)
 =
 \cE_d(s)
 L_\infty
 \left(
 s-1,\widehat{\Pi}^\vee,\Asai^+
 \right).
 \label{eq:ms-Tate-normalized-Asai-factor}
\end{align}
All three right-hand sides give the meromorphic continuation in $(s,\nu)$.
\end{theorem}

\begin{proof}
Set
\[
 A=s-1+\frac d2,
 \qquad
 \xi=\nu-\delta.
\]
Then
\eqref{eq:ms-matched-beta-integral}
becomes
\[
 \int_{-\infty}^{\infty}
 e^{-\xi t}
 \cosh(2t)^{-A}\,dt.
\]
By changing the variable to $x=e^{4t}$, we have
\begin{align*}
 \int_{-\infty}^\infty
 e^{-\xi t}
 \cosh(2t)^{-A}\,dt
 &=
 2^{A-2}
 \int_0^\infty
 x^{A/2-\xi/4-1}
 (1+x)^{-A}\,dx\\
 &=
 2^{A-2}
 \frac{
 \Gamma\left(
 \frac{A}{2}-\frac{\xi}{4}
 \right)
 \Gamma\left(
 \frac{A}{2}+\frac{\xi}{4}
 \right)
 }{
 \Gamma(A)
 }.
\end{align*}
By
\eqref{eq:ms-dual-parity-degree-and-sign},
\[
 \frac A2+\frac\xi4
 =
 \frac{s-1}{2}+\frac\nu4+\frac{\varepsilon_1}{2},
 \qquad
 \frac A2-\frac\xi4
 =
 \frac{s-1}{2}-\frac\nu4+\frac{\varepsilon_2}{2}.
\]
This proves
\eqref{eq:ms-beta-gamma-evaluation} and, using the definition of $\Gamma_\RR$ gives
\eqref{eq:ms-raw-Asai-quotient}.

Finally, since $d\equiv\kappa\pmod2$, we have $\sgn^\kappa=\sgn^{\overline d}$.
By multiplying \eqref{eq:ms-raw-Asai-quotient}
by the normalization factor in
\eqref{eq:ms-Tate-normalized-local-zeta},
the powers of $2$ cancel and
\[
 \frac{
 L_\infty
 \left(
 2s-2,\sgn^\kappa
 \right)
 }{
 \Gamma_\RR(2s-2+d)
 }
 =
 \cE_d(s).
\]
This proves
\eqref{eq:ms-Tate-normalized-Asai-factor}.
\end{proof}

\subsection{Removal of the $d=2$ residual factor}
\label{subsection:ms-d2-raising-operator}

By Theorem~\ref{theorem:ms-Tate-normalized-Asai-factor},
the normalized local integral is exactly the local $\Asai^+$-factor
for $d=0$ and $d=1$.
In this subsection, we treat the case
\[
 \bm{\varepsilon}=(1,1),
 \qquad
 d=2.
\]
In this case, $\kappa$ is even.
We may assume that $\kappa\geq2$.
By Theorem \ref{theorem:ms-Tate-normalized-Asai-factor},
\begin{align*}
 Z_{\infty,(1,1)}^{*}
 \left(
 s;
 v^{(+)},
 f_{\bm{\varepsilon},s}^{\circ}
 \right)
 &=
 \frac{\pi}{s-1}
 L_\infty
 \left(
 s-1,\widehat{\Pi}^\vee,\Asai^+
 \right).
\end{align*}
We remove the residual factor by a differential operator constructed
from the highest-weight shift operators of \cite{PSS}.

\subsubsection{Action of a highest-weight shift operator}

For $\lambda\in W_{\kappa,p}^\vee$ and $w\in W_{\kappa,p}$, put
\begin{align*}
 \cM_{\lambda,w}(k)
 :=
 \lambda
 \left(
 \tau_{\kappa,p}(k)^{-1}w
 \right)
 \qquad
 (k\in\K_1).
\end{align*}
Thus $\cM_{\lambda,w}$ is the matrix coefficient of
$\tau_{\kappa,p}$ for $(\lambda,w)$.
Since
\begin{align*}
 B_{\kappa,p}(\lambda)
 =
 \lambda(e_{\kappa,p}^{(+)})v_{-\kappa}^D
 +
 \eta_p\,\lambda(e_{\kappa,p}^{(-)})v_\kappa^D
 \qquad
 (\lambda\in W_{\kappa,p}^\vee),
\end{align*}
we have
\begin{align}
 \left[
 \cF_{\kappa,p,s}^{\vee}(\lambda)
 \right](k)
 ={}&
 \cM_{\lambda,e_{\kappa,p}^{(+)}}(k)
 v_{-\kappa}^D
 +
 \eta_p
 \cM_{\lambda,e_{\kappa,p}^{(-)}}(k)
 v_\kappa^D.
 \label{eq:ms-flat-section-matrix-coefficient}
\end{align}

Let
$\lambda_{\kappa,p}^{\mathrm{hw}}\in W_{\kappa,p}^\vee$
be the highest-weight functional in the polynomial realization with respect to the standard diagonal torus,
normalized so that
\begin{align*}
 \lambda_{\kappa,p}^{\mathrm{hw}}
 \left(
 z_1^{j}z_2^{\kappa-j}
 \right)
 =
 \delta_{0,j}
 \qquad
 (0\leq j\leq\kappa),
\end{align*}
and put
\begin{align*}
 f_{\kappa,p,s}^{\mathrm{hw}}
 &:=
 \cF_{\kappa,p,s}^{\vee}
 \left(
 \lambda_{\kappa,p}^{\mathrm{hw}}
 \right)
 \in\mathfrak{I}(s).
\end{align*}
By \eqref{eq:ms-flat-section-matrix-coefficient}, we have
\begin{align}
 f_{\kappa,p,s}^{\mathrm{hw}}(k)
 ={}&
 \cM_{
 \lambda_{\kappa,p}^{\mathrm{hw}},
 e_{\kappa,p}^{(+)}
 }(k)
 v_{-\kappa}^D
 +
 \eta_p
 \cM_{
 \lambda_{\kappa,p}^{\mathrm{hw}},
 e_{\kappa,p}^{(-)}
 }(k)
 v_\kappa^D.
 \label{eq:ms-highest-section-matrix-coefficient}
\end{align}
Note that the vectors
$e_{\kappa,p}^{(\pm)}$ are independent of $p$ in the polynomial realization.
The same is also true of $\lambda_{\kappa,p}^{\mathrm{hw}}$.
Thus we put
\begin{align}
 c_\kappa
 &:
 =
 \cM_{
 \lambda_{\kappa,0}^{\mathrm{hw}},
 e_{\kappa,0}^{(+)}
 }(I_4)
 =
 \cM_{
 \lambda_{\kappa,2}^{\mathrm{hw}},
 e_{\kappa,2}^{(+)}
 }(I_4).
 \label{eq:ms-highest-matrix-coefficient-ckappa}
\end{align}
Since the vector $e_{\kappa,p}^{(+)}$ is a nonzero scalar multiple
of $(z_1+\ii z_2)^\kappa$, we have $c_\kappa\neq0$.

We let $U(\mathfrak{sp}_4(\CC))$ act on $\mathfrak{I}(s)$ by the
derived right regular action and suppress the symbol $R$ when no
confusion is possible.
We define the $(-1,-1)$-shift operator by
\begin{align*}
 E_-^{\mathrm{PSS}}
 &:=
 (\kappa+2)P_{1-}-2N_-P_{0-}
 =
 \kappa P_{1-}-2P_{0-}N_-
 \in U(\mathfrak{sp}_4(\CC)),
\end{align*}
where $P_{1-}$, $N_-$, and $P_{0-}$ are as in
\cite{PSS}.
Indeed, the highest weights of $W_{\kappa,0}^\vee$ and
$W_{\kappa,2}^\vee$ are
\[
 \left(\frac\kappa2,-\frac\kappa2\right),
 \qquad
 \left(\frac\kappa2-1,-\frac\kappa2-1\right),
\]
respectively, and
\cite{PSS} shows that
$E_-^{\mathrm{PSS}}$ takes a highest-weight vector of the first weight
to a highest-weight vector of the second weight.
Since the $\K_1$-type $W_{\kappa,2}^\vee$ occurs with multiplicity one in
$\mathfrak{I}(s)$, there exists a scalar $a_\kappa(s)$ such that
\begin{align}
 E_-^{\mathrm{PSS}}f_{\kappa,0,s}^{\mathrm{hw}}
 =
 a_\kappa(s)f_{\kappa,2,s}^{\mathrm{hw}}.
 \label{eq:ms-standard-Eminus-scalar}
\end{align}

\begin{proposition}
\label{proposition:ms-standard-Eminus-coefficient}
Under the above normalization, we have
\begin{align*}
 E_-^{\mathrm{PSS}}f_{\kappa,0,s}^{\mathrm{hw}}
 =
 \ii\kappa(s-1)f_{\kappa,2,s}^{\mathrm{hw}}.
\end{align*}
\end{proposition}

\begin{proof}
Define a linear functional $\ell_-:\widehat{D}_\kappa\longrightarrow\CC$ by
\[
 \ell_-(v_{-\kappa-2j}^D)=\delta_{0,j},
 \qquad
 \ell_-(v_{\kappa+2j}^D)=0
 \qquad (j \in \NN_0).
\]
By \eqref{eq:ms-highest-section-matrix-coefficient} and
\eqref{eq:ms-highest-matrix-coefficient-ckappa}, for $p=0$, $2$,
\begin{align}
 \ell_-\left(f_{\kappa,p,s}^{\mathrm{hw}}(I_4)\right)
 =
 c_\kappa
 \qquad
 (p=0,2).
 \label{eq:ms-highest-section-ellminus}
\end{align}

We compute the left-hand side of
\eqref{eq:ms-standard-Eminus-scalar} at the identity.
For $A\in\mathfrak{gl}_2(\CC)$, we define
\[
 Q(A)
 :=
 \begin{pmatrix}
 A&0\\
 0&-{}^tA
 \end{pmatrix}
 \in\mathfrak{sp}_4(\CC).
\]
For $C\in\mathfrak{gl}_2(\CC)$, we write
\[
C=U+\ii V
\]
with ${}^tU=-U \in \mathfrak{gl}_2(\CC)$ and ${}^tV=V \in \mathfrak{gl}_2(\CC)$, and define
\[
 K(C)
 :=
 \begin{pmatrix}
 U&V\\
 -V&U
 \end{pmatrix}
 \in\Lie(\K_1)_\CC.
\]
Using the matrices of \cite{PSS}, we have decompositions
\begin{align}
 P_{1-}
 &\equiv
 Q(A_1)+K(C_1) \pmod{\Lie(\mathrm{N}_1)_\CC},
 \notag\\
 P_{0-}
 &\equiv
 Q(A_0)+K(C_0) \pmod{\Lie(\mathrm{N}_1)_\CC},
 \label{eq:ms-PSS-Siegel-decomposition}
\end{align}
where
\begin{align*}
 A_1
 &=
 \frac{1}{2}
 \begin{pmatrix}
 0&1\\
 1&0
 \end{pmatrix}
 =\frac{\ii}{2}W^--\frac{\ii}{2}W^+,
&
 C_1
 &=
 -\frac{1}{2}
 \begin{pmatrix}
 0&1\\
 1&0
 \end{pmatrix},
 \notag\\
 A_0
 &=
 \frac{1}{2}
 \begin{pmatrix}
 0&0\\
 0&1
 \end{pmatrix}
 =\frac{1}{4}I_2-\frac{1}{4}W^--\frac{1}{4}W^+,
&
 C_0
 &=
 -\frac{1}{2}
 \begin{pmatrix}
 0&0\\
 0&1
 \end{pmatrix}.
\end{align*}
The element $N_-$ is in $\Lie(\K_1)_{\CC}$ and
\begin{align*}
N_-=K(C_N),\qquad
C_N=\begin{pmatrix}&1/2\\-1/2&\end{pmatrix}+\ii\begin{pmatrix}&\ii/2\\\ii/2&\end{pmatrix}.
\end{align*}

The Lie algebra $\Lie(\mathrm{N}_1)_\CC$ acts on $\mathfrak{I}(s)$ trivially at the identity.
Differentiating the inducing relation
\eqref{eq:ms-Siegel-section-transformation}, the Levi term $Q(A)$
acts there by
\begin{align*}
 \widehat D_\kappa(A)+s\,\Tr(A)\,\Id.
\end{align*}
For the action of $\Lie(\K_1)_\CC$, the polynomial model gives
\begin{align*}
 \tau_{\kappa,p}(X)
 =
 \frac{p-\kappa}{2}\Tr(X) \Id
 +
 (z_1,z_2)X
 \begin{pmatrix}
 \partial_{z_1}\\
 \partial_{z_2}
 \end{pmatrix}.
\end{align*}
Since
\[
 (\tau_{\kappa,p}^\vee(X)\lambda)(u)
 =
 -\lambda(\tau_{\kappa,p}(X)u),
\]
and $e_{\kappa,0}^{(+)}$ is a nonzero scalar multiple of
$(z_1+\ii z_2)^\kappa$, direct extraction of the coefficient of
$z_2^\kappa$ gives
\begin{align}
 \left(
 \tau_{\kappa,0}^\vee(C_1)
 \lambda_{\kappa,0}^{\mathrm{hw}}
 \right)
 \left(e_{\kappa,0}^{(+)}\right)
 &=
 -\frac{\ii\kappa}{2}c_\kappa,
 \label{eq:ms-Eminus-mc-C1}\\
 \left(
 \tau_{\kappa,0}^\vee(C_N)
 \lambda_{\kappa,0}^{\mathrm{hw}}
 \right)
 \left(e_{\kappa,0}^{(+)}\right)
 &=
 -\ii\kappa c_\kappa,
 \label{eq:ms-Eminus-mc-CN}\\
 \left(
 \tau_{\kappa,0}^\vee(C_0)
 \tau_{\kappa,0}^\vee(C_N)
 \lambda_{\kappa,0}^{\mathrm{hw}}
 \right)
 \left(e_{\kappa,0}^{(+)}\right)
 &=
 -\frac{\ii\kappa(\kappa-2)}4c_\kappa.
 \label{eq:ms-Eminus-mc-C0CN}
\end{align}

Since $W^\pm$ shift the $SO(2)$-weight by $\pm2$, their action gives no contribution after applying $\ell_-$.
Thus
\begin{align*}
\ell_-\left(
(Q(A_1)f_{\kappa,0,s}^{\mathrm{hw}})(I_4)
\right)
&=
0.
\end{align*}
Moreover, the scalar matrix $I_2$ of $\mathfrak{gl}_2(\CC)$ acts by zero under $\widehat D_\kappa$, since the central character of $\widehat D_\kappa$ is locally trivial on $\RR_{>0}$. By \eqref{eq:ms-Eminus-mc-CN},
\[
 \ell_-\left(
 (N_-f_{\kappa,0,s}^{\mathrm{hw}})(I_4)
 \right)
 =
 -\ii\kappa c_\kappa,
\]
and hence
\begin{align*}
\ell_-\left(
(Q(A_0)N_-f_{\kappa,0,s}^{\mathrm{hw}})(I_4)
\right)
=-\frac{\ii\kappa s}{2}c_\kappa.
\end{align*}

On the other hand, the compact terms are given by
\eqref{eq:ms-Eminus-mc-C1} and
\eqref{eq:ms-Eminus-mc-C0CN}:
\begin{align*}
\ell_-\left(
(K(C_1)f_{\kappa,0,s}^{\mathrm{hw}})(I_4)
\right)
&=
-\frac{\ii\kappa}{2}c_\kappa,
\\
\ell_-\left(
(K(C_0)N_-f_{\kappa,0,s}^{\mathrm{hw}})(I_4)
\right)
&=
-\frac{\ii\kappa(\kappa-2)}4c_\kappa.
\end{align*}
The decompositions \eqref{eq:ms-PSS-Siegel-decomposition} give
\begin{align*}
\ell_-\left(
(P_{1-}f_{\kappa,0,s}^{\mathrm{hw}})(I_4)
\right)
&=
-\frac{\ii\kappa}{2}c_\kappa,
\\
\ell_-\left(
(P_{0-}N_-f_{\kappa,0,s}^{\mathrm{hw}})(I_4)
\right)
&=
-\frac{\ii\kappa}{4}
(2s+\kappa-2)c_\kappa.
\end{align*}
Therefore
\begin{align*}
 \ell_-\left(
 (E_-^{\mathrm{PSS}}f_{\kappa,0,s}^{\mathrm{hw}})(I_4)
 \right)
 &=
 \left\{
 -\frac{\ii\kappa^2}{2}
 +
 \frac{\ii\kappa}{2}(2s+\kappa-2)
 \right\}c_\kappa\\
 &=
 \ii\kappa(s-1)c_\kappa.
\end{align*}
On the other hand, by \eqref{eq:ms-standard-Eminus-scalar} and \eqref{eq:ms-highest-section-ellminus}, we have
\[
\ell_-((E_-^{\mathrm{PSS}}f_{\kappa,0,s}^{\mathrm{hw}})(I_4))
=a_\kappa(s)c_\kappa.
\]
Since $c_\kappa \neq 0$, we have the assertion.
\end{proof}

\subsubsection{Cayley rotation of the shift operator}

We relate the highest weight section $f_{\kappa,p,s}^{\mathrm{hw}}$ with respect to the diagonal Cartan subgroup to the standard section $f_{\kappa,p,s}^\circ$.

Put
\[
 c
 =
 \frac{1}{\sqrt2}
 \begin{pmatrix}
 -\ii&1\\
 -1&\ii
 \end{pmatrix}
 \in SU(2).
\]
Then
\begin{align*}
 c^{-1}r_\theta c
 =
 \begin{pmatrix}
 e^{-\ii\theta}&\\
 &e^{\ii\theta}
 \end{pmatrix},\qquad
 \tau_{\kappa,p}(c)z_2^\kappa
 =
 2^{-\kappa/2}(z_1+\ii z_2)^\kappa.
\end{align*}
There exists a scalar $\gamma_\kappa\neq0$ independent of $p$ such that
\begin{align*}
 e_{\kappa,p}^{(+),\vee}
 =
 \gamma_\kappa
 \tau_{\kappa,p}^\vee(c)
 \lambda_{\kappa,p}^{\mathrm{hw}},
\end{align*}
that is,
\begin{align}
 \cM_{
 e_{\kappa,p}^{(+),\vee},w
 }(k)
 =
 \gamma_\kappa
 \cM_{
 \lambda_{\kappa,p}^{\mathrm{hw}},w
 }
 \left(
 kc
 \right).
 \label{eq:ms-Cayley-matrix-coefficient}
\end{align}
Let $\widetilde{c}\in\K_1$ correspond to
$c$ under $\K_1\simeq U(2)$ in \eqref{eq:ms-K1-U2}, that is,
\[
\widetilde{c}=\iota_\G(r_{-\pi/4}\, c\, r_{\pi/4}).
\]
By \eqref{eq:ms-flat-section-matrix-coefficient},
\eqref{eq:ms-highest-section-matrix-coefficient}, and
\eqref{eq:ms-Cayley-matrix-coefficient},
\begin{align}
 f_{\kappa,p,s}^{\circ}
 =
 \gamma_\kappa
 R(\widetilde{c})
 f_{\kappa,p,s}^{\mathrm{hw}}
 \qquad
 (p=0,2).
 \label{eq:ms-Cayley-section-matching}
\end{align}

Define
\begin{align*}
 \cE_-
 &:=
 \Ad(\widetilde{c})
 E_-^{\mathrm{PSS}}
 \in U(\mathfrak{sp}_4(\CC)).
\end{align*}

\begin{proposition}
\label{proposition:ms-adapted-shift-coefficient}
We have
\begin{align*}
 \cE_-f_{\kappa,0,s}^{\circ}
 =
 \ii\kappa(s-1)f_{\kappa,2,s}^{\circ}.
\end{align*}
\end{proposition}

\begin{proof}
Using
\[
 R(\Ad(k)X)
 =
 R(k)R(X)R(k)^{-1},
\]
together with
\eqref{eq:ms-Cayley-section-matching} and
Proposition~\ref{proposition:ms-standard-Eminus-coefficient}, we obtain
\begin{align*}
 \cE_-f_{\kappa,0,s}^{\circ}
 &=
 \gamma_\kappa
 R(\widetilde{c})
 E_-^{\mathrm{PSS}}
 f_{\kappa,0,s}^{\mathrm{hw}}\\
 &=
 \ii\kappa(s-1)
 \gamma_\kappa
 R(\widetilde{c})
 f_{\kappa,2,s}^{\mathrm{hw}}
 =
 \ii\kappa(s-1)f_{\kappa,2,s}^{\circ}.
 \qedhere
\end{align*}
\end{proof}

\subsubsection{Construction of the differential operator}

Define an involution of $\G_1$ by
\[
 \sigma_{\mathrm{ref}}(g)
 :=
 \begin{pmatrix}
 I_2&0\\
 0&-I_2
 \end{pmatrix}\,g\,\begin{pmatrix}
 I_2&0\\
 0&-I_2
 \end{pmatrix}^{-1}.
\]
It preserves the Siegel parabolic $\mathrm{P}_1=\mathrm{L}_1\mathrm{N}_1$.
More precisely,
\[
 \sigma_{\mathrm{ref}}\bigl(m(\beta,\alpha)\bigr)
 =
 m(\beta,\alpha),
 \qquad
 \sigma_{\mathrm{ref}}
 \left(
 \begin{pmatrix}
 I_2&X\\
 0&I_2
 \end{pmatrix}
 \right)
 =
 \begin{pmatrix}
 I_2&-X\\
 0&I_2
 \end{pmatrix}.
\]
Moreover, under the identification
\[
 \K_1\simeq U(2),
 \qquad
 \begin{pmatrix}
 U&V\\
 -V&U
 \end{pmatrix}
 \longleftrightarrow
 U+\ii V,
\]
the restriction of $\sigma_{\mathrm{ref}}$ to $\K_1$ corresponds to complex conjugation $u\mapsto\overline{u}$ on $U(2)$.
Hence
\[
 (\mathscr Rf)(g)
 :=
 f(\sigma_{\mathrm{ref}}(g))
\]
defines an involution of $\mathfrak{I}(s)$.
Since complex conjugation sends the central element $zI_2\in U(2)$ to $z^{-1}I_2$, the operator $\mathscr{R}$ exchanges the $U(2)$-types with central weights $p$ and $-p$.
Since $\sigma_{\mathrm{ref}}$ fixes $SO(2)$ pointwise, $\mathscr{R}$ preserves the $SO(2)$-weight line.
By the multiplicity one property of $W_{\kappa,-p}^\vee$ in $\mathfrak{I}(s)$,
we have
\[
\mathscr{R} f_{\kappa,p,s}^{\circ}
=
a\,f_{\kappa,-p,s}^{\circ}
\]
for some scalar $a$.
Evaluating at $I_4$ by \eqref{eq:ms-component-standard-section-at-one} gives $a=1$, that is,
\begin{align*}
 \mathscr{R}f_{\kappa,p,s}^{\circ}
 =
 f_{\kappa,-p,s}^{\circ}.
\end{align*}

Define
\begin{align*}
 \cE_+
 &:=
 \mathscr{R}\cE_-\mathscr{R}^{-1}.
\end{align*}
Then
\begin{align*}
 \cE_+f_{\kappa,0,s}^{\circ}
 =
 \ii\kappa(s-1)f_{\kappa,-2,s}^{\circ}.
\end{align*}

Now put
\begin{align*}
 \mathfrak{D}
 &:=
 \frac{1}{2\pi\ii\kappa}
 \left(
 \cE_+ + \cE_-
 \right).
\end{align*}
Since
\[
 f_{(0,0),s}^{\circ}
 =
 \frac{\kappa+1}{2}f_{\kappa,0,s}^{\circ},
 \qquad
 f_{(1,1),s}^{\circ}
 =
 \frac{\kappa+1}{4}
 \left(
 f_{\kappa,2,s}^{\circ}+f_{\kappa,-2,s}^{\circ}
 \right),
\]
we obtain
\begin{align*}
 \mathfrak{D} f_{(0,0),s}^{\circ}
 =
 \frac{s-1}{\pi}
 f_{(1,1),s}^{\circ}.
\end{align*}
Therefore we have the following.

\begin{theorem}
\label{theorem:ms-exact-d2-local-factor}
Let
\[
\nu\notin\{-|m|-2-2j\mid j\in\NN_0\}.
\]
Then we have
\begin{align*}
 Z_{\infty,(1,1)}^{*}
 \left(
 s;
 v^{(+)},
 \mathfrak{D} f_{(0,0),s}^{\circ}
 \right)
 =
 L_\infty
 \left(
 s-1,\widehat{\Pi}^\vee,\Asai^+
 \right).
\end{align*}
Here the left-hand side at $s=1$ is understood by meromorphic continuation.
More precisely,
\[
Z_{\infty,(1,1)}^{*}
\left(
1;
v^{(+)},
\mathfrak{D} f_{(0,0),1}^{\circ}
\right)
:=
\lim_{s\to1}
Z_{\infty,(1,1)}^{*}
\left(
s;
v^{(+)},
\mathfrak{D} f_{(0,0),s}^{\circ}
\right).
\]
\end{theorem}

\end{document}